\documentclass[12pt,a4paper]{amsart}
\usepackage[top=28mm,bottom=28mm,left=20mm,right=20mm]{geometry}
\usepackage{amsmath,amssymb,mathtools}
\IfFileExists{stmaryrd.sty}{\usepackage{stmaryrd}}{
  \newcommand{\sslash}{\mathbin{/\mkern-6mu/}}}
\usepackage[colorlinks=true,linkcolor=blue,citecolor=blue,urlcolor=blue]{hyperref}

\newtheorem{theorem}{Theorem}[section]
\newtheorem{proposition}[theorem]{Proposition}
\newtheorem{lemma}[theorem]{Lemma}
\newtheorem{corollary}[theorem]{Corollary}
\newtheorem{informaltheorem}{Theorem}

\theoremstyle{remark}
\newtheorem{remark}[theorem]{Remark}
\numberwithin{equation}{section}
\newcommand{\T}{\mathbb T}

\newcommand{\R}{\mathbb R}
\newcommand{\dd}{\,\mathrm d}

\allowdisplaybreaks[1]

\usepackage{xcolor}

\newcommand{\bk}{\boldsymbol{k}}

\usepackage{enumitem}

\title[Time-dependent planar helical shear flows]
{Enhanced dissipation for time-dependent planar helical shear flows
and applications to the Cahn--Hilliard equation}
\date{}



\author[]{Yu Feng}
\address{Yu Feng: Department of Mathematics, Great Bay University, Dongguan, China, 523000, P.R. China}
\email{fengyu@gbu.edu.cn}

\author[]{Yuanyuan Feng}
\address{Yuanyuan Feng: School of Mathematical Sciences, Key Laboratory of MEA (Ministry of Education) and Shanghai Key Laboratory of PMMP, East China Normal University, Shanghai, 200241, P.R. China }
\email{yyfeng@math.ecnu.edu.cn}

\author[]{Wanyu Han}
\address{Wanyu Han: School of Mathematical Sciences, East China Normal University, Shanghai 200241, P.R. China}
\email{51275500028@stu.ecnu.edu.cn}

\author[]{Anna L. Mazzucato$\,^\ast$}
\address{Anna L. Mazzucato: Department of Mathematics, Penn State University, University Park, PA, 16802, U.S.A.}
\email{alm24@psu.edu}

\author[]{Shixuan Qin}
\address{Shixuan Qin: Shanghai Research Institute for Intelligent Autonomous Systems, Tongji University, Shanghai 201210, P.R. China}
\email{qinshixuan@tongji.edu.cn}

\thanks{$\,^\ast$ Corresponding author.}

\begin{document}

\begin{abstract}
We consider the drift-hyperdiffusion equation on the three-dimensional torus, where the dissipation is given by the bi-harmonic operator with parameter $\epsilon>0$. We then construct
time-dependent planar helical shear flows 
that give a sharp enhanced dissipation rate of order $\epsilon^{1/5}$
for the nonzero horizontal modes.  Applying this result to the advective
Cahn--Hilliard equation (ACHE) under these background flows, we show that for well-prepared data, the long-time dynamics of the ACHE  becomes effectively one-dimensional, extending
the results of  Feng et al. ({\em SIAM J. Math. Anal.} {\bf 58} (2026), no. 5) in two dimensions under background shear flows. This result supports analytically the observed phenomenon of banding in binary mixtures subject to a strong directional flow.
\end{abstract}
\maketitle

\section{Introduction}
\label{sec:introduction}

The Cahn--Hilliard equation (CHE for short) models phase separation in a miscible binary
mixture by balancing a nonconvex bulk free energy against the
energetic cost of interfaces~\cite{CH58,Cahn61}. It can also be seen as a diffuse-interface model for the dynamics of immiscible fluids. An imposed flow
can change this balance dynamically by  deforming the regions occupied by each phase, which can result in transfer of energy to smaller scales,
where diffusion becomes more effective. The result of this process depends on both the structure and amplitude of the flows as well as on the initial distribution of the phases. In this paper, we
construct time-dependent planar helical shear flows that suppress
horizontal variations in a three-dimensional mixture while
allowing nontrivial evolution in the remaining direction. Our
aim is to establish this effective dimensional reduction by exploiting enhanced dissipation for the associated advection-hyperdiffusion equation with a sharp rate and a control of the nonlinear
coupling to the horizontal average.

We therefore consider the advective Cahn--Hilliard equation  (ACHE for short) on the three-dimensional torus
$\T^3$:
\begin{equation}\label{eq:intro-ch-model}
 \partial_t c+v(t,x)\cdot\nabla c+\mu\nu\Delta^2c
 =\nu\Delta(c^3-c),\qquad x=(x_1,x_2,y)\in\T^3,
\end{equation}
where $c$ is the order parameter, $v$ is a prescribed
incompressible velocity, $0<\mu\le1$ is a parameter that 
controls the thickness of the transition regions between the phases, which is  of
order $\sqrt\mu$. After proper non-dimensionalization, $\mu$ is called the {\em Cahn number}. The parameter $\nu$ is the reciprocal of the background flow amplitude after a time change, and it determines the strength of the dissipation. Hence, strong advection
corresponds to $\nu\ll1$. The relation to the equation in
physical time is given in Section~\ref{sec:3dACHE}. Without loss of generality, we can assume that the  spatial period is $2\pi$. The spatial mean of $c$ is conserved, therefore without loss of generality one can assume that the mean is zero. We also let $\epsilon=\nu \mu$, which corresponds to a diffusion coefficient. 

In the absence of
advection, the CHE is a fourth-order parabolic equation with large-scale instability, due to the negative Laplace term and a cubic non-linearity. However, the equation possesses a gradient flow structure, as the time evolution dissipates the free energy
\[
 E[c]=\int_{\T^3}\left(\frac14(c^2-1)^2
                  +\frac\mu2|\nabla c|^2\right)
                  \dd x_1\dd x_2\dd y.
\]
The two minima of the bulk potential favor regions with
 $c\sim \pm1$, representing well separated and balanced phases. Following the initial separation,
these regions can grow by coarsening. 
The CHE without advection has been well studied in the literature. The analysis  includes classical existence and regularity
results~\cite{EZ86} and bounds on coarsening rates~\cite{KO02}
(we refer to \cite{Wu22} for a survey of these results).
With advection, the transition regions between the phases can deform under the action of the flow, affecting the energy balance so that the free energy need no longer decrease.

Experimental and numerical studies show that stirring can
alter both the rate of coarsening and the geometry of the
resulting domains. Under a shear flow, experiments on spinodal
decomposition~\cite{CPB88} and simulations of the ACHE~\cite{Ber01,LDEBH13} exhibit anisotropic
growth and alignment with the flow, leading to the creation of elongated patterns, sometimes referred to as banding. Chaotic stirring can arrest
coarsening~\cite{BBK01} and, at greater intensity, lead to
homogenization~\cite{ONT07}. The outcome depends on the flow
parameters and the spatial dimension~\cite{ONS15}. For a related
problem with a spatially varying source, bounds on fluctuations from uniform phases quantify the balance between the effect of stirring and the
inhomogeneity maintained by the source~\cite{ONT08}. A central
question is therefore which features of the velocity determine
whether phase separation is suppressed or persists, at least in certain
directions.

We address this question from the point of view of enhanced dissipation for linear advection-(hyper)diffusion operators. As a matter of fact, incompressible transport preserves the
$L^2$ norm of a passive scalar, but can transfer its variation
to finer scales, where diffusion has a greater effect, resulting in an enhanced rate of dissipation or, equivalently, a faster characteristic dissipation time.
The transfer to finer scales can manifest itself as mixing by the flow, which can be quantitatively measured by the decay of negative Sobolev norms \cite{Thi12}. 
However, flows do not need to be mixing to enhance dissipation.
For instance, for second-order diffusion,
Constantin--Kiselev--Ryzhik--Zlato\v{s}~\cite{CKRZ08}
characterized steady relaxation-enhancing flows by the absence
of nonconstant $H^1$ eigenfunctions of the transport operator.
Kiselev--Shterenberg--Zlato\v{s}~\cite{KSZ08} extended this
analysis to time-periodic flows. Steady cellular flows provide further examples of dissipation enhancement without mixing~\cite{IXZ21,IZ23,FX22,BCZM24}. Randomly translated cellular flows can, however, exhibit exponential mixing~\cite{NS26}.

Applying dissipation-enhancing flows to nonlinear equations often requires a quantitative estimate of the enhanced dissipation rate.
Estimates relating the dissipation time to mixing
rates are developed in \cite{FI19,CZDE20}, while constructions
of efficient mixing flows~\cite{YZ17,ACM19} address the rates
compatible with prescribed bounds on the velocity's spatial
regularity. For a broader overview of mixing and enhanced dissipation, we refer the reader to the survey \cite{MFN26}.

A sufficiently fast decay in time for the linearized operator can then be used to control nonlinear growth. This approach
has led to suppression of chemotactic blow-up by mixing and
shear flows~\cite{KX16,BH17}, and to global existence results
for the advective Kuramoto--Sivashinsky equation
\cite{FM22,CDFM21}. For the Cahn--Hilliard equation, advection can have different effects depending on the sign of the nonlinearity. If the sign is negative, blow-up is possible and enhanced dissipation can prevent blow-up (see \cite{HXZ26} in the case of advection by a shear under suitable smallness conditions).
If the sign is positive, as in the case of the standard double-well potential in
\eqref{eq:intro-ch-model}, the coercive quartic energy already
provides global existence, and an important question then becomes  how advection changes
the long-time dynamics.

In this context, two results are particularly relevant
to the present work. Feng--Feng--Iyer--Thiffeault~\cite{FFIT19}
proved exponential convergence to the spatial mean of the solution in two and three space dimensions, when the advecting flow is sufficiently mixing, leading to a short dissipation time.
Their theorem permits large initial data in the Sobolev space $H^2$, provided the dissipation time is sufficiently short depending on the size of the initial data and on the model parameters. In three dimensions the
smallness condition also involves the velocity gradient. 
In this case, enhanced dissipation through advection controls both the large-scale instability as well as the nonlinearity, leading to complete
suppression of phase separation. This result gives a rigorous
counterpart to the homogenization observed under strong stirring.

The effect of a unidirectional flow, such as a shear flow, is fundamentally different since the advection operator has a $(d-1)$-dimensional kernel in $d$ dimensions. Any solution lying in the kernel cannot experience enhanced dissipation due to transport. However, enhanced dissipation is still possible along the direction of the flow.
Feng--Feng--Mazzucato--Xu~\cite{FFMX26} used this observation to study the two-dimensional
CHE by decomposing the solution into a streamwise average and its ($L^2$-orthogonal) complement.
While the two components are coupled, under a sufficiently strong shear and for well-prepared initial data, it can be shown rigorously that the complement decays exponentially fast in time, while the average is controlled through the energy of a forced one-dimensional Cahn--Hilliard
equation, leading to an effective one-dimensional behavior in the long-time limit. Thus enhanced dissipation removes variation along the
flow without suppressing the nonlinear dynamics transverse to
it. In that work, by well-prepared data it is meant  that streamwise variations in the initial data are suitably small. However, the initial data itself can be arbitrarily large.

Here, we seek to extend this result to the three-dimensional setting. It is difficult to achieve such a result using a unidirectional flow because the dynamics in the kernel of the advection operator is two dimensional. Instead, we design a flow that suppresses  variations in two independent directions, while the space of functions depending solely on the third direction remains invariant under the flow. It is in this subspace that phase separation can still occur.
Planar helical shear flows provide such a construction. They were studied
by Feng--Shi--Wang~\cite{FSW22} in connection with enhanced
dissipation and the three-dimensional Kuramoto--Sivashinsky and
Keller--Segel equations. Their use for Cahn--Hilliard
dimensional reduction was proposed in
\cite[Remark~1.2(c)]{FFMX26}. By a planar helical shear flow, we mean here a planar flow for which the velocity vector traces a helical path. It can be thought of as a modulated version of a torsional flow.

To amplify the effect of flow, while retaining the geometry, we consider suitable time-dependent versions, with velocity given by
\begin{equation}\label{eq:intro-flow}
 v_\epsilon(t,y)=u(y+\zeta_\epsilon(t))
 \bigl(\sin(y+\zeta_\epsilon(t)),
       \cos(y+\zeta_\epsilon(t)),0\bigr),
\end{equation}
where $u\in C^\infty(\T;\R)$ is not identically zero and
$\epsilon$ is the diffusion coefficient in the linear problem. By analogy with the case of unidirectional shear flows, we will call the function $u$ the flow {\em profile}, even though the direction of the flow is not constant in time.
The translation $\zeta_\epsilon$ will be chosen below.
We remark that, although advection depends on $\epsilon$ not solely through the flow amplitude, the structure of the flow is independent of the diffusion coefficient.

Given formula \eqref{eq:intro-flow} for the velocity field, both the linear advection-hyperdiffusion equation \eqref{eq:LinearEq} as well as the ACHE \eqref{eq:intro-ch-model} have constant coefficients in the horizontal variables $(x_1,x_2)$. It is therefore convenient to apply the reduced Fourier transform in these variables and deal with reduced equations in the variables $y$ and $t$, depending on the horizontal wavevector $(k_1,k_2)$. We refer to the Fourier modes with respect to $(k_1,k_2)$ as the horizontal Fourier modes.

The combined effect of the variation of the velocity with $y$ and in time amplifies gradients in the vertical direction in each  non-zero horizontal Fourier mode. Vertical modes are not affected by transport. Therefore,  we let 
\[
 \mathcal K:=\{f\in L^2(\T^3):f=f(y)\},
\]
and employ the $L^2$-orthogonal decomposition:
\begin{equation}\label{eq:projections}
 f=f_{\sslash}+f_{\neq},\qquad
 f_{\sslash}(y)=\frac1{(2\pi)^2}
 \int_{\T^2}f(x_1,x_2,y)\dd x_1\dd x_2,
 \qquad f_{\neq}\in\mathcal K^\perp,
\end{equation}
where we identify functions of $y$ with their constant extensions to $\T^3$.
This decomposition is preserved by the linear evolution.
For the Cahn--Hilliard equation, the cubic
nonlinearity couples the two components. In particular, the horizontal average
satisfies a one-dimensional equation forced by terms quadratic
and cubic in $c_{\neq}$. This is the analogue of the 
decomposition in \cite{FFMX26}, with averaging over both
horizontal coordinates in our case.

For steady planar helical shear flows, Feng--Shi--Wang~\cite{FSW22}
established enhanced dissipation under a non-degeneracy condition on the velocity profile $u$ alone.
In the case of critical points for the flow with finite order $m$ (non-degenerate for $m=2$), the  decay rate for the bi-harmonic operator is of order $\epsilon^{m/(m+4)}$, where $m\geq 2$ is the order of the critical point~\cite{CDFM21,FM25,MFN26}.
 Dependence on critical points is also
central to quantitative estimates for steady shears obtained by
hypocoercivity and resolvent methods~\cite{BCZ17,Wei21}.
He~\cite[Section~3.1]{He2025}, building on a construction due to T.~Elgindi (see \cite[Remark~1.1]{He2025}), showed that translation in time of logarithmic order,
combined with periodic restarting, yields enhanced dissipation
for time-dependent shears with any smooth non-constant profile; see also \cite{He2025b}.
Other time-dependent shear flows have been studied recently for second-order diffusion. Coble and He~\cite{CH24} showed that the sharp enhanced dissipation rates for steady shear flows persist when the critical points of the shear profile move slowly, while Benthaus, Coclite, and Nobili~\cite{BCN26} considered a profile translating rigidly in time with speed $c$, which depends on $\epsilon$, and showed that, under some conditions, the rate interpolates between the stationary rate $\epsilon^{1/2}$ for simple critical points and the rate $\epsilon^{1/3}$ of monotone shears.  In our construction, after taking the Fourier transform in the horizontal variables, each mode sees a fixed profile translated in time with speed $1/(1+t)$.

Our first result concerns the linear advection-hyperdiffusion equation
\begin{equation} \label{eq:LinearEq}
 \partial_t f+v_\epsilon(t,y)\cdot\nabla f+\epsilon\Delta^2f=0,
 \qquad 0<\epsilon\le1.
\end{equation}
We state both main results informally here and give their full
formulations elsewhere in the paper.

\begin{informaltheorem}[Sharp enhanced dissipation; informal statement]\label{ithm:linear}
For every smooth periodic profile $u\not\equiv0$, there exists
a family of time-dependent planar helical shear flows of the form
\eqref{eq:intro-flow}, satisfying certain  bounds on the spatial derivatives independent
of $\epsilon$, such that the following estimate holds for the solution $f(t)$ of \eqref{eq:LinearEq}
\begin{equation} \label{eq:EnhancedBound}
 \|f_{\neq}(s+t)\|_{L^2}
 \le C e^{-\delta\epsilon^{1/5}t}\|f_{\neq}(s)\|_{L^2},
 \qquad s,t\ge0,
\end{equation}
where $C,\delta>0$ are independent of $\epsilon$, $s$, and $t$.
The rate $\epsilon^{1/5}$ is sharp.
\end{informaltheorem}

As a matter of fact, the enhanced dissipation rate is an upper bound for a more general class of flows with velocity field of the form $v(t,y)=(v_1(t,y),v_2(t,y),0)$, uniformly bounded in $W^{2,\infty}$ with respect to $\epsilon$ (see Remark \ref{rem:general-flows}).

See Theorem~\ref{t:main1} and Appendix~\ref{app:sharpness} for a detailed statement of this result. The rate for second-order diffusion is $\epsilon^{1/3}$ (see
Remark~\ref{rem:second-order-diffusion} and
Appendix~\ref{app:second-order}).

Applying \eqref{eq:EnhancedBound} to the solution of the ACHE \eqref{eq:intro-ch-model}  with $\epsilon=\mu\nu$ and
$v=v_{\mu\nu}$ gives the following
dimensional reduction for the long-time dynamics.

\begin{informaltheorem}[Dimensional reduction; informal statement]\label{ithm:dimreduction}
 The solution $c(t)$ of \eqref{eq:intro-ch-model} with well-prepared initial data in $H^2$ satisfies
\begin{equation} \label{eq:DimensionReduction}
 \|c(t)-c_{\sslash}(t)\|_{L^2}
 \le C e^{-\gamma(\mu\nu)^{1/5}t}
       \|c_0-(c_0)_{\sslash}\|_{L^2},\qquad t\ge0,
\end{equation}
with $C,\gamma>0$ independent of $\nu$ and $t$.
Moreover, $\nabla c$ remains uniformly bounded.
By well-prepared data, it is meant here that the data is mean free and satisfies a smallness condition on its variation along the horizontal directions, in which the flow acts.
\end{informaltheorem}

See Theorem~\ref{thm:1.3} for a detailed statement of this result, including the precise condition on the data \eqref{eq:con}, which depends on $\nu$. We stress however that no smallness condition is directly imposed on the size of the initial data.
We interpret \eqref{eq:DimensionReduction} as a dimensional reduction in the sense that at large times the solution is well approximated by its horizontal average, which
satisfies the 1D forced Cahn--Hilliard equation \eqref{eq:nmean}. 

To establish enhanced dissipation for the linear equation \eqref{eq:LinearEq}, we must control  an entire family of directional flows, rather than the single shear in
\cite{He2025}. For a horizontal mode $\boldsymbol{k}\ne0$,
the transport coefficient is $|\boldsymbol{k}|$ times a
translate of $u(y)\sin(y+\alpha_{\boldsymbol{k}})$. We  show
that if $u\not\equiv0$, then any such coefficient is nonconstant. Periodicity of the angular components then yields a 
lower bound for the phase that is uniform in $\boldsymbol{k}/|\boldsymbol{k}|$.
Consequently,  a single helical shear flow can lead to enhanced dissipation for all horizontal modes and the condition on the critical points is needed only for the profile.
We can exploit the results for the second-order diffusion to estimate the enhanced dissipation for fourth-order diffusion by using the equation solved by the second-order derivatives. 

To tackle the non-linear ACHE, we follow the strategy in
\cite{FFMX26}, which is based on the orthogonal decomposition of the solution onto the kernel of the advection operator and its complement and a bootstrap argument.
However, in three dimensions the free energy is used in a more fundamental way. In the
two-dimensional argument, it is enough to control $E[c_{\sslash}]$ to obtain a uniform
bound for $\partial_y c_{\sslash}$. In three dimensions, estimating the mixed term
$c_{\neq}^2\partial_yc_{\sslash}$, which appears in the equation for  $\partial_y c_{\neq}$ 
by interpolation requires control of $\partial_y^3c_{\sslash}$. By expressing this derivative through the mean chemical potential, we can recast the control of the third-order derivative in terms of bounds on 
\[
 \nu\int_0^t
 \bigl\|\partial_y(c_{\sslash}^3-c_{\sslash}
                    -\mu\partial_y^2c_{\sslash})\bigr\|_{L^2}^2\,ds,
\]
together with the decay of $c_{\neq}$ in time.
This observation allows us to close
the nonlinear estimates without requiring the averaged initial
profile to be small.

At the same time, the  equation for $\partial_y c_{\neq}$ contains the
commutator
$\sum_{i=1}^2(\partial_yv_{\mu\nu,i})\partial_{x_i}c_{\neq}$ from differentiating the transport term,
which carries no factor of $\nu$. It is to control this term that smallness  on the transverse variation of the initial condition is imposed, leveraging enhanced dissipation.
The remaining nonlinear
corrections are small through positive powers of
$\nu/(\mu\nu)^{1/5}$ on the enhanced dissipation time scale.
The bootstrap step for $c_{\neq}$ and its
first derivatives can then be carried out.

The paper is organized as follows. Section~\ref{sec:linear_estimate}
is devoted to a discussion of enhanced dissipation in our setting. Subsection~\ref{subsec:setup}
contains the construction of the flow and the statement of the linear theorem. 
In Subsection~\ref{subsec:linear-proof}, the proof of the linear estimate is reduced to a
single-mode contraction, tackling the low-frequency part
in Subsection~\ref{subsec:low-frequency}.
Section~\ref{sec:3dACHE} treats the Cahn--Hilliard equation, 
with a derivation of the energy estimates and the choice of bootstrap assumptions, estimates to 
control the horizontal average, and then a proof of the theorem concerning nonlinear
decay. In Appendix \ref{app:linear-estimates}, we collect some needed arguments for the proof of the linear estimate, in particular the choice of time on which the solution of the advection-hyperdiffusion equation and the solution of the advection equation are compared, the modifications for second-order diffusion,
and an argument establishing the sharpness of our decay rates.

\subsection*{Acknowledgments} This work was financially supported by the National Key R\&D Program of China, Project No. 2025YFA1018300, 2021YFA1001200. Yu Feng was partially supported by the NSFC Youth program 12501669. Yuanyuan Feng was partially supported by NSFC 12301283. Anna L. Mazzucato  was partially supported by the US National Science Foundation under grant DMS-2511023.

\section{Time-dependent planar helical shear flows}
\label{sec:linear_estimate}

In this section, we present the construction of the modulated helical shears discussed in the Introduction. We then prove the decay rates for fourth-order diffusion included in Theorem~\ref{t:main1} for $0<\epsilon\le1$. The
analogous result for second-order diffusion is presented in Remark~\ref{rem:second-order-diffusion}, while the needed modifications to the proof are discussed in Appendix~\ref{app:second-order}.

We employ the usual periodic Lebesgue and Sobolev spaces, and  write
$L_y^2=L^2(\mathbb T_y)$, $H_y^j=H^j(\mathbb T_y)$ for
$j\in\mathbb Z$. As customary, we denote
$\mathbb N_0=\{0,1,2,\ldots\}$. Negative Sobolev spaces are
understood by duality. Unless a domain or the subscript $y$ is
specified, spatial norms and inner products are over $\mathbb T^3$. Throughout the paper, $C$ denotes a positive constant that may
change from line to line. In this section, constants will be assumed to depend implicitly only on a fixed profile $u$, while any additional dependence will be explicitly indicated.
 In particular, they are independent of
the diffusion coefficient, the horizontal frequency, the initial data, the
time variables, and the auxiliary parameters used in the proof. 
Any constant that is carried over to later parts of the paper will be set separately.

\subsection{Construction of the time-dependent flow}
\label{subsec:setup}

We start by fixing  the helical shear profile $u\in C^\infty(\mathbb T;\mathbb R)$ with $u\not\equiv0$. We then apply translations in space that depend logarithmically on time and combine them with periodic restarting of the construction in time. This last step is used to obtain a uniform control on the flow.

For notational convenience, we suppress the dependence of the translation on $\epsilon$ and write simply $\zeta$ for $\zeta_\epsilon$.
Following He~\cite[Section~3.1]{He2025}, who in turn builds on a construction due to T.~Elgindi (see \cite[Remark~1.1]{He2025}), we let
$T=\epsilon^{-1/5}$ and choose a cutoff function
$\chi\in C^\infty(\mathbb R)$ such that $0\leq \chi\leq 1$, $\chi=1$ on $[0,T]$, $\chi=0$ outside
$(-1/2,2T-1/2)$, $\chi$ is increasing on $(-1/2,0)$ and decreasing on
$(T,2T-1/2)$. For $J=0,1,\ldots$, we then set
$\chi_J(t)=\chi(t-2JT)$ and define
\begin{equation}\label{eq:restart-phase}
 \zeta(t)=\sum_{J=0}^{\infty}
 \chi_J(t)\log(1+t-2JT),\qquad t\ge0.
\end{equation}
Each term in this series is nonzero only for 
$t>2JT-1/2$. Consequently, for each given $t\in \mathbb{R}$, there are only finitely many non-zero terms and the series defines a smooth function $\zeta$ on $\mathbb{R}$.

Given the support properties of $\chi$ and the definition of $\chi_J$, $\zeta$ is $2T$-periodic, and it satisfies:
\begin{equation}\label{eq:restart-match}
 \zeta(2JT+t)=\log(1+t),\qquad 0\le t\le T.
\end{equation}

Given the $2\pi$-periodic, smooth, non-zero profile
$u$, we define a time-dependent planar helical shear flow by
\begin{equation}\label{eq:profile}
 v_\epsilon(t,y)=u(y+\zeta(t))
 \bigl(\sin(y+\zeta(t)),\cos(y+\zeta(t)),0\bigr).
\end{equation}
The velocity is smooth and divergence free, and for every integer $\ell\ge0$,
\begin{equation}\label{eq:spatial-bounds}
 \sup_{t\ge0}\|v_\epsilon(t)\|_{W^{\ell,\infty}(\mathbb T^3)}
 \le C(\ell)\|u\|_{W^{\ell,\infty}(\mathbb T)},
\end{equation}
where $C(\ell)$ depends only on $\ell$.

We now consider the advection--hyperdiffusion equation
\begin{equation}\label{e:ad}
 \partial_t f+v_\epsilon(t,y)\cdot\nabla f+\epsilon\Delta^2f=0.
\end{equation}
We note that horizontal projection, defined in \eqref{eq:projections}, leaves this equation invariant. Furthermore, the horizontal average $f_{\sslash}$ satisfies
\begin{equation}\label{eq:linear-average}
 \partial_t f_{\sslash}+\epsilon\partial_y^4f_{\sslash}=0.
\end{equation}
Next we quantify the dissipation enhancement by $v_\epsilon$ on $f_{\neq}$.

\begin{theorem}\label{t:main1}\label{thm:enhanced-dissipation}
Let $f(s)\in L^2(\T^3)$ be the solution of \eqref{e:ad} at time $s\ge0$,
where the velocity $v_\epsilon$ is the helical shear in \eqref{eq:profile}. Then there exist $1<C_0<2$ and $\delta_0>0$, depending only on the fixed flow profile $u$, such that for every $0<\epsilon\le 1$,  $f(s)$  satisfies
\begin{equation}\label{eq:enhanced-dissipation}
 \|f_{\neq}(s+t)\|_{L^2}
 \le C_0e^{-\delta_0\epsilon^{1/5}t}
 \|f_{\neq}(s)\|_{L^2},\qquad t\ge0.
\end{equation}
\end{theorem}

\begin{remark}\label{rem:second-order-diffusion}
The same proof applies to second-order diffusion with minor
modifications. Replacing $\epsilon\Delta^2f$ by
$-\epsilon\Delta f$ and choosing the interval of time after which we restart the translations in the helical shear to be of order
$2\epsilon^{-1/3}$ gives
\[
 \|f_{\neq}(s+t)\|_{L^2}
 \le C_2 e^{-\delta_2\epsilon^{1/3}t}\|f_{\neq}(s)\|_{L^2},
 \qquad s,t\ge0,
\]
for $0<\epsilon\le1$ and $L^2$ initial data, where $C_2\ge1$
and $\delta_2>0$ again depend only on $u$. The needed changes to the proof are described in Appendix~\ref{app:second-order}.
\end{remark}

\subsection{Fourier reduction and proof of the main theorem}
\label{subsec:linear-proof}

Given $\boldsymbol{k}=(k_1,k_2)\in\mathbb Z^2$, with
$|\boldsymbol{k}|=(k_1^2+k_2^2)^{1/2}$, we define the reduced Fourier Transform in the horizontal variables as usual by
\[
 \hat f_{\boldsymbol{k}}(t,y)=\frac1{(2\pi)^2}
 \int_{\mathbb T^2}f(t,x_1,x_2,y)e^{-i(k_1x_1+k_2x_2)}\,dx_1dx_2.
\]
Applying then the reduced Fourier transform to \eqref{e:ad} gives
\begin{equation}\label{e:Ft}
 \partial_t\hat f_{\boldsymbol{k}}
 +i(k_1v_1+k_2v_2)\hat f_{\boldsymbol{k}}
 =-\epsilon(\partial_y^2-|\boldsymbol{k}|^2)^2\hat f_{\boldsymbol{k}},
\end{equation}
where $v_1$ and $v_2$ are the horizontal components of $v$.

Next, we split every time period $[2J T,2(J+1)T]$ into two half-periods.
On the first half-period $[2J T,(2J+1)T]$, thanks to 
\eqref{eq:restart-match}, after a fixed translation in time, the flow becomes simply the initial modulated helical shear subject to a space translation that is logarithmic in time.  During this 
half-period, we are able to show uniform decay of the non-zero horizontal modes. On the second half-period
$[(2J+1)T,2(J+1)T]$, the $L^2_y$-norm of $\hat f_{\boldsymbol{k}}$ is nonincreasing
by the energy identity. Therefore, we have strict norm decay over each period, which corresponds to exponential
decay for large time. 

We begin by tackling the decay over the first half-period. The advection-hyperdiffusion equation reads:
\begin{equation}\label{e:ad1}
\partial_t f + v(t, y) \cdot \nabla f + \epsilon\Delta^2 f = 0 ,
\end{equation}
where
\[
 v(t,y)=u(y+\log(1+t))
 \bigl(\sin(y+\log(1+t)),\cos(y+\log(1+t)),0\bigr),
\]
and $0<\epsilon \leq 1$, $t \geq 0$.

We choose $\alpha_{\boldsymbol{k}}\in\mathbb T$ such that
$(\cos\alpha_{\boldsymbol{k}},\sin\alpha_{\boldsymbol{k}})
=\boldsymbol{k}/|\boldsymbol{k}|$. The angle addition formula gives
\begin{equation}\label{e:alpha_k}
 k_1\sin z+k_2\cos z
 =|\boldsymbol{k}|\sin(z+\alpha_{\boldsymbol{k}}),
 \qquad z\in\mathbb R.
\end{equation}
Thus, setting
\begin{equation}\label{denote w_k}
 w_{\boldsymbol{k}}(t,y)=u(y+\log(1+t))
 \sin\bigl(y+\log(1+t)+\alpha_{\boldsymbol{k}}\bigr),
\end{equation}
we have $w_{\boldsymbol{k}}\in
C^\infty([0,\infty)\times\mathbb T;\mathbb R)$, and
\eqref{e:Ft} becomes
\begin{equation}\label{e:w_k}
\partial_t \hat f_{\boldsymbol{k}}
+i|\boldsymbol{k}|w_{\boldsymbol{k}}(t,y)\hat f_{\boldsymbol{k}}
=-\epsilon\left(|\boldsymbol{k}|^4-2|\boldsymbol{k}|^2\partial_y^2+\partial_y^4\right)\hat f_{\boldsymbol{k}}.
\end{equation}
Integrating by parts twice in $y$ in $\epsilon\partial_y^4\hat f_{\boldsymbol{k}}$ leads to dissipation of energy, while the transport term contributes a term quadratic in $|\boldsymbol{k}|\int_0^t\partial_yw_{\boldsymbol{k}}(s,y)\,ds$ to the phase. Therefore, we expect the 
cumulative dissipation scale to be of order $\epsilon|\boldsymbol{k}|^4t^5$. We then choose the single-mode time scale $T_*$ such that $\epsilon|\boldsymbol{k}|^4T_*^5=1$, that is, 
\[
 T_*=|\boldsymbol{k}|^{-4/5}\epsilon^{-1/5}.
\]
We will discuss the growth of derivatives for the solution of the advection equation with no dissipation on this time-scale in Section~\ref{subsubsec:inviscid-phase}.

Next, we denote the evolution system for \eqref{e:ad} by
$U_\epsilon(t,s):L^2(\mathbb T^3)\to L^2(\mathbb T^3)$,
where  $U_\epsilon(t,s)f(s)=f(t)$ for $0\le s\le t$. It is an $L^2$ contraction and preserves the horizontal modes so that
$f_{\neq}(t)=U_\epsilon(t,s)f_{\neq}(s)$ for $t\ge s$.
Standard results give that there is a unique mild and weak solution $\Hat{f}_{\bk} \in 
C([0,\infty);L_y^2)\cap L^2_{\mathrm{loc}}([0,\infty);H_y^2)$ (see e.g. \cite{LunardiBook1995}) of the Fourier-reduced equation at each fixed horizontal frequency, which is smooth in $y$ for $t>0$. 
From the real part of the Fourier-mode equation, one has the energy identity mode by mode:
\[
 \frac{d}{dt}\|\hat f_{\boldsymbol{k}}(t,\cdot)\|_{L_y^2}^2
 =-2\epsilon|\boldsymbol{k}|^4\|\hat f_{\boldsymbol{k}}(t,\cdot)\|_{L_y^2}^2
  -4\epsilon|\boldsymbol{k}|^2\|\partial_y\hat f_{\boldsymbol{k}}(t,\cdot)\|_{L_y^2}^2
  -2\epsilon\|\partial_y^2\hat f_{\boldsymbol{k}}(t,\cdot)\|_{L_y^2}^2.
\]
This identity holds for both the logarithmic flow and the restarted
flow. In particular, the norm of each Fourier mode is nonincreasing.
In the following lemma we quantify how contractive the solution operator is in $L^2$, uniformly in $\epsilon$ for the
logarithmic flow on the single-Fourier-mode time scale $T_*$.

\begin{lemma}\label{lem:key}
There exists $\kappa\in(0,1/2)$, depending only on the flow profile $u$, such
that, for every $0<\epsilon\le1$ and every $L_y^2$ initial
datum, the solution of \eqref{e:w_k} satisfies
\begin{equation}\label{e:one step decay}
\big\| \hat{f}_{\boldsymbol{k}}\big(|\boldsymbol{k}|^{-4/5}\epsilon^{-1/5},\cdot\big) \big\|_{L_y^2}^2 \leq (1 - \kappa)\big\| \hat{f}_{\boldsymbol{k}}(0,\cdot) \big\|_{L_y^2}^2,\quad \forall \boldsymbol{k}\neq \boldsymbol0.
\end{equation}
\end{lemma}

Lemma~\ref{lem:key} follows from a high-low frequency decomposition in the horizontal modes at the threshold $\epsilon^{-1/4}K^{-1}$, where $K\ge1$
will be determined later to control low frequencies.
We first establish
the high-frequency norm contraction at the enhanced dissipation time $T_*$ in the following lemma, using
only horizontal diffusion.

\begin{lemma}\label{e:h_frequency}
For every $0<\epsilon\le1$, $K\ge1$, and
$\boldsymbol{k}\in\mathbb Z^2\setminus\{0\}$ with
$|\boldsymbol{k}|\ge\epsilon^{-1/4}K^{-1}$, the solution $\hat f_{\boldsymbol{k}}$ of the horizontal single-mode equation 
\eqref{e:w_k}  satisfies
\begin{equation} \label{eq:h_frequency}
 \|\hat f_{\boldsymbol{k}}(|\boldsymbol{k}|^{-4/5}\epsilon^{-1/5},\cdot)\|_{L_y^2}^2
 \le e^{-2/K^{16/5}}\|\hat f_{\boldsymbol{k}}(0,\cdot)\|_{L_y^2}^2.
\end{equation}
\end{lemma}

\begin{proof}
From the single-mode energy identity, it follows that
\[
 \|\hat f_{\boldsymbol{k}}(t,\cdot)\|_{L_y^2}^2
 \le e^{-2\epsilon|\boldsymbol{k}|^4t}
       \|\hat f_{\boldsymbol{k}}(0,\cdot)\|_{L_y^2}^2,
 \qquad t\ge0.
\]
Since $T_*=|\boldsymbol{k}|^{-4/5}\epsilon^{-1/5}$, the
 condition on the frequency vector $\bk$  implies
\[
 \epsilon|\boldsymbol{k}|^4T_*
 =\epsilon^{4/5}|\boldsymbol{k}|^{16/5}
 \ge K^{-16/5}.
\]
At $t=T_*$ therefore, we have
\begin{equation}\label{e:high fk t}
 \|\hat f_{\boldsymbol{k}}(T_*,\cdot)\|_{L_y^2}^2
 \le e^{-2/K^{16/5}}\|\hat f_{\boldsymbol{k}}(0,\cdot)\|_{L_y^2}^2.
\end{equation}
\end{proof}

The low-frequency estimate is the main step in the proof of
Theorem~\ref{t:main1}. It requires a more delicate argument.
 We state the result here and prove it in Subsection~\ref{subsec:low-frequency}.

\begin{lemma}\label{e:l_frequency}
There exist $K\ge1$ and $\kappa_*\in(0,1/2)$, depending only
on the flow profile $u$, such that, for every $0<\epsilon\le1$ and every
$\boldsymbol{k}\in\mathbb Z^2\setminus\{0\}$ with
$1\le|\boldsymbol{k}|\le\epsilon^{-1/4}K^{-1}$, the solution $\hat f_{\boldsymbol{k}}$ of the horizontal single-mode equation 
\eqref{e:w_k}  satisfies
\begin{equation}  \label{eq:l_frequency}
 \|\hat f_{\boldsymbol{k}}(|\boldsymbol{k}|^{-4/5}\epsilon^{-1/5},\cdot)\|_{L_y^2}^2
 \le(1-\kappa_*)\|\hat f_{\boldsymbol{k}}(0,\cdot)\|_{L_y^2}^2.
\end{equation}
\end{lemma}

Lemmata~\ref{e:h_frequency} and~\ref{e:l_frequency} immediately
imply Lemma~\ref{lem:key}. Indeed, we fix $K$ and $\kappa_*$ as in
Lemma~\ref{e:l_frequency}, and set
\begin{equation}\label{eq:common-contraction}
 \kappa=\min\{\kappa_*,\,1-e^{-2/K^{16/5}}\}\in(0,1/2).
\end{equation}
Then, the bounds \eqref{eq:h_frequency}-\eqref{eq:l_frequency} cover all non-zero frequencies with a common value of $\kappa$, which depends only on $u$.

Once Lemma~\ref{lem:key} is established, Theorem~\ref{t:main1}
follows readily by iterating the norm contraction over the 
periods at which we restart the flow, and by using energy monotonicity to handle arbitrary initial and terminal times.
Using Plancherel's identity, we can then bound the full $L^2$ norm of the solution 
$f\in C([s,\infty);L^2(\mathbb T^3))
\cap L^2_{\mathrm{loc}}([s,\infty);H^2(\mathbb T^3))$ for \eqref{e:ad}.

\begin{proof}[Proof of Theorem~\ref{t:main1}]
We fix an initial time $s\ge0$. In this proof,
$\hat f_{\boldsymbol{k}}$ is the $\boldsymbol{k}$th horizontal Fourier coefficient
of the solution driven by $v_\epsilon$. We recall that the dissipation time 
$T=\epsilon^{-1/5}$ and the enhanced dissipation time $T_*=|\boldsymbol{k}|^{-4/5}T\le T$. By \eqref{eq:restart-match}, on each interval
$[2JT,(2J+1)T]$ the restarted velocity agrees, after a time
translation, with the logarithmic velocity in Lemma~\ref{lem:key}.
That lemma and monotone decay of the norm of each mode give
\[
 \begin{aligned}
 \|\hat f_{\boldsymbol{k}}(2(J+1)T,\cdot)\|_{L_y^2}^2
 &\le\|\hat f_{\boldsymbol{k}}(2JT+T_*,\cdot)\|_{L_y^2}^2\\
 &\le(1-\kappa)\|\hat f_{\boldsymbol{k}}(2JT,\cdot)\|_{L_y^2}^2,
 \qquad J\in\mathbb N_0,\quad 2JT\ge s.
 \end{aligned}
\]
Then an iteration yields, for all $N_1,N_2\in\mathbb N_0$ with
$N_2\le N_1$ and $2N_2T\ge s$,
\begin{equation}\label{e:duan yan}
 \|\hat f_{\boldsymbol{k}}(2N_1T,\cdot)\|_{L_y^2}^2
 \le(1-\kappa)^{N_1-N_2}
       \|\hat f_{\boldsymbol{k}}(2N_2T,\cdot)\|_{L_y^2}^2.
\end{equation}
Given an arbitrary elapsed time $t\ge0$, we set
\[
 N_1=\left\lfloor\frac{s+t}{2T}\right\rfloor,
 \qquad N_2=\left\lceil\frac{s}{2T}\right\rceil,
\]
where as usual, $\lfloor A \rfloor$, $\lceil A\rceil$ denote, respectively, the greatest integer less than or equal to $A$ and the smallest integer greater than or equal to $A$.
Therefore,
\begin{equation}\label{t}
 2(N_1-N_2)T\le t<2(N_1-N_2)T+4T.
\end{equation}
If $t\ge4T$, monotonicity and \eqref{e:duan yan} imply
\begin{equation}\label{e:fk_estimate}
 \begin{aligned}
 \|\hat f_{\boldsymbol{k}}(s+t,\cdot)\|_{L_y^2}^2
 &\le\|\hat f_{\boldsymbol{k}}(2N_1T,\cdot)\|_{L_y^2}^2\\
 &\le(1-\kappa)^{N_1-N_2}
       \|\hat f_{\boldsymbol{k}}(2N_2T,\cdot)\|_{L_y^2}^2\\
 &\le(1-\kappa)^{-2}
       e^{-|\log(1-\kappa)|t/(2T)}
       \|\hat f_{\boldsymbol{k}}(s,\cdot)\|_{L_y^2}^2.
 \end{aligned}
\end{equation}
For $0\le t<4T$, the coefficient on the last line is at least
one, and the same bound follows directly from monotonicity.
Thus estimate \eqref{e:fk_estimate} holds for all
$s,t\ge0$.
Finally, Plancherel's identity and \eqref{e:fk_estimate} yield
\[
 \begin{aligned}
 \|f_{\neq}(s+t)\|_{L^2}^2
 &=(2\pi)^2\sum_{\boldsymbol{k}\in\mathbb Z^2\setminus\{\boldsymbol0\}}
       \|\hat f_{\boldsymbol{k}}(s+t,\cdot)\|_{L_y^2}^2\\
 &\le(1-\kappa)^{-2}
 e^{-|\log(1-\kappa)|\epsilon^{1/5}t/2}
 \|f_{\neq}(s)\|_{L^2}^2.
 \end{aligned}
\]
By taking the square root, we obtain \eqref{eq:enhanced-dissipation}
with $C_0$ and $\delta_0$ given by
\begin{equation}\label{eq:ed-constants}
 C_0=(1-\kappa)^{-1},\qquad
 \delta_0=\frac14|\log(1-\kappa)|.
\end{equation}
In particular, $1<C_0<2$ because
$0<\kappa<1/2$.
\end{proof}

\subsection{The low-frequency estimate}
\label{subsec:low-frequency}

This section is devoted to proving the auxiliary
Lemma~\ref{e:l_frequency}, which establishes the norm
contraction at low frequencies. We argue by contradiction, using two estimates:
an upper bound on the difference between
the solution $f$ of the advection-hyperdiffusion equation and the solution $\eta$ of the advection equation, and a lower bound on the
time integral of $\|\partial_y^2\eta\|_{L_y^2}^2$. We establish these bounds 
in Sections~\ref{subsubsec:inviscid-comparison}
and~\ref{subsubsec:inviscid-phase}, respectively. In
Section~\ref{subsubsec:contraction-completion}, we combine them
to obtain a contradiction with the assumption of small dissipation and complete the proof.

For notational convenience, we refer to the solution $f$ of \eqref{e:ad} as the {\em viscous} solution and the solution $\eta$ of the associated advection equation as the {\em inviscid} solution.

\subsubsection{Energy estimates and comparison to the inviscid solution}
\label{subsubsec:inviscid-comparison}

Throughout this subsubsection, we let $0<\epsilon\le1$, $K\ge1$,
and $\boldsymbol{k}\in\mathbb Z^2\setminus\{\boldsymbol0\}$ satisfy
$1\le|\boldsymbol{k}|\le\epsilon^{-1/4}K^{-1}$. Next, we define
\[
 F(t,y)=\hat f_{\boldsymbol{k}}(t,y)e^{|\boldsymbol{k}|^4\epsilon t}.
\]
Thus $F\in C([0,\infty);L_y^2)\cap L^2_{\mathrm{loc}}([0,\infty);H_y^2)$
for $L_y^2$ initial data. Equation~\eqref{e:w_k} becomes
\begin{equation}\label{e:F}
\partial_{t} F(t,y)+i|\boldsymbol{k}| w_{\boldsymbol{k}}(t,y) F(t,y)=2|\boldsymbol{k}|^2\epsilon \partial_y^2 F(t,y)-\epsilon \partial_y^4 F(t,y).
\end{equation}
The exponential factor in the definition of $F$ is introduced to remove the damping due to horizontal dissipation,
so that \eqref{e:F} isolates the dissipation through derivatives
in $y$ alone.

In what follows, we use the notation:
\begin{align}
 L^\infty_{t,y}&=L^\infty([0,\infty)\times\mathbb T) \nonumber \\
L^\infty_tW^{j,\infty}_y
&=L^\infty([0,\infty);W^{j,\infty}(\mathbb T)), \nonumber
\end{align}
for $j\in\mathbb N_0$.
The corresponding norms of
$w_{\boldsymbol{k}}$ are bounded in terms of the profile $u$ and $j$ alone.

We begin with the energy estimates that will be used to choose
the time at which we compare the viscous and inviscid solutions.

\begin{lemma}\label{e:ei}
Assume $F(0)\in H^2(\mathbb T)$ and $\|F(0)\|_{L_y^2}=1$.
Then the following bounds hold:
\begin{align}
\| F(t)\| _{L_{y}^{2}}^{2}=1-4|\boldsymbol{k}|^2 \epsilon  \int_{0}^{t} & \left\| \partial_y F(s)\right\| _{L_{y}^{2}}^{2} d s-2 \epsilon \int_{0}^{t}\left\| \partial_y^2 F(s)\right\| _{L_{y}^{2}}^{2} d s, \label{e:Fi1}\\
\left\| \partial_y F(t)\right\| _{L_{y}^{2}}^{2}-\left\| \partial_y F(0)\right\| _{L_{y}^{2}}^{2}&+4|\boldsymbol{k}|^2 \epsilon \int_{0}^{t}\left\| \partial_y^2 F(s)\right\| _{L_{y}^{2}}^{2} d s
+2 \epsilon \int_{0}^{t}\left\| \partial_y^3 F(s)\right\| _{L_{y}^{2}}^{2} d s \nonumber \\
& \leq 2\left\| \partial_y w_{\boldsymbol{k}}\right\| _{L_{t, y}^{\infty}}|\boldsymbol{k}| \int_{0}^{t}\left\| \partial_y F(s)\right\| _{L_{y}^{2}} ds, \label{e:Fi2} \\
\left\| \partial_y^2 F(t)\right\| _{L_{y}^{2}}^{2}-\left\| \partial_y^2 F(0)\right\| _{L_{y}^{2}}^{2} & +4|\boldsymbol{k}|^2 \epsilon \int_{0}^{t}\left\| \partial_y^3 F(s)\right\| _{L_{y}^{2}}^{2} d s
+2 \epsilon \int_{0}^{t}\left\| \partial_y^4 F(s)\right\| _{L_{y}^{2}}^{2} d s
\nonumber \\
 \leq C|\boldsymbol{k}| & \int_{0}^{t}\left\| \partial_y^2 F(s)\right\| _{L_{y}^{2}} ds+C|\boldsymbol{k}| \int_{0}^{t}\left\| \partial_y F(s)\right\| _{L_{y}^{2}}\left\| \partial_y^2 F(s)\right\| _{L_{y}^{2}} ds. \label{e:Fi3}
\end{align}
\end{lemma}

The identity \eqref{e:Fi1} holds for arbitrary normalized
$L_y^2$ data, while estimates \eqref{e:Fi2}-\eqref{e:Fi3} hold starting from any $0\leq s<t$.

\begin{proof}
By density, it is enough to prove the estimates for smooth data.
By multiplying equation~\eqref{e:F} by $2\overline{F(t, y)}$, integrating in $y$, and taking the real part, we obtain
\begin{equation}\label{e:dF}
\frac{d}{d t}\| F(t)\| _{L_{y}^{2}}^{2}=-4|\boldsymbol{k}|^2  \epsilon\left\| \partial_y F(t)\right\| _{L_{y}^{2}}^{2}-2  \epsilon\left\| \partial_y^2 F(t)\right\| _{L_{y}^{2}}^{2}.
\end{equation}
Integrating over $[0,t]$ gives~\eqref{e:Fi1}.

Similarly, by multiplying equation~\eqref{e:F} by $-2\overline{\partial_y^2 F(t, y)}$, integrating in $y$, and taking the real part, we get
\begin{equation}\label{e:dFy}
\begin{aligned}
\frac{d}{d t}\left\| \partial_y F(t)\right\| _{L_{y}^{2}}^{2}=&-\operatorname{Re}\left\{2 i|\boldsymbol{k}| \int_{\mathbb{T}} \partial_y w_{\boldsymbol{k}}(t, y) F(t, y)\overline{\partial_yF(t, y)} d y\right\}-4|\boldsymbol{k}|^2\epsilon\left\| \partial_y^2 F(t)\right\| _{L_{y}^{2}}^{2}\\&-2 \epsilon\left\| \partial_y^3 F(t)\right\| _{L_{y}^{2}}^{2}.
\end{aligned}
\end{equation}
Since $\|F(t)\|_{L_y^2}\le1$, H\"older's inequality implies
\[
 \left|2i|\boldsymbol{k}|\int_{\mathbb T}
       \partial_yw_{\boldsymbol{k}}F\overline{\partial_yF}\,dy\right|
 \le2|\boldsymbol{k}|\|\partial_yw_{\boldsymbol{k}}\|_{L_{t,y}^{\infty}}
       \|\partial_yF\|_{L_y^2}.
\]
Integrating \eqref{e:dFy} over $[0,t]$ now yields \eqref{e:Fi2}.

Finally, by multiplying equation~\eqref{e:F} by $2\overline{\partial_y^4 F(t, y)}$, integrating in $y$, and taking the real part, we obtain
\begin{equation}\label{e:dFyy}
\begin{aligned} \frac{d}{d t}\left\| \partial_y^2 F(t)\right\| _{L_{y}^{2}}^{2}  =&-\operatorname{Re}\left\{2 i|\boldsymbol{k}| \int_{\mathbb{T}}\left(\partial_y^2 w_{\boldsymbol{k}}(t, y) F(t, y)+2 \partial_y w_{\boldsymbol{k}}(t, y) \partial_y F(t, y)\right) \overline{\partial_y^2 F(t, y)} d y\right\}\\ &-4|\boldsymbol{k}|^2\epsilon\left\| \partial_y^3 F(t)\right\| _{L_{y}^{2}}^{2}-2\epsilon\left\| \partial_y^4 F(t)\right\| _{L_{y}^{2}}^{2}.
\end{aligned}
\end{equation}
The uniform bounds on $w_{\bk}$ and its $y$-derivative along with the bound $\|F(t)\|_{L_y^2}\le1$ then give 
\begin{align}
 &\left|2i|\boldsymbol{k}|\int_{\mathbb T}
 (\partial_y^2w_{\boldsymbol{k}}F
       +2\partial_yw_{\boldsymbol{k}}\partial_yF)
       \overline{\partial_y^2F}\,dy\right| \nonumber \\
 &\quad\le C|\boldsymbol{k}|\bigl(1+\|\partial_yF\|_{L_y^2}\bigr)
                   \|\partial_y^2F\|_{L_y^2}, \nonumber
 \end{align}
and \eqref{e:Fi3} follows by integrating \eqref{e:dFyy} over $[0,t]$.
\end{proof}

The comparison with the inviscid solution requires a starting
time at which the derivatives of $F$ through order four are
controlled. For $L_y^2$ initial data, the energy estimates in
Lemma~\ref{e:ei} allow us to select such a time  in
$[0,T_*]$ close to $0$, provided that the total dissipation is small.

\begin{lemma}\label{lem:dFtau_0}
Let $H\ge5$ and $0<\kappa_*<1/2$. Assume that
$F(0)\in L_y^2$, $\|F(0)\|_{L_y^2}=1$, and
\begin{equation}\label{eq:small-dissipation}
 4\epsilon|\boldsymbol{k}|^2\int_0^{T_*}
       \|\partial_yF(s)\|_{L_y^2}^2\,ds
 +2\epsilon\int_0^{T_*}
       \|\partial_y^2F(s)\|_{L_y^2}^2\,ds<\kappa_*.
\end{equation}
Then there exists a time
$
\tau_0\in\Bigl(0,\frac{5}{H}|\boldsymbol{k}|^{-4/5}\epsilon ^{-1/5}\Bigr],
$
with $F(\tau_0)\in H_y^4$ such that
\begin{align}
&
\|\partial_yF(\tau_0)\|_{L^2_y}^2
\leq
CH^{1/2}\kappa_*^{1/4}|\boldsymbol{k}|^{2/5}\epsilon^{-2/5},\quad\|\partial_y^2F(\tau_0)\|_{L^2_y}^2
\leq
CH\sqrt{\kappa_*}|\boldsymbol{k}|^{4/5}\epsilon^{-4/5}, \nonumber \\
&
\|\partial_y^3F(\tau_0)\|_{L^2_y}^2
\leq
C H^{3/2}\sqrt{\kappa_*}|\boldsymbol{k}|^{6/5}\epsilon^{-6/5},\quad
\|\partial_y^4F(\tau_0)\|_{L^2_y}^2
\leq
C H^{2}\sqrt{\kappa_*}|\boldsymbol{k}|^{8/5}\epsilon^{-8/5}, \label{e:dFtau_0}
\end{align}
where $C$ and $H$ depend on the profile $u$.
\end{lemma}

In what follows, $C$ will depend only on $u$, while  $H$ will also be required to satisfy the phase estimates below.

The proof uses two successive time selections to control the
second and fourth derivatives simultaneously. We give the details of this longer calculation in Appendix~\ref{app:comparison-time}. We 
continue here with establishing the estimates needed after time $\tau_0$.

We let
$\eta\in C^1([\tau_0,\infty);H_y^4)$ be the inviscid solution
with the same datum as $F$ at $\tau_0$:
\begin{align*}
    \partial _{t}\eta (t,y)+i|\boldsymbol{k}|w_{\boldsymbol{k}}(t,y)\eta (t,y)=0,\quad\eta (\tau _{0},y)=F(\tau _{0},y).
\end{align*}
The comparison will use the interpolation inequality
\[
 \|\partial_y^2(F-\eta)\|_{L_y^2}^2
 \le\|F-\eta\|_{L_y^2}\,
      \|\partial_y^4(F-\eta)\|_{L_y^2}.
\]
We therefore need to bound the derivatives up to order $4$ for both $F$ and $\eta$, which is done in the following lemma.

\begin{lemma}\label{lem:2.5}
With $\tau_0$ as in Lemma~\ref{lem:dFtau_0} and
$\eta(\tau_0)=F(\tau_0)\in H^4(\mathbb T)$, the functions
$F(t,y)$ and $\eta(t,y)$ satisfy
\begin{equation} \label{eq:L2UniformBound}
 \|F(t)\|_{L_y^2}\le\|F(\tau_0)\|_{L_y^2},
 \qquad
 \|\eta(t)\|_{L_y^2}=\|F(\tau_0)\|_{L_y^2}
\end{equation}
for every $t\in[\tau_0,|\boldsymbol{k}|^{-4/5}\epsilon^{-1/5}]$.
Moreover, for each $j\in\{1,2,3,4\}$, the inequalities
\begin{equation} \label{eq:Order4DerivativeBound}
\begin{aligned}
 \frac{d}{dt}\|\partial_y^jF(t)\|_{L_y^2}
 &\le C|\boldsymbol{k}|\sum_{\ell=0}^{j-1}
                   \|\partial_y^\ell F(t)\|_{L_y^2}, \\
 \frac{d}{dt}\|\partial_y^j\eta(t)\|_{L_y^2}
 &\le C|\boldsymbol{k}|\sum_{\ell=0}^{j-1}
                   \|\partial_y^\ell\eta(t)\|_{L_y^2} 
 \end{aligned}
 \end{equation}
hold for almost every time in this interval.
\end{lemma}
\begin{proof}
The $L^2$ bounds follow from \eqref{e:dF} and conservation
of the $L_y^2$ norm for the advection equation. For $1\le j\le4$, differentiating
\eqref{e:F} $j$ times and integrating by parts gives
\[
 \begin{aligned}
 &\frac{d}{dt}\|\partial_y^jF\|_{L_y^2}^2
 +4\epsilon|\boldsymbol{k}|^2
       \|\partial_y^{j+1}F\|_{L_y^2}^2
 +2\epsilon\|\partial_y^{j+2}F\|_{L_y^2}^2\\
 &\quad=-2\operatorname{Re}\left\{
 i|\boldsymbol{k}|\sum_{\ell=1}^j\binom{j}{\ell}
 \int_{\mathbb T}(\partial_y^\ell w_{\boldsymbol{k}})
       (\partial_y^{j-\ell}F)
       \overline{\partial_y^jF}\,dy\right\}\\
 &\quad\le C|\boldsymbol{k}|\|\partial_y^jF\|_{L_y^2}
           \sum_{\ell=0}^{j-1}\|\partial_y^\ell F\|_{L_y^2},
 \end{aligned}
\]
where the term containing $w_{\boldsymbol{k}}\partial_y^jF$
has zero real part, since $w_{\boldsymbol{k}}$ is real.
We then immediately have:
\[
 \frac{d}{dt}\|\partial_y^jF\|_{L_y^2}
 \le C|\boldsymbol{k}|\sum_{\ell=0}^{j-1}
                  \|\partial_y^\ell F\|_{L_y^2},
 \qquad 1\le j\le4.
\]
The estimates for $\eta$ follow in a similar way.

\end{proof}

Lemmata~\ref{lem:dFtau_0} and~\ref{lem:2.5} imply uniform higher-derivative bounds for $F$ and $\eta$ on $[\tau_0,T_*]$.

\begin{corollary}\label{cor:2.1}
Under the assumptions of lemmata~\ref{lem:dFtau_0} and~\ref{lem:2.5},
for every $t\in[\tau_0,T_*]$ and $j\in\{1,2,3,4\}$, we have
\begin{equation} \label{eq:UniformFEtaDerivativeBound}
 \|\partial_y^jF(t)\|_{L_y^2}
 +\|\partial_y^j\eta(t)\|_{L_y^2}
 \le CH^{j/4}|\boldsymbol{k}|^{j/5}\epsilon^{-j/5}.
\end{equation}
\end{corollary}
\begin{proof}
We recall $T_*=|\boldsymbol{k}|^{-4/5}\epsilon^{-1/5}$,
$H\ge5$, and $0<\kappa_*<1$. The assumption that $\|F(\tau_0)\|=\|\eta(\tau_0)\|_{L^2_y}=1$ and \eqref{eq:L2UniformBound} imply that the $L^2$ norm of both solutions is at most one.
Next, Lemma~\ref{lem:dFtau_0} gives
\[
 \|\partial_y^jF(\tau_0)\|_{L_y^2}
 \le CH^{j/4}(|\boldsymbol{k}|T_*)^j,
 \qquad 1\le j\le4.
\]
By Lemma~\ref{lem:2.5}, for $\tau_0\le t\le T_*$,
\[
\|\partial_y^jF(t)\|_{L_y^2}
       +\|\partial_y^j\eta(t)\|_{L_y^2}
 \le2\|\partial_y^jF(\tau_0)\|_{L_y^2}
 +C|\boldsymbol{k}|\sum_{\ell=0}^{j-1}
 \int_{\tau_0}^t
 \bigl(\|\partial_y^\ell F(s)\|_{L_y^2}
       +\|\partial_y^\ell\eta(s)\|_{L_y^2}\bigr)\,ds.
\]
Since
$|\boldsymbol{k}|T_*=(|\boldsymbol{k}|/\epsilon)^{1/5}\ge1$,
\[
 H^{\ell/4}(|\boldsymbol{k}|T_*)^{\ell+1}
 \le H^{j/4}(|\boldsymbol{k}|T_*)^j,
 \qquad 0\le\ell<j\le4.
\]
Therefore, estimate \eqref{eq:UniformFEtaDerivativeBound} follows by induction on $j$ given that
$(|\boldsymbol{k}|T_*)^j=|\boldsymbol{k}|^{j/5}\epsilon^{-j/5}$.
\end{proof}

We are now able to compare the viscous and inviscid solutions.

\begin{lemma}\label{lem:inviscid-comparison}
Under the assumptions of Lemma~\ref{lem:dFtau_0}, 
the following estimate holds
\[
 \sup_{\tau_0\le t\le T_*}
 \|F(t)-\eta(t)\|_{L_y^2}^2\le C\sqrt{H\kappa_*}
\]
and
\begin{equation}\label{eq:auto:75}
 \epsilon\int_{\tau_0}^{T_*}
 \|\partial_y^2(F-\eta)(s)\|_{L_y^2}^2\,ds
 \le CH^{5/4}\kappa_*^{1/4},
\end{equation}
where $C$ depends only on $u$, and $\tau_0$ is chosen as in Lemma~\ref{lem:dFtau_0}. 
\end{lemma}

\begin{proof}
Inserting the pure advection equation  satisfied by $\eta$ into \eqref{e:F} gives that
\[
\partial_t(F-\eta)+i|\boldsymbol{k}|w_{\boldsymbol{k}}(t,y)(F-\eta)=2|\boldsymbol{k}|^2\epsilon \partial_y^2 F-\epsilon \partial_y^4 F ,\quad(F-\eta)(\tau_0)=0.
\]
Next, we multiply the above equation
by $2\overline{F-\eta}$, take real parts, and integrate
in space and time:
\begin{align}
 \|F(t)-\eta(t)\|_{L_y^2}^2
 &=-4\epsilon|\boldsymbol{k}|^2\int_{\tau_0}^t
       \|\partial_yF(s)\|_{L_y^2}^2\,ds
    -2\epsilon\int_{\tau_0}^t
       \|\partial_y^2F(s)\|_{L_y^2}^2\,ds \nonumber \\
 &\quad+4\epsilon|\boldsymbol{k}|^2\operatorname{Re}
      \int_{\tau_0}^t\int_{\mathbb T}
        \partial_yF\,\overline{\partial_y\eta}\,dy\,ds \nonumber \\
 &\quad+2\epsilon\operatorname{Re}
      \int_{\tau_0}^t\int_{\mathbb T}
        \partial_y^2F\,\overline{\partial_y^2\eta}\,dy\,ds. \nonumber
\end{align}
Dropping the non-positive terms and applying Cauchy--Schwarz's inequality
in space and time then yields
\begin{align*}
 \|F(t)-\eta(t)\|_{L_y^2}^2
 &\le4\epsilon|\boldsymbol{k}|^2
 \left(\int_{\tau_0}^t\|\partial_yF(s)\|_{L_y^2}^2\,ds\right)^{1/2}
 \left(\int_{\tau_0}^t\|\partial_y\eta(s)\|_{L_y^2}^2\,ds\right)^{1/2}\\
 &\quad+2\epsilon
 \left(\int_{\tau_0}^t\|\partial_y^2F(s)\|_{L_y^2}^2\,ds\right)^{1/2}
 \left(\int_{\tau_0}^t\|\partial_y^2\eta(s)\|_{L_y^2}^2\,ds\right)^{1/2}.
\end{align*}
By \eqref{eq:small-dissipation} and Corollary~\ref{cor:2.1},
 for every $t\in[\tau_0,T_*]$ we have that
\begin{align*}
 \|F(t)-\eta(t)\|_{L_y^2}^2
 &\le4\epsilon|\boldsymbol{k}|^2
 \left(\frac{\kappa_*}{4\epsilon|\boldsymbol{k}|^2}\right)^{1/2}
 CH^{1/4}|\boldsymbol{k}|^{1/5}\epsilon^{-1/5}T_*^{1/2}\\
 &\quad+2\epsilon\left(\frac{\kappa_*}{2\epsilon}\right)^{1/2}
 CH^{1/2}|\boldsymbol{k}|^{2/5}\epsilon^{-2/5}T_*^{1/2}\\
 &\le C\sqrt{\kappa_*}
 \left(H^{1/4}|\boldsymbol{k}|^{4/5}\epsilon^{1/5}+\sqrt H\right),
\end{align*}
where we used that $T_*=|\boldsymbol{k}|^{-4/5}\epsilon^{-1/5}$.
The low-frequency threshold implies 
$|\boldsymbol{k}|^{4/5}\epsilon^{1/5}\le K^{-4/5}\le1$.
The $L^2_y$ bound then follows as  $H\ge1$.

Corollary~\ref{cor:2.1} also gives, for $t\in[\tau_0,T_*]$,
\[
 \|\partial_y^4(F-\eta)(t)\|_{L_y^2}
 \le\|\partial_y^4F(t)\|_{L_y^2}
    +\|\partial_y^4\eta(t)\|_{L_y^2}
 \le CH|\boldsymbol{k}|^{4/5}\epsilon^{-4/5}.
\]
The interpolation inequality therefore yields
\begin{align*}
 \|\partial_y^2(F-\eta)(t)\|_{L_y^2}^2
 &\le\|F(t)-\eta(t)\|_{L_y^2}
       \|\partial_y^4(F-\eta)(t)\|_{L_y^2}\\
 &\le CH^{5/4}\kappa_*^{1/4}|\boldsymbol{k}|^{4/5}\epsilon^{-4/5},
\end{align*}
from which \eqref{eq:auto:75} follows by integrating over $[\tau_0,T_*]$ and using that
$\epsilon T_*|\boldsymbol{k}|^{4/5}\epsilon^{-4/5}=1$.
\end{proof}

\subsubsection{Phase estimates and growth of inviscid derivatives}
\label{subsubsec:inviscid-phase}

We next derive a lower bound for the time integral of
$\|\partial_y^2\eta\|_{L_y^2}^2$. This bound and the comparison
estimate in Lemma~\ref{lem:inviscid-comparison} will allow us to 
complete the proof by contradiction of Lemma~\ref{e:l_frequency} 
in Section~\ref{subsubsec:contraction-completion}.
 
We show that
the sole assumption $u\not\equiv0$ yields a positive 
lower bound on the phase, which depends on the integral of $\partial_y w_{\bk}$, uniform over the entire family
$u(y)\sin(y+\alpha_{\boldsymbol{k}})$, while the logarithmic-shift argument in \cite[Section~3.1]{He2025} treats a fixed nonconstant shear profile.
The helical shear structure rules out a constant profile in every
horizontal direction, and compactness then prevents the lower
bound from degenerating as the direction varies. Consequently,
a single time-dependent helical shear flow leads to a contradiction 
for all nonzero horizontal modes, without any
assumption that the critical points for the flow are non-degenerate.

The following lemma establishes the underlying uniform estimate
over one period measured in logarithmic time. We first observe that 
\[
 w_{\boldsymbol{k}}(e^h-1,y)
 =u(h+y)\sin(h+y+\alpha_{\boldsymbol{k}}),
\]
where we have set $h=\log(1+t)$ and the flow profile $u\in C^\infty(\mathbb T;\mathbb R)$ satisfies $u\not\equiv0$.

\begin{lemma}\label{lem:R_0}

There exist $R_0>0$ and $a_0\in(0,2\pi)$, depending only on
$u$, such that:
\begin{enumerate}[label=(\arabic*),ref=(\arabic*)]
\item For every $\boldsymbol{k}\in\mathbb Z^2\setminus\{\boldsymbol0\}$,
there exists $y_{\boldsymbol{k}}\in\mathbb T$ satisfying
\[
 \int_0^{2\pi}\partial_yw_{\boldsymbol{k}}(e^h-1,y_{\boldsymbol{k}})e^h\,dh
 =R_0.
\]
\label{i:lemR_0.1}

\item  For this $y_{\boldsymbol{k}}$ and every $h_0\in[a_0,2\pi]$,
\[
 \int_0^{h_0}\partial_yw_{\boldsymbol{k}}(e^h-1,y_{\boldsymbol{k}})e^h\,dh
 \ge\frac{R_0}{2}.
\]
\label{i:lemR_0.2}
\end{enumerate}
\end{lemma}

\begin{proof}
We set
\[
 Q(\alpha,y)=\int_0^{2\pi}
 \partial_y\bigl(u(y+h)\sin(y+h+\alpha)\bigr)e^h\,dh,
 \qquad(\alpha,y)\in\mathbb T\times\mathbb T
\]
and  first show that, for each fixed $\alpha$, there exists
$y\in\mathbb T$ such that
\begin{equation}\label{e:Q-nonzero}
 Q(\alpha,y)\ne0.
\end{equation}
Suppose instead that
\begin{equation}\label{e:Q-zero-assumption}
 Q(\alpha,y)=0,\qquad y\in\mathbb T.
\end{equation}
Then differentiating in $y$ gives
\begin{equation}\label{e:Q second-zero}
 \partial_yQ(\alpha,y)=\int_0^{2\pi}
 \partial_y^2\bigl(u(y+h)\sin(y+h+\alpha)\bigr)e^h\,dh=0.
\end{equation}
Since the profile depends on $y+h$, its $h$- and $y$-derivatives
coincide. Integration by parts and periodicity therefore yield
\begin{align*}
 Q(\alpha,y)
 &=(e^{2\pi}-1)\partial_y\bigl(u(y)\sin(y+\alpha)\bigr)
 -\int_0^{2\pi}
   \partial_y^2\bigl(u(y+h)\sin(y+h+\alpha)\bigr)e^h\,dh\\
 &=(e^{2\pi}-1)\partial_y\bigl(u(y)\sin(y+\alpha)\bigr).
\end{align*}
By \eqref{e:Q-zero-assumption}, $u(y)\sin(y+\alpha)$ must
be constant. Evaluating at $y=-\alpha$ shows that this constant
is zero. Since $\sin(y+\alpha)$ vanishes only at finitely many
points, continuity would then imply $u\equiv0$, a contradiction.
This proves \eqref{e:Q-nonzero}.

By Fubini's Theorem and periodicity,
\begin{equation}\label{e:fbni}
 \int_{\mathbb T}Q(\alpha,y)\,dy
 =\int_0^{2\pi}e^h\left(
   \int_{\mathbb T}\partial_y\bigl(u(y+h)\sin(y+h+\alpha)\bigr)\,dy
   \right)dh=0.
\end{equation}
Together with \eqref{e:Q-nonzero}, this identity implies
\[
 \min_{y\in\mathbb T}Q(\alpha,y)<0<
 P(\alpha):=\max_{y\in\mathbb T}Q(\alpha,y).
\]
To obtain a bound uniform in $\alpha$, we use continuity of $Q$
on $\mathbb T\times\mathbb T$:
\[
 |P(\alpha)-P(\alpha')|
 \le\max_{y\in\mathbb T}|Q(\alpha,y)-Q(\alpha',y)|
 \longrightarrow0\qquad\text{as }\alpha'\longrightarrow\alpha.
\]
Thus $P$ is continuous and positive on the torus, which is a compact set, and
\begin{equation}\label{e:p0-R0}
 R_0:=\frac12\min_{\alpha\in\mathbb T}P(\alpha)>0.
\end{equation}
For each $\alpha$, we have
$\min_yQ(\alpha,y)<0<R_0<P(\alpha)$. Hence the intermediate value
theorem gives the existence of a point $y(\alpha)\in\mathbb T$ such that
\begin{equation}\label{e:y-alpha}
 Q(\alpha,y(\alpha))=R_0.
\end{equation}
Taking $y_{\boldsymbol{k}}=y(\alpha_{\boldsymbol{k}})$ proves \ref{i:lemR_0.1}.

To establish \ref{i:lemR_0.2}, we let
\begin{equation}\label{e:B-def}
 B:=\sup_{\alpha\in\mathbb T,\ z\in\mathbb R}
 \left|\partial_z\bigl(u(z)\sin(z+\alpha)\bigr)\right|<\infty.
\end{equation}
Since $R_0>0$, we have $B>0$, and its definition gives
\begin{equation}\label{e:B-use}
 \left|\partial_yw_{\boldsymbol{k}}(e^h-1,y_{\boldsymbol{k}})\right|
 \le B,\qquad h\ge0.
\end{equation}
We choose $a_0\in(0,2\pi)$ so that
\begin{equation}\label{e:a0-choice}
 B(e^{2\pi}-e^{a_0})\le\frac{R_0}{2}.
\end{equation}
For $h_0\in[a_0,2\pi]$ then, using also Part \ref{i:lemR_0.1}, it follows that
\begin{align*}
 \int_0^{h_0}\partial_yw_{\boldsymbol{k}}(e^h-1,y_{\boldsymbol{k}})e^h\,dh
 &=R_0-\int_{h_0}^{2\pi}
       \partial_yw_{\boldsymbol{k}}(e^h-1,y_{\boldsymbol{k}})e^h\,dh\\
 &\ge R_0-B(e^{2\pi}-e^{h_0})
 \ge\frac{R_0}{2},
\end{align*}
where both $R_0$ and $a_0$ depend only on the profile $u$ by
\eqref{e:p0-R0}, \eqref{e:B-def}, and \eqref{e:a0-choice}.
\end{proof}

The  lemma above gives a lower bound at a suitable point
$y_{\boldsymbol{k}}$. Periodicity and translations allow us to
control the phase at every $y\in\mathbb T$.
We summarize this result in the following lemma.

\begin{lemma}\label{lem:eta_yy lb 1}
Let $H\ge5$ and $K\ge1$ be sufficiently large, depending only
on the flow profile $u$. For every $0<\epsilon\le1$,
$\boldsymbol{k}\in\mathbb Z^2\setminus\{\boldsymbol0\}$ with
$1\le|\boldsymbol{k}|\le\epsilon^{-1/4}K^{-1}$, and
$0\le\tau_0\le5T_*/H$, where
$T_*=|\boldsymbol{k}|^{-4/5}\epsilon^{-1/5}$, we have for every $y\in\mathbb T$,
\begin{align}\label{e:lb}
\int_{\tau_0}^{T_*}
\Bigl|\int_{\tau_0}^t\partial_yw_{\boldsymbol{k}}(s,y)\,ds\Bigr|^4\,dt
\ge \frac{\epsilon^{-1}}{C|\boldsymbol{k}|^4},
\end{align}
where $C>0$ depends only on $u$. 
\end{lemma}

Explicit bounds on 
$H$ and $K$ are given in \eqref{eq:auto:111},
\eqref{eq:auto:HK}, and \eqref{eq:auto:HK1} in the proof.
We have made no attempt to optimize these constants. 

\begin{proof}
We begin by recalling the constants $R_0,a_0$, the existence of which is guaranteed by Lemma~\ref{lem:R_0}, and
the constant $B$ defined in the uniform bound \eqref{e:B-def}.
The proof is divided into two steps.

\medskip
\begin{enumerate}[label={\bf Step \arabic*:}, ref={\bf Step \arabic*},wide]
\item \textbf{Lower bound at $y_{\boldsymbol{k}}$.}  \label{i:LemEta_yylb1.1}
With the change of variables $s=e^h-1$, it suffices to show that
\[
\int_{\tau_0}^{T_*}
\left|
\int_{\log(1+\tau_0)}^{\log(1+t)}
\partial_yw_{\boldsymbol{k}}(e^h-1,y_{\boldsymbol{k}})e^h\,dh
\right|^4dt
\ge \frac{\epsilon^{-1}}{C|\boldsymbol{k}|^4}.
\]

We impose the following constraints on $H$ and $K$:
\begin{equation}\label{eq:auto:111}
H\ge5e^{16\pi},\qquad K^{4/5}\ge e^{100\pi}.
\end{equation}
We next choose the smallest integer $J_-\in\mathbb N_0$ and the largest integer $J_+\in\mathbb N_0$ such that
\[
[2J_-\pi,\ 2(J_++1)\pi]\subset [\log(1+\tau_0),\log(1+T_*)].
\]
That is,
\[
J_-=\left\lceil \frac{\log(1+\tau_0)}{2\pi}\right\rceil,
\qquad
J_+=\left\lfloor \frac{\log(1+T_*)}{2\pi}\right\rfloor-1.
\]
These choices give
\begin{equation}\label{eq:auto:UL}
\begin{aligned}
1+\tau_0&\le e^{2J_-\pi}\le e^{2\pi}(1+\tau_0),\\
e^{-4\pi}(1+T_*)&\le e^{2J_+\pi}\le e^{-2\pi}(1+T_*).
\end{aligned}
\end{equation}
Since $\tau_0\le5T_*/H$ and $T_*\ge K^{4/5}$ in the
low-frequency regime, \eqref{eq:auto:111} implies
\begin{equation}\label{eq:auto:152}
\frac{e^{2J_-\pi}}{e^{2J_+\pi}}
\le e^{6\pi}\frac{1+\tau_0}{1+T_*}
\le e^{6\pi}\left(\frac{5}{H}+\frac{1}{K^{4/5}}\right)
\le2e^{-10\pi}\le e^{-8\pi}.
\end{equation}
In particular, $J_-\le J_+-4$.
For
$t\in[e^{a_0+2J_+\pi}-1,e^{2(J_++1)\pi}-1]\subset[\tau_0,T_*]$,
we then have
$\log(1+t)\in[a_0+2J_+\pi,2(J_++1)\pi]$.
We split the integral into three parts: the first over the interval from the starting time to the next period, the second over the union of all
full periods, and the third over the interval from the last full period to the final time:
\begin{align}
\left|\int_{\log(1+\tau_0)}^{\log(1+t)} \right. & \left.
 \partial_yw_{\boldsymbol{k}}(e^h-1,y_{\boldsymbol{k}})e^h\,dh\right| 
 =\left|
 \int_{\log(1+\tau_0)}^{2J_-\pi}
       \partial_yw_{\boldsymbol{k}}(e^h-1,y_{\boldsymbol{k}})e^h\,dh \right.  \nonumber \\
& \left. +\sum_{J=J_-}^{J_+-1}\int_{2J\pi}^{2(J+1)\pi}
       \partial_yw_{\boldsymbol{k}}(e^h-1,y_{\boldsymbol{k}})e^h\,dh +\int_{2J_+\pi}^{\log(1+t)}
       \partial_yw_{\boldsymbol{k}}(e^h-1,y_{\boldsymbol{k}})e^h\,dh
\right|. \label{eq:ThreeIntegrals}
\end{align}
By Lemma~\ref{lem:R_0}, the second and third integral give positive contributions. Only the first integral can be negative and make the bound smaller. Its absolute value is
at most $e^{2(J_--1)\pi}B(e^{2\pi}-1)$ by periodicity and
\eqref{e:B-def}. Consequently,
\begin{equation}\label{eq:auto:2531}
\begin{aligned}
&\left|\int_{\log(1+\tau_0)}^{\log(1+t)}
 \partial_yw_{\boldsymbol{k}}(e^h-1,y_{\boldsymbol{k}})e^h\,dh\right|\\
&\quad\ge R_0\sum_{J=J_-}^{J_+-1}e^{2J\pi}
       +\frac{R_0}{2}e^{2J_+\pi}
       -e^{2(J_--1)\pi}B(e^{2\pi}-1)\\
&\quad\ge\frac{R_0e^{2J_+\pi}}{2(e^{2\pi}-1)}
       -e^{2(J_--1)\pi}B(e^{2\pi}-1).
\end{aligned}
\end{equation}
To obtain a positive lower bound  in \eqref{eq:ThreeIntegrals}, we choose $H$ and $K$ so that
\begin{equation}\label{eq:auto:HK}
 \frac{5}{H}+\frac{1}{K^{4/5}}
 \le\frac{R_0}{4e^{6\pi}B(e^{2\pi}-1)^2}.
\end{equation}
Then \eqref{eq:auto:152} and \eqref{eq:auto:2531} give
on the same time interval,
\begin{equation}\label{eq:auto:253}
\begin{aligned}
&\left|\int_{\log(1+\tau_0)}^{\log(1+t)}
 \partial_yw_{\boldsymbol{k}}(e^h-1,y_{\boldsymbol{k}})e^h\,dh\right|\\
&\quad\ge e^{2J_+\pi}\left[
 \frac{R_0}{2(e^{2\pi}-1)}
 -e^{6\pi}\left(\frac{5}{H}+\frac{1}{K^{4/5}}\right)B(e^{2\pi}-1)
 \right]\\
&\quad\ge\frac{e^{2J_+\pi}R_0}{4(e^{2\pi}-1)}.
\end{aligned}
\end{equation}
This time interval has length
$(e^{2\pi}-e^{a_0})e^{2J_+\pi}$. Integrating over it and using
\eqref{eq:auto:UL} and $T_*^5=\epsilon^{-1}|\boldsymbol{k}|^{-4}$,
we obtain
\begin{align}
&\int_{\tau_0}^{T_*}
 \left|\int_{\log(1+\tau_0)}^{\log(1+t)}
 \partial_yw_{\boldsymbol{k}}(e^h-1,y_{\boldsymbol{k}})e^h\,dh\right|^4dt \nonumber\\
&\quad\ge(e^{2\pi}-e^{a_0})e^{2J_+\pi}
 \left(\frac{e^{2J_+\pi}R_0}{4(e^{2\pi}-1)}\right)^4
 \ge\frac{T_*^5}{C}
 =\frac{\epsilon^{-1}}{C|\boldsymbol{k}|^4}. \nonumber
\end{align}

\medskip

\item \textbf{Extension to every $y\in\mathbb T$.} \label{i:LemEta_yylb1.2}
Given any $y\in\mathbb T$, we choose $\delta_y\in[0,2\pi]$ such that
$y=y_{\boldsymbol{k}}+\delta_y\pmod{2\pi}$. By a change of variables, we then have
\begin{align}
&\int_{\log(1+\tau_0)}^{\log(1+t)}
 \partial_yw_{\boldsymbol{k}}(e^h-1,y)e^h\,dh \nonumber \\
&\quad=e^{-\delta_y}
 \int_{\log(1+\tau_0)+\delta_y}^{\log(1+t)+\delta_y}
 \partial_yw_{\boldsymbol{k}}(e^h-1,y_{\boldsymbol{k}})e^h\,dh. \nonumber
\end{align}
Within the 
shifted logarithmic time interval, we then choose starting and ending points corresponding to multiples of the period:
\[
\begin{aligned}
J_{-,y}&=\left\lceil\frac{\log(1+\tau_0)+\delta_y}{2\pi}\right\rceil
 \in[J_-,J_-+1],\\
J_{+,y}&=\left\lfloor\frac{\log(1+T_*)+\delta_y}{2\pi}\right\rfloor-1
 \in[J_+,J_++1].
\end{aligned}
\]
Thus
$[2J_{-,y}\pi,2(J_{+,y}+1)\pi]
\subset[\log(1+\tau_0)+\delta_y,\log(1+T_*)+\delta_y]$.
By \eqref{eq:auto:152},
\begin{equation}\label{eq:auto:1529}
 \frac{e^{2J_{-,y}\pi}}{e^{2J_{+,y}\pi}}
 \le e^{2\pi}\frac{e^{2J_-\pi}}{e^{2J_+\pi}}
 \le e^{8\pi}\left(\frac{5}{H}+\frac{1}{K^{4/5}}\right)
 \le2e^{-8\pi}\le e^{-6\pi},
\end{equation}
so $J_{-,y}\le J_{+,y}-3$.
For
\[
 t\in[e^{a_0+2J_{+,y}\pi-\delta_y}-1,
       e^{2(J_{+,y}+1)\pi-\delta_y}-1]\subset[\tau_0,T_*],
\]
we have
$\log(1+t)+\delta_y\in[a_0+2J_{+,y}\pi,2(J_{+,y}+1)\pi]$.
We split the shifted integral at $2J_{-,y}\pi$ and $2J_{+,y}\pi$
as in \ref{i:LemEta_yylb1.1}. The same argument used in
\eqref{eq:auto:2531} gives
\begin{equation}\label{eq:auto:2532}
\begin{aligned}
&\left|\int_{\log(1+\tau_0)+\delta_y}^{\log(1+t)+\delta_y}
 \partial_yw_{\boldsymbol{k}}(e^h-1,y_{\boldsymbol{k}})e^h\,dh\right|\\
&\quad\ge R_0\sum_{J=J_{-,y}}^{J_{+,y}-1}e^{2J\pi}
       +\frac{R_0}{2}e^{2J_{+,y}\pi}
       -e^{2(J_{-,y}-1)\pi}B(e^{2\pi}-1)\\
&\quad\ge\frac{R_0e^{2J_{+,y}\pi}}{2(e^{2\pi}-1)}
       -e^{2(J_{-,y}-1)\pi}B(e^{2\pi}-1).
\end{aligned}
\end{equation}
Next, we choose $H$ and $K$ satisfying 
\begin{equation}\label{eq:auto:HK1}
 \frac{5}{H}+\frac{1}{K^{4/5}}
 \le\frac{R_0}{4e^{8\pi}B(e^{2\pi}-1)^2}.
\end{equation}
Using \eqref{eq:auto:1529}  in \eqref{eq:auto:2532}, we obtain
\begin{equation}\label{eq:auto:153}
\begin{aligned}
&\left|\int_{\log(1+\tau_0)+\delta_y}^{\log(1+t)+\delta_y}
 \partial_yw_{\boldsymbol{k}}(e^h-1,y_{\boldsymbol{k}})e^h\,dh\right|\\
&\quad\ge e^{2J_{+,y}\pi}\left[
 \frac{R_0}{2(e^{2\pi}-1)}
 -e^{8\pi}\left(\frac{5}{H}+\frac{1}{K^{4/5}}\right)B(e^{2\pi}-1)
 \right]\\
&\quad\ge\frac{e^{2J_{+,y}\pi}R_0}{4(e^{2\pi}-1)}.
\end{aligned}
\end{equation}
We now observe that the integrand we have to control ultimately has a fourth power, so the factor $e^{-\delta_y}$ in the shifted phase, due to the change of variables, is raised
to the fourth power. At the same time, the length of the shifted time interval is
\[
 e^{2(J_{+,y}+1)\pi-\delta_y}
 -e^{a_0+2J_{+,y}\pi-\delta_y}
 =(e^{2\pi}-e^{a_0})e^{2J_{+,y}\pi-\delta_y}.
\]
Since $J_{+,y}\ge J_+$ and $0\le\delta_y\le2\pi$, we have that
\[
 e^{10J_{+,y}\pi-5\delta_y}
 \ge e^{10J_+\pi-10\pi}.
\]
Taking fourth powers in \eqref{eq:auto:153}, multiplying by  the factor $e^{-4\delta_y}$ from
the change of variables, and integrating
in time,  we then obtain from \eqref{eq:auto:UL} that 
\begin{align*}
&\int_{\tau_0}^{T_*}
 \left|\int_{\log(1+\tau_0)}^{\log(1+t)}
 \partial_yw_{\boldsymbol{k}}(e^h-1,y)e^h\,dh\right|^4dt\\
&\quad\ge(e^{2\pi}-e^{a_0})
 \left(\frac{R_0}{4(e^{2\pi}-1)}\right)^4
 e^{10J_{+,y}\pi-5\delta_y}
 \ge\frac{T_*^5}{C}
 =\frac{\epsilon^{-1}}{C|\boldsymbol{k}|^4}.
\end{align*}
Above $C$ depends only on $a_0$ and $R_0$, hence only on $u$.
This proves \eqref{e:lb} uniformly for $y\in\mathbb T$.
\end{enumerate}
\end{proof}

We apply Lemma \ref{lem:eta_yy lb 1} to the inviscid solution,
keeping track of the terms involving derivatives.

\begin{lemma}\label{lem:eta_yy lb}
Let $H\ge5$ and $K\ge1$ be sufficiently large, depending only
on the flow profile $u$. For every $0<\epsilon\le1$,
$\boldsymbol{k}\in\mathbb Z^2\setminus\{\boldsymbol0\}$ with
$1\le|\boldsymbol{k}|\le\epsilon^{-1/4}K^{-1}$, and
$0\le\tau_0\le5T_*/H$, where
$T_*=|\boldsymbol{k}|^{-4/5}\epsilon^{-1/5}$, the solution $\eta\in C^1([\tau_0,T_*];H_y^2)$ of the 
 single-mode projected advection equation
$\partial_t\eta+i|\boldsymbol{k}|w_{\boldsymbol{k}}\eta=0$
with any datum $\eta(\tau_0)\in H_y^2$ satisfies
\[
\int_{\tau_0}^{T_*}\|\partial_y^2\eta(t)\|_{L^2_y}^2\,dt
\ge \delta \epsilon^{-1}\|\eta(\tau_0)\|_{L^2_y}^2
-CT_*\|\partial_y^2\eta(\tau_0)\|_{L^2_y}^2
-C|\boldsymbol{k}|^2T_*^3\|\partial_y\eta(\tau_0)\|_{L^2_y}^2,
\]
where $\delta>0$ and $C>0$ depend only on $u$.
\end{lemma}

\begin{proof}
We set $I(t,y)=\int_{\tau_0}^t w_{\boldsymbol{k}}(s,y)\,ds$.
The inviscid solution is
\[
 \eta(t,y)=e^{-i|\boldsymbol{k}|I(t,y)}\eta(\tau_0,y),
 \qquad t\ge\tau_0.
\]
Taking two derivatives with respect to $y$ gives
\begin{align}
\partial_y^2\eta(t,y)
=&e^{-i|\boldsymbol{k}|I(t,y)}\partial_y^2\eta(\tau_0,y)
-2i|\boldsymbol{k}|\partial_yI(t,y)e^{-i|\boldsymbol{k}|I(t,y)}\partial_y\eta(\tau_0,y)
 \nonumber \\&
-i|\boldsymbol{k}|\partial_y^2I(t,y)e^{-i|\boldsymbol{k}|I(t,y)}\eta(\tau_0,y)
-|\boldsymbol{k}|^2\left( \partial_yI(t,y)\right) ^2e^{-i|\boldsymbol{k}|I(t,y)}\eta(\tau_0,y). \nonumber
\end{align}
By separating the term quadratic in $\partial_yI$, and using the elementary inequality  $|a+b|^2\ge\tfrac12|a|^2-|b|^2$ together with Cauchy--Schwarz
for the remaining three terms, it follows that
\begin{align}
|\partial_y^2\eta(t,y)|^2
\ge& \frac12|\boldsymbol{k}|^4|\partial_yI(t,y)|^4|\eta(\tau_0,y)|^2
-3|\partial_y^2\eta(\tau_0,y)|^2
 \nonumber \\&
-12|\boldsymbol{k}|^2|\partial_yI(t,y)|^2|\partial_y\eta(\tau_0,y)|^2
-3|\boldsymbol{k}|^2|\partial_y^2I(t,y)|^2|\eta(\tau_0,y)|^2.
\end{align}
Integrating over $[\tau_0,T_*]\times\mathbb T$ and applying
Fubini's Theorem then gives
\begin{equation}\label{eq:auto:042}
\begin{aligned}
\int_{\tau_0}^{T_*}\|\partial_y^2\eta(t)\|_{L^2_y}^2\,dt
\ge &\frac12|\boldsymbol{k}|^4\int_{\mathbb T}|\eta(\tau_0,y)|^2
\Bigl(\int_{\tau_0}^{T_*}|\partial_yI(t,y)|^4\,dt\Bigr)\,dy
-3T_*\|\partial_y^2\eta(\tau_0)\|_{L^2_y}^2
\\
&
-12|\boldsymbol{k}|^2\int_{\mathbb T}|\partial_y\eta(\tau_0,y)|^2
\Bigl(\int_{\tau_0}^{T_*}|\partial_yI(t,y)|^2\,dt\Bigr)\,dy
\\
&-3|\boldsymbol{k}|^2\int_{\mathbb T}|\eta(\tau_0,y)|^2
\Bigl(\int_{\tau_0}^{T_*}|\partial_y^2I(t,y)|^2\,dt\Bigr)\,dy.
\end{aligned}
\end{equation}

By Lemma~\ref{lem:eta_yy lb 1}, the first term on the right-hand side of~\eqref{eq:auto:042} satisfies
\begin{equation}\label{eq:auto:043}
\frac12|\boldsymbol{k}|^4\int_{\mathbb T}|\eta(\tau_0,y)|^2
\Bigl(\int_{\tau_0}^{T_*}|\partial_yI(t,y)|^4\,dt\Bigr)\,dy
\ge \frac{1}{2C}\epsilon^{-1}\|\eta(\tau_0)\|_{L^2_y}^2.
\end{equation}
On the other hand, the uniform bounds for
$\partial_yw_{\boldsymbol{k}}$ and $\partial_y^2w_{\boldsymbol{k}}$ already established 
give for every $y\in\mathbb T$,
\begin{equation}\label{eq:auto:044}
\int_{\tau_0}^{T_*}|\partial_yI(t,y)|^2\,dt\le CT_*^3,
\qquad
\int_{\tau_0}^{T_*}|\partial_y^2I(t,y)|^2\,dt\le CT_*^3.
\end{equation}
By substituting~\eqref{eq:auto:043} and~\eqref{eq:auto:044} into~\eqref{eq:auto:042}, we have that
\begin{equation}\label{eq:auto:045}
\begin{aligned}
\int_{\tau_0}^{T_*}\|\partial_y^2\eta(t)\|_{L^2_y}^2\,dt
\ge& \frac{1}{2C}\epsilon^{-1}\|\eta(\tau_0)\|_{L^2_y}^2
-CT_*\|\partial_y^2\eta(\tau_0)\|_{L^2_y}^2
\\&
-C|\boldsymbol{k}|^2T_*^3\|\partial_y\eta(\tau_0)\|_{L^2_y}^2
-C|\boldsymbol{k}|^2T_*^3\|\eta(\tau_0)\|_{L^2_y}^2.
\end{aligned}	\end{equation}
We fix $C\ge1$ in \eqref{eq:auto:045} and   choose $K$ large enough so that $C^2K^{-8/5}\le1/4$.
Then
\[
 C|\boldsymbol{k}|^2T_*^3
 \le CK^{-8/5}\epsilon^{-1}
 \le\frac{\epsilon^{-1}}{4C},
\]
since
\[
 \epsilon|\boldsymbol{k}|^2T_*^3
 =(|\boldsymbol{k}|T_*)^{-2}\le K^{-8/5}.
\]
Absorbing the last term in \eqref{eq:auto:045} and setting
$\delta=1/(4C)$ gives
\[
\int_{\tau_0}^{T_*}\|\partial_y^2\eta(t)\|_{L_y^2}^2\,dt
 \ge\delta\epsilon^{-1}\|\eta(\tau_0)\|_{L_y^2}^2
   -CT_*\|\partial_y^2\eta(\tau_0)\|_{L_y^2}^2
 -C|\boldsymbol{k}|^2T_*^3
       \|\partial_y\eta(\tau_0)\|_{L_y^2}^2,
\]
where $\delta>0$ depends only on $u$.
This concludes the proof.
\end{proof}

\subsubsection{Completion of the proof of Lemma~\ref{e:l_frequency}}
\label{subsubsec:contraction-completion}

We can use Lemma~\ref{lem:inviscid-comparison} to transfer the lower bound in
Lemma~\ref{lem:eta_yy lb} to $F$ and obtain a contradiction with 
condition \eqref{eq:small-dissipation} of small dissipation,
thereby completing the proof of Lemma~\ref{e:l_frequency}.

\begin{proof}[Proof of Lemma~\ref{e:l_frequency}]
We first choose $H\ge5e^{16\pi}$ sufficiently large, and then
$K\ge1$ sufficiently large so that conditions
\eqref{eq:auto:111}, \eqref{eq:auto:HK}, and
\eqref{eq:auto:HK1} hold and we can apply 
Lemma~\ref{lem:eta_yy lb}. All these conditions depend only
on the flow profile $u$. We fix $\kappa_*\in(0,1/2)$, to be chosen later.
We recall that $F(t,\cdot)=e^{\epsilon|\boldsymbol{k}|^4t}
\hat f_{\boldsymbol{k}}(t,\cdot)$ is the viscous solution of the single-mode equation. It suffices to prove that
\[
 \|F(T_*)\|_{L_y^2}^2
 \le(1-\kappa_*)\|F(0)\|_{L_y^2}^2,
\]
for non-trivial data.
By rescaling we may therefore assume $\|F(0)\|_{L_y^2}=1$.
By contradiction, we suppose that
\begin{equation}\label{eq:fz}
 \|F(T_*)\|_{L_y^2}^2>1-\kappa_*.
\end{equation}
The energy identity \eqref{e:Fi1} then gives
\eqref{eq:small-dissipation}. Hence, we can choose
$\tau_0$ as in Lemma~\ref{lem:dFtau_0}. 
We recall that $\eta$ is the inviscid solution with $\eta(\tau_0)=F(\tau_0)$, as in
Section~\ref{subsubsec:inviscid-comparison}.
The elementary inequality
\[
\|\partial_y^2\eta(t)\|_{L_y^2}^2\le 2\|\partial_y^2F(t)\|_{L_y^2}^2+2\|\partial_y^2(\eta-F)(t)\|_{L_y^2}^2,
\]
and integration from $\tau_0$ to $T_*$ give
\begin{equation}\label{eq:auto:73}
\begin{aligned}
\int_{\tau_0}^{T_*}\|\partial_y^2F(s)\|_{L_y^2}^2ds\ge \frac{1}{2}\int_{\tau_0}^{T_*}\|\partial_y^2\eta(s)\|_{L_y^2}^2ds-\int_{\tau_0}^{T_*}\|\partial_y^2(\eta-F)(s)\|_{L_y^2}^2ds=:I_1-I_2.
\end{aligned}
\end{equation}
We first estimate $I_1$. By Lemma~\ref{lem:eta_yy lb},
\begin{equation}\label{eq:auto:74}
\begin{aligned}
I_1\ge \frac{\delta}{2} \epsilon^{-1}\|\eta(\tau_0)\|_{L^2_y}^2
-CT_*\|\partial_y^2\eta(\tau_0)\|_{L^2_y}^2
-C|\boldsymbol{k}|^2T_*^3\|\partial_y\eta(\tau_0)\|_{L^2_y}^2.
\end{aligned}
\end{equation}
By \eqref{eq:fz} and monotonicity, we have that
\[
 \|\eta(\tau_0)\|_{L_y^2}^2
 =\|F(\tau_0)\|_{L_y^2}^2
 \ge\|F(T_*)\|_{L_y^2}^2>1-\kappa_*>\frac12.
\]
Using Lemma~\ref{lem:dFtau_0} and
$\epsilon|\boldsymbol{k}|^4T_*^5=1$ to simplify the two
terms in \eqref{eq:auto:74} that contain $\partial_y \eta(\tau_0)$, we obtain
\[
I_1\ge \frac{\delta}{4}\epsilon^{-1}-CH\sqrt{\kappa_*}\epsilon^{-1}-C\sqrt{H}\kappa_*^{1/4}\epsilon^{-1}.
\]
Furthermore, Lemma~\ref{lem:inviscid-comparison} gives
\[
 I_2\le CH^{5/4}\kappa_*^{1/4}\epsilon^{-1}.
\]

By combining these bounds with \eqref{eq:auto:73} and the
assumption \eqref{eq:small-dissipation} of small dissipation,  it follows that
\begin{align}
 \frac{\kappa_*}{2}
 &>\epsilon\int_{\tau_0}^{T_*}\|\partial_y^2F(s)\|_{L_y^2}^2\,ds \nonumber \\
 &\ge\frac{\delta}{4}
 -C\left(H\sqrt{\kappa_*}
       +\sqrt H\,\kappa_*^{1/4}
       +H^{5/4}\kappa_*^{1/4}\right), \nonumber
\end{align}
where $C$ depends only on $u$. Keeping $C$ fixed, we can always choose 
$0<\kappa_*<1/2$, depending on $u$ alone,  so that
\[
 \frac{\kappa_*}{2}
 +C\left(H\sqrt{\kappa_*}
       +\sqrt H\,\kappa_*^{1/4}
       +H^{5/4}\kappa_*^{1/4}\right)<\frac{\delta}{4},
\]
achieving a contradiction.
Consequently, we must have
\[
 \|F(T_*)\|_{L_y^2}^2\le(1-\kappa_*)\|F(0)\|_{L_y^2}^2
\]
for every mode with $1\le|\boldsymbol{k}|\le\epsilon^{-1/4}K^{-1}$,
after rescaling the initial datum.

Returning to $\hat f_{\boldsymbol{k}}$, we obtain
\begin{align}
 \|\hat f_{\boldsymbol{k}}(T_*,\cdot)\|_{L_y^2}^2
 &=e^{-2\epsilon|\boldsymbol{k}|^4T_*}\|F(T_*)\|_{L_y^2}^2\nonumber \\
 &\le(1-\kappa_*)\|\hat f_{\boldsymbol{k}}(0,\cdot)\|_{L_y^2}^2. \nonumber
\end{align}
This concludes the proof.
\end{proof}

\section{Application to the three-dimensional Cahn--Hilliard equation}
\label{sec:3dACHE}
We apply the enhanced dissipation estimate of
Theorem~\ref{thm:enhanced-dissipation} to the advective
Cahn--Hilliard equation (again ACHE for short), establishing a precise version of Theorem \ref{ithm:dimreduction}, which is the content of Theorem \ref{thm:1.3} below. Following the bootstrap argument of
Feng--Feng--Mazzucato--Xu~\cite{FFMX26}, we decompose the solution into its horizontal average,  which lives in the kernel of the advection operator, and its complement. Although these two components are coupled by the non-linearity, we can study them essentially separately in the long-time average due to the effect of enhanced dissipation on the second component.

In the rest of this section, we fix a profile $u$, satisfying all the hypotheses and conditions from Subsection~\ref{subsec:setup}. We also fix the Cahn number   $0<\mu\le1$ to be small. We recall that $\mu$ controls the width of the transition zones between the phases, which therefore will remain relatively small, at least initially. In fact, with the normalization used below,
the diffuse-interface width is of order $\sqrt\mu$. While all constants and
smallness thresholds appearing in what follows may depend on $\mu$, it 
is kept fixed throughout this section. We also recall that we can identify the parameter
$\nu$ with the reciprocal of the advection amplitude
$A\ge1$ by a change of time. Hence, we assume $0<\nu<1$ is sufficiently small.
We employ the flow constructed in Section~\ref{sec:linear_estimate} with
\begin{equation}\label{eq:ch-viscosity}
 \epsilon=\mu\nu,\qquad 0<\nu\le1.
\end{equation}
Here and below, we write the diffusion coefficient explicitly as
$\mu\nu$ and denote the corresponding flow and linear evolution
by $v_{\mu\nu}$ and $U_{\mu\nu}(t,s)$, respectively.
In particular, the time-dependent translation $\zeta=\zeta_{\mu\nu}$ in \eqref{eq:profile} is constructed with
$T=(\mu\nu)^{-1/5}$, and its restart period is
$2(\mu\nu)^{-1/5}$.

Throughout this section, $C$ denotes a positive constant that
may change from line to line, but depends only on $\mu$ and the
fixed torus, unless otherwise stated. In particular, $C$ is
independent of $\nu$, time, and the initial data. For the reader's
convenience, we sometimes display factors of $\mu$ explicitly
in the estimates. Since $\mu$ is fixed, these factors may also
be absorbed into $C$.

Unless otherwise specified, all spatial norms and inner products
are taken over $\T^3$. Functions of $y$ are identified with
their extensions independent of $(x_1,x_2)$. In the velocity
estimates 
$\|u\|_{W^{1,\infty}}$ will denote the full Lipschitz norm defined as usual by
\[
   \|u\|_{W^{1,\infty}} :=\|u\|_{L^\infty(\T)}+\|u'\|_{L^\infty(\T)}.
\]

For convenience, we recall here the ACHE after the time change:
\begin{equation}\label{eq:cheq}
 \partial_t c+v_{\mu\nu}(t,y)\cdot\nabla c
 +\mu\nu\Delta^2c=\nu\Delta(c^3-c),
 \qquad c(0)=c_0,
\end{equation}
where we take the initial data $c_0\in H^2(\T^3)$.

We record the following consequence of the global well-posedness
result of Feng--Feng--Iyer--Thiffeault~\cite[Proposition~2.1]{FFIT19}.

\begin{proposition}\label{prop:ch-well-posedness}
Let $0<\mu\le1$ and $0<\nu\le1$, and let $v_{\mu\nu}$ be the
flow defined by \eqref{eq:profile} with 
$\epsilon=\mu\nu$. For every $c_0\in H^2(\T^3)$,
equation~\eqref{eq:cheq} admits a unique
global strong solution with
\begin{equation}\label{eq:ch-strong-solution}
 \begin{split}
 c&\in C([0,\infty);H^2(\T^3))
       \cap L^2_{\mathrm{loc}}([0,\infty);H^4(\T^3)),\\
 \partial_t c&\in L^2_{\mathrm{loc}}([0,\infty);L^2(\T^3)).
 \end{split}
\end{equation}
Moreover, the spatial mean is conserved:
\begin{equation}\label{eq:ch-mass}
 \int_{\T^3}c(t)=\int_{\T^3}c_0,\qquad t\ge0.
\end{equation}
\end{proposition}

The regularity in \eqref{eq:ch-strong-solution} suffices to
justify the energy calculations below, using standard
approximation where necessary. Differential identities and
inequalities are understood to hold almost everywhere in time,
and their integrated forms hold over all finite time intervals.

Because the mean is conserved, without loss of generality we can assume
$\int_{\T^3}c_0=0$ to simplify the estimates.
As a matter of fact, subtracting $\bar c:= |\T|^{-3}\int_{\T^3}c_0$ in the equation introduces additional quadratic and linear terms in the
chemical potential. These terms can be treated by the same
estimates, with constants also depending on $|\bar c|$. We omit these modifications of the arguments below for brevity.

We recall the decomposition \eqref{eq:projections}:
\begin{equation}\label{eq:ch-decomposition}
 c=c_{\sslash}+c_{\neq},\qquad
 c_{\sslash}(t,y)=\frac1{|\T|^2}
 \int_{\T^2}c(t,x_1,x_2,y)\dd x_1\dd x_2.
\end{equation}
Both projections are orthogonal in $L^2$ and commute with derivatives. Hence, they preserve the regularity in
\eqref{eq:ch-strong-solution}. For $c_{\sslash}$, with slight abuse of notation we identify spaces over $\T$ with spaces over $\T^3$ for its extension constant in $(x_1,x_2)$.
Then $(c_{\neq})_{\sslash}=0$ and
$\int_\T c_{\sslash}(t,y)\dd y=0$. Subscripts on products
denote the same projections as in \eqref{eq:projections}.

Averaging
\eqref{eq:cheq} horizontally gives
\begin{equation}\label{eq:nmean}
 \partial_t c_{\sslash}
 =\nu\partial_y^2\left(
 c_{\sslash}^3-c_{\sslash}-\mu\partial_y^2c_{\sslash}
 +3c_{\sslash}(c_{\neq}^2)_{\sslash}
 +(c_{\neq}^3)_{\sslash}\right).
\end{equation}
This equation implies, in particular, that the one-dimensional $y$ average of $c_{\sslash}$ is preserved by the time evolution. Since the hypothesis $\bar{c}=0$ gives that this average is initially zero, it follows that $c_{\sslash}$ is mean free for all times. This result along with the conservation of the total mean also implies that $c_{\neq}$ has zero spatial mean for all times.

Next, by subtracting \eqref{eq:nmean} from \eqref{eq:cheq}, we obtain
\begin{equation}\label{eq:nrest}
 \partial_t c_{\neq}+v_{\mu\nu}(t,y)\cdot\nabla c_{\neq}
 +\mu\nu\Delta^2c_{\neq}
 =\nu\Delta\left[
 \left(3c_{\sslash}^2c_{\neq}
 +3c_{\sslash}c_{\neq}^2+c_{\neq}^3\right)_{\neq}
 -c_{\neq}\right].
\end{equation}
In particular,
$(c_{\sslash}^2c_{\neq})_{\sslash}=0$.
The coupled terms in both equations are those that need to be controlled.
$c_{\neq}$ forces the equation for $c_{\sslash}$, while $c_{\sslash}$ enters the coefficients of the equation for $c_{\neq}$.

As in \eqref{e:ad}, we denote the solution operator of the associated linear advection-hyperdiffusion equation (left-hand side of \eqref{eq:nrest}) by  $U_{\mu\nu}(t,s)$.
In particular, the term $-\nu\Delta c_{\neq}$ responsible for the large-scale instabilities is  retained on the right-hand side and estimated together
with the nonlinear terms. We next introduce some useful parameters
\begin{equation}\label{eq:ch-decay-scales}
 \lambda_\nu=\delta_0(\mu\nu)^{1/5},\qquad
 \tau^*=\frac4{\lambda_\nu},
\end{equation}
where $C_0$ and $\delta_0$ are given by
Theorem~\ref{thm:enhanced-dissipation}. For every
$g\in L^2(\T^3)$ and $t\ge s\ge0$, that theorem gives
\begin{equation}\label{eq:ch-linear-decay}
 \|U_{\mu\nu}(t,s)g_{\neq}\|_{L^2}
 \le C_0e^{-\lambda_\nu(t-s)}\|g_{\neq}\|_{L^2}.
\end{equation}
Since $\kappa<1/2$ in \eqref{eq:common-contraction},
\eqref{eq:ed-constants} gives $C_0<2$, and hence
\begin{equation}\label{eq:ch-linear-block}
 \|U_{\mu\nu}(s+\tau^*,s)g_{\neq}\|_{L^2}
 \le e^{-2}\|g_{\neq}\|_{L^2},\qquad s\ge0.
\end{equation}
This estimate is independent of the starting time $s$ and therefore we can iterate the contraction for the time-dependent flow in
Subsection~\ref{subsec:ch-bootstrap}.
The coefficients are independent of $x_1$ and $x_2$, so
uniqueness for the linear equation also gives
\begin{equation}\label{eq:ch-horizontal-commutation}
 \partial_{x_i}U_{\mu\nu}(t,s)g
 =U_{\mu\nu}(t,s)\partial_{x_i}g
 \qquad g\in H^1(\T^3),\quad i=1,2.
\end{equation}
For smooth data this follows by differentiation, while for $H^1$ data it follows by approximation. Consequently, the linear
estimate also applies to the horizontal derivatives. The small
quantity that controls the nonlinear terms on this time scale is
\begin{equation}\label{eq:ch-scale-separation}
 \frac\nu{\lambda_\nu}
 =\frac{\nu^{4/5}}{\delta_0\mu^{1/5}}
 \longrightarrow0\qquad\text{as }\nu\longrightarrow0
 \quad\text{with }\mu\text{ fixed}.
\end{equation}

We next derive the energy estimates for $c_{\neq}$ and its
first derivatives used in the bootstrap argument.

\subsection{A priori estimates and bootstrap assumptions}
\label{subsec:ch-apriori}

Throughout this subsection, $c$ is the strong solution of
\eqref{eq:cheq} with mean-free $H^2$ initial data.

We begin with an $L^2$ estimate for $c_{\neq}$. The cubic non-linear term is dissipative, 
while the mixed terms involve the mean gradient
$\partial_yc_{\sslash}$.

By multiplying
equation~\eqref{eq:nrest} by $2c_{\neq}$, integrating over $\T^3$,
and integrating by parts, we obtain, using also that $\nabla\cdot v_{\mu\nu}=0$,
\begin{equation}\label{eq:zeroorder1}
\frac{\dd}{\dd t}\|c_{\neq}\|_{L^2}^2
 +2\mu\nu\|\Delta c_{\neq}\|_{L^2}^2
 +6\nu\|c_{\neq}\nabla c_{\neq}\|_{L^2}^2
 =2\nu\|\nabla c_{\neq}\|_{L^2}^2
 +6\nu\langle c_{\sslash}^2c_{\neq}
             +c_{\sslash}c_{\neq}^2,\Delta c_{\neq}\rangle.
\end{equation}
In particular, the cubic term contributes
\[
 2\nu\langle c_{\neq}^3,\Delta c_{\neq}\rangle
 =-6\nu\|c_{\neq}\nabla c_{\neq}\|_{L^2}^2.
\]
Since $c_{\sslash}$ has zero $y$-mean, the one-dimensional
Sobolev--Poincar\'e inequality holds:
\[
 \|c_{\sslash}\|_{L^\infty}
 \le C\|\partial_yc_{\sslash}\|_{L^2}.
\]
For $c_{\neq}$, integration by parts and the three-dimensional
Gagliardo--Nirenberg inequality yields:
\begin{equation}\label{eq:ch-basic-interpolation}
 \|\nabla c_{\neq}\|_{L^2}^2
 \le\|c_{\neq}\|_{L^2}\|\Delta c_{\neq}\|_{L^2},
 \qquad
 \|c_{\neq}\|_{L^4}^2
 \le C\|\Delta c_{\neq}\|_{L^2}^{3/4}
       \|c_{\neq}\|_{L^2}^{5/4}.
\end{equation}
The latter homogeneous form is valid because $c_{\neq}$ has zero
spatial mean. Consequently, H\"older's and Young's inequalities
yield
\begin{align*}
 2\|\nabla c_{\neq}\|_{L^2}^2
 &\le\frac\mu3\|\Delta c_{\neq}\|_{L^2}^2
       +C\|c_{\neq}\|_{L^2}^2,\\
 6|\langle c_{\sslash}^2c_{\neq},\Delta c_{\neq}\rangle|
 &\le6\|c_{\sslash}\|_{L^\infty}^2
       \|c_{\neq}\|_{L^2}\|\Delta c_{\neq}\|_{L^2}\\
 &\le\frac\mu3\|\Delta c_{\neq}\|_{L^2}^2
       +C\|\partial_yc_{\sslash}\|_{L^2}^4
        \|c_{\neq}\|_{L^2}^2,\\
 6|\langle c_{\sslash}c_{\neq}^2,\Delta c_{\neq}\rangle|
 &\le C\|c_{\sslash}\|_{L^\infty}
       \|\Delta c_{\neq}\|_{L^2}^{7/4}
       \|c_{\neq}\|_{L^2}^{5/4}\\
 &\le\frac\mu3\|\Delta c_{\neq}\|_{L^2}^2
       +C\|\partial_yc_{\sslash}\|_{L^2}^8
        \|c_{\neq}\|_{L^2}^{10}.
\end{align*}
The last application of Young's inequality uses the conjugate
exponents $8/7$ and $8$. Substituting these
bounds into \eqref{eq:zeroorder1} and discarding the nonnegative
cubic term yields
\begin{equation}\label{eq:ineq0}
\frac{\dd}{\dd t}\|c_{\neq}\|_{L^2}^2
 +\mu\nu\|\Delta c_{\neq}\|_{L^2}^2
 \le C\nu\left(1+\|\partial_yc_{\sslash}\|_{L^2}^4\right)
       \|c_{\neq}\|_{L^2}^2
 +C\nu\|\partial_yc_{\sslash}\|_{L^2}^8
       \|c_{\neq}\|_{L^2}^{10}.
\end{equation}
Integrating \eqref{eq:ineq0} over $[s,t]$, we obtain, for every
$0\le s\le t$,
\begin{equation}\label{eq:ineq2}
 \begin{split}
 &\|c_{\neq}(t)\|_{L^2}^2
 +\mu\nu\int_s^t\|\Delta c_{\neq}(\tau)\|_{L^2}^2\dd\tau
 \le\|c_{\neq}(s)\|_{L^2}^2\\
 &\qquad+C\nu\int_s^t
 \left(1+\|\partial_yc_{\sslash}(\tau)\|_{L^2}^4\right)
 \|c_{\neq}(\tau)\|_{L^2}^2\dd\tau
 +C\nu\int_s^t
 \|\partial_yc_{\sslash}(\tau)\|_{L^2}^8
 \|c_{\neq}(\tau)\|_{L^2}^{10}\dd\tau.
 \end{split}
\end{equation}

The velocity has no vertical component, but its $y$-dependence
couples the vertical derivative to the horizontal derivatives.
Accordingly, we introduce the notation used throughout the
bootstrap argument:
\begin{equation}\label{eq:ch-first-derivatives}
 \phi_i=\partial_{x_i}c_{\neq},\quad i=1,2,
 \qquad \psi=\partial_yc_{\neq}.
\end{equation}
These functions have zero horizontal average and satisfy
\[
 \phi_i,\psi\in C([0,\infty);H^1(\T^3))
 \cap L^2_{\mathrm{loc}}([0,\infty);H^3(\T^3)),\qquad i=1,2.
\]
We will use the following forms of the Sobolev and Gagliardo--Nirenberg
inequalities for mean-zero functions on $\T^3$:
\begin{equation}\label{eq:GN2}
 \begin{aligned}
 \|f\|_{L^\infty}
 &\le C\|\Delta f\|_{L^2}^{3/4}\|f\|_{L^2}^{1/4},
 &\quad
 \|f\|_{L^\infty}
 &\le C\|\Delta f\|_{L^2}^{1/2}\|\nabla f\|_{L^2}^{1/2},\\
 \|f\|_{L^4}
 &\le C\|\nabla f\|_{L^2}^{3/4}\|f\|_{L^2}^{1/4},
 &
 \|f\|_{L^6}
 &\le C\|\nabla f\|_{L^2}.
 \end{aligned}
\end{equation}
The corresponding
one-dimensional estimate is
\begin{equation}\label{eq:ch-1d-interpolation}
 \|h\|_{L^\infty(\T)}
 \le C\|\partial_y^2h\|_{L^2(\T)}^{1/4}
       \|h\|_{L^2(\T)}^{3/4}.
\end{equation}

We now estimate the horizontal derivatives. Their equations
contain no commutator with the velocity, and the resulting
energy inequalities are homogeneous in $\phi_i$.

Differentiating \eqref{eq:nrest} horizontally eliminates the
averaged term and gives
\begin{equation}\label{eq:ch-phi-equation}
 \partial_t\phi_i+v_{\mu\nu}\cdot\nabla\phi_i
 +\mu\nu\Delta^2\phi_i
 =\nu\Delta\bigl[(3c^2-1)\phi_i\bigr].
\end{equation}
Next, we expand
$c=c_{\sslash}+c_{\neq}$ and integrate the two square terms
by parts to obtain, after multiplying equation~\eqref{eq:ch-phi-equation} by $2\phi_i$ and integrating over $\T^3$:
\begin{equation}\label{eq:phiiden}
 \begin{split}
 &\frac{\dd}{\dd t}\|\phi_i\|_{L^2}^2
 +2\mu\nu\|\Delta\phi_i\|_{L^2}^2
 +6\nu\|c_{\sslash}\nabla\phi_i\|_{L^2}^2
 +6\nu\|c_{\neq}\nabla\phi_i\|_{L^2}^2\\
 &\quad=-2\nu\langle\phi_i,\Delta\phi_i\rangle
 +12\nu\langle c_{\sslash}c_{\neq}\phi_i,\Delta\phi_i\rangle
 -12\nu\langle c_{\sslash}\partial_yc_{\sslash}\phi_i,
                    \partial_y\phi_i\rangle\\
 &\qquad\quad-12\nu\langle c_{\neq}\nabla c_{\neq}\phi_i,
                           \nabla\phi_i\rangle.
 \end{split}
\end{equation}
The scalar product in the last term includes the sum over the
three spatial components.

The first two terms are estimated by
\begin{align}
 2|\langle\phi_i,\Delta\phi_i\rangle|
 &\le\frac\mu4\|\Delta\phi_i\|_{L^2}^2
       +C\|\phi_i\|_{L^2}^2, \nonumber \\
 12|\langle c_{\sslash}c_{\neq}\phi_i,\Delta\phi_i\rangle|
 &\le\frac\mu4\|\Delta\phi_i\|_{L^2}^2
 +C\|\partial_yc_{\sslash}\|_{L^2}^2
    \|\Delta c_{\neq}\|_{L^2}^{3/2}\|c_{\neq}\|_{L^2}^{1/2}
    \|\phi_i\|_{L^2}^2. \nonumber 
\end{align}
For the remaining terms, 
the fact that
\[ 
\|\nabla\phi_i\|_{L^2}
\le\|\phi_i\|_{L^2}^{1/2}\|\Delta\phi_i\|_{L^2}^{1/2}
\]
and \eqref{eq:GN2} imply
\begin{align}
 12|\langle c_{\sslash}\partial_yc_{\sslash}\phi_i,
               \partial_y\phi_i\rangle|
 &\le C\|\partial_yc_{\sslash}\|_{L^2}^2
       \|\phi_i\|_{L^2}^{3/4}\|\Delta\phi_i\|_{L^2}^{5/4} \nonumber \\
 &\le\frac\mu4\|\Delta\phi_i\|_{L^2}^2
       +C\|\partial_yc_{\sslash}\|_{L^2}^{16/3}
         \|\phi_i\|_{L^2}^2, \nonumber \\
 12|\langle c_{\neq}\nabla c_{\neq}\phi_i,
               \nabla\phi_i\rangle|
 &\le C\|\Delta c_{\neq}\|_{L^2}^{1/2}
       \|\nabla c_{\neq}\|_{L^2}^{3/2}
       \|\phi_i\|_{L^2}^{3/4}\|\Delta\phi_i\|_{L^2}^{5/4} \nonumber \\
 &\le\frac\mu4\|\Delta\phi_i\|_{L^2}^2
       +C\|\Delta c_{\neq}\|_{L^2}^{4/3}
         \|\nabla c_{\neq}\|_{L^2}^4\|\phi_i\|_{L^2}^2. \nonumber
\end{align}
The last two applications of Young's inequality use exponents
$8/5$ and $8/3$, respectively. We substitute these estimates into
\eqref{eq:phiiden} and absorb the term 
$\mu\nu\|\Delta\phi_i\|_{L^2}^2$ to obtain for $i=1,2$,
\begin{equation}\label{eq:ineq1x}
 \begin{split}
 &\frac{\dd}{\dd t}\|\phi_i\|_{L^2}^2
 +\mu\nu\|\Delta\phi_i\|_{L^2}^2\\
 &\quad\le C\nu\Bigl(
 1+\|\partial_yc_{\sslash}\|_{L^2}^{16/3}
 +\|\partial_yc_{\sslash}\|_{L^2}^2
   \|\Delta c_{\neq}\|_{L^2}^{3/2}\|c_{\neq}\|_{L^2}^{1/2}
 +\|\Delta c_{\neq}\|_{L^2}^{4/3}
   \|\nabla c_{\neq}\|_{L^2}^4
 \Bigr)\|\phi_i\|_{L^2}^2.
 \end{split}
\end{equation}

For the vertical $y$-derivative, we have to deal with the advection term.
Differentiation in $y$ commutes with the horizontal projection,
but not with the transport operator.

We express $\partial_y^3c_{\sslash}$ in terms of the mean
chemical potential $c_{\sslash}^3-c_{\sslash}
-\mu\partial_y^2c_{\sslash}$, the  dissipation of which is controlled
by the equation for $c_{\sslash}$.
We write $v_{\mu\nu,i}$ for
the $i$th horizontal component of $v_{\mu\nu}$, $i=1,2$.
Thus \eqref{eq:nrest}
implies
\begin{equation}\label{eq:ch-psi-equation}
 \begin{split}
 \partial_t\psi+v_{\mu\nu}\cdot\nabla\psi
 +\mu\nu\Delta^2\psi
 &=-\sum_{i=1}^2(\partial_yv_{\mu\nu,i})\phi_i\\
 &\quad+\nu\Delta\Bigl[
 (3c^2-1)\psi
 +6c_{\sslash}\partial_yc_{\sslash}c_{\neq}
 +3\partial_yc_{\sslash}c_{\neq}^2\Bigr]_{\neq}.
 \end{split}
\end{equation}
Since $(\Delta\psi)_{\sslash}=0$, the averaged part of the
nonlinearity is orthogonal to  $\Delta\psi$. Then, multiplying
equation~\eqref{eq:ch-psi-equation} by $2\psi$, integrating
over $\T^3$, and integrating the quadratic terms by parts, we have that
\begin{equation}\label{eq:psiiden}
 \begin{split}
 &\frac{\dd}{\dd t}\|\psi\|_{L^2}^2
 +2\mu\nu\|\Delta\psi\|_{L^2}^2
 +6\nu\|c_{\sslash}\nabla\psi\|_{L^2}^2
 +6\nu\|c_{\neq}\nabla\psi\|_{L^2}^2\\
 &\quad=-2\sum_{i=1}^2
       \langle(\partial_yv_{\mu\nu,i})\phi_i,\psi\rangle
 -2\nu\langle\psi,\Delta\psi\rangle
 -12\nu\langle c_{\sslash}\partial_yc_{\sslash}\psi,
                         \partial_y\psi\rangle\\
 &\qquad\quad+12\nu\langle c_{\sslash}c_{\neq}
                         \partial_yc_{\sslash},\Delta\psi\rangle
 +6\nu\langle c_{\neq}^2\partial_yc_{\sslash},\Delta\psi\rangle
 +12\nu\langle c_{\sslash}c_{\neq}\psi,\Delta\psi\rangle\\
 &\qquad\quad-12\nu\langle c_{\neq}\nabla c_{\neq}\psi,
                         \nabla\psi\rangle.
 \end{split}
\end{equation}
The first term on the right can be estimated as follows by \eqref{eq:profile}:
\[
 2\left|\sum_{i=1}^2
       \langle(\partial_yv_{\mu\nu,i})\phi_i,\psi\rangle\right|
 \le2\|u\|_{W^{1,\infty}}
      (\|\phi_1\|_{L^2}+\|\phi_2\|_{L^2})\|\psi\|_{L^2}.
\]
By interpolation, 
\begin{equation}\label{eq:ch-psi-interpolation}
 \|\psi\|_{L^2}^2
 \le\|\nabla c_{\neq}\|_{L^2}^2
 \le\|\Delta c_{\neq}\|_{L^2}\|c_{\neq}\|_{L^2},
 \qquad
 \|\nabla c_{\neq}\|_{L^2}\le\|\Delta c_{\neq}\|_{L^2}.
\end{equation}
Since H\"older's and Young's inequalities, in the form used to establish
\eqref{eq:ineq1x}, also apply with $\phi_i$ replaced by $\psi$, we can choose the constants in Young's inequality so that each term listed below is bounded by factors that at most contain $(\mu/6)\|\Delta\psi\|_{L^2}^2$:
\begin{align}
 2|\langle\psi,\Delta\psi\rangle|
 &\le\frac\mu6\|\Delta\psi\|_{L^2}^2
       +C\|\Delta c_{\neq}\|_{L^2}^2, \nonumber\\
 12|\langle c_{\sslash}\partial_yc_{\sslash}\psi,
                \partial_y\psi\rangle|
&\le C\|c_{\sslash}\|_{L^{\infty}}\|\partial_yc_{\sslash}\|_{L^2}
       \|\psi\|_{L^\infty}\|\partial_y\psi\|_{L^2} \nonumber \\
&\le C\|\partial_yc_{\sslash}\|_{L^2}^2
       \left(\|\Delta\psi\|_{L^2}^{3/4}\|\psi\|_{L^2}^{1/4}\right)\|\nabla\psi\|_{L^2} \nonumber \\
&\le\frac{\mu}{6}\|\Delta\psi\|_{L^2}^2
       +C\|\partial_yc_{\sslash}\|_{L^2}^{16/3}
         \|\psi\|_{L^2}^2 \nonumber \\
&\le\frac{\mu}{6}\|\Delta\psi\|_{L^2}^2
       +C\|\partial_yc_{\sslash}\|_{L^2}^{16/3}
         \|\Delta c_{\neq}\|_{L^2}\|c_{\neq}\|_{L^2}, \nonumber \\
 12|\langle c_{\sslash}c_{\neq}\psi,\Delta\psi\rangle|
 &\le\frac\mu6\|\Delta\psi\|_{L^2}^2
       +C\|\partial_yc_{\sslash}\|_{L^2}^2
         \|\Delta c_{\neq}\|_{L^2}^{3/2}\|c_{\neq}\|_{L^2}^{1/2}
         \|\psi\|_{L^2}^2, \nonumber\\
12|\langle c_{\neq}\nabla c_{\neq}\psi,\nabla\psi\rangle|
&\le C\|c_{\neq}\|_{L^\infty}
       \|\nabla c_{\neq}\|_{L^2}
       \|\psi\|_{L^\infty}\|\nabla\psi\|_{L^2} \nonumber \\
&\le C\|\Delta c_{\neq}\|_{L^2}^{1/2}
       \|\nabla c_{\neq}\|_{L^2}^{3/2}
       \|\psi\|_{L^2}^{3/4}\|\Delta\psi\|_{L^2}^{5/4} \nonumber \\
&\le\frac{\mu}{6}\|\Delta\psi\|_{L^2}^2
       +C\|\Delta c_{\neq}\|_{L^2}^{4/3}
         \|\nabla c_{\neq}\|_{L^2}^4\|\psi\|_{L^2}^2 \nonumber \\
&\le\frac{\mu}{6}\|\Delta\psi\|_{L^2}^2
       +C\|\Delta c_{\neq}\|_{L^2}^{5/3}
         \|\nabla c_{\neq}\|_{L^2}^{10/3}
         \|c_{\neq}\|_{L^2}^{1/3}\|\psi\|_{L^2}^2, \nonumber
\end{align}
 where additionally we used the interpolation inequalities
\eqref{eq:GN2} and \eqref{eq:ch-psi-interpolation}.
We are left with estimating the two terms in  \eqref{eq:psiiden},
for which  $\partial_yc_{\sslash}$ is not paired with $\psi$. The first satisfies
\begin{align}
 12|\langle c_{\sslash}c_{\neq}\partial_yc_{\sslash},
                  \Delta\psi\rangle|
 &\le\frac\mu6\|\Delta\psi\|_{L^2}^2
       +C\|c_{\sslash}\|_{L^\infty}^2
         \|c_{\neq}\|_{L^\infty}^2
         \|\partial_yc_{\sslash}\|_{L^2}^2 \nonumber \\
 &\le\frac\mu6\|\Delta\psi\|_{L^2}^2
       +C\|\partial_yc_{\sslash}\|_{L^2}^4
         \|\Delta c_{\neq}\|_{L^2}^{3/2}\|c_{\neq}\|_{L^2}^{1/2}. \nonumber
\end{align}
For the second, we apply  \eqref{eq:GN2} and
\eqref{eq:ch-1d-interpolation} to
$\partial_yc_{\sslash}$:
\begin{equation}\label{eq:ch-mean-gradient-product}
 \begin{split}
 6|\langle c_{\neq}^2\partial_yc_{\sslash},\Delta\psi\rangle|
 &\le\frac\mu6\|\Delta\psi\|_{L^2}^2
       +C\|c_{\neq}\|_{L^4}^4
          \|\partial_yc_{\sslash}\|_{L^\infty}^2\\
 &\le\frac\mu6\|\Delta\psi\|_{L^2}^2
       +C\|\nabla c_{\neq}\|_{L^2}^3\|c_{\neq}\|_{L^2}
          \|\partial_yc_{\sslash}\|_{L^2}^{3/2}
          \|\partial_y^3c_{\sslash}\|_{L^2}^{1/2}.
 \end{split}
\end{equation}
where the last term can be bounded as follows by another energy estimate:
\begin{equation}\label{eq:ch-chemical-derivative}
 \begin{split}
 \|\partial_y^3c_{\sslash}\|_{L^2}^{1/2}
 &\le C\Bigl(
 \|\partial_y(c_{\sslash}^3-c_{\sslash}
                      -\mu\partial_y^2c_{\sslash})\|_{L^2}^{1/2}
 +\|\partial_yc_{\sslash}\|_{L^2}^{3/2}
 +\|\partial_yc_{\sslash}\|_{L^2}^{1/2}\Bigr),
 \end{split}
\end{equation}
using that $\|c_{\sslash}\|_{L^\infty}
\le C\|\partial_yc_{\sslash}\|_{L^2}$.
We substitute \eqref{eq:ch-chemical-derivative} into
\eqref{eq:ch-mean-gradient-product} and collect the estimates  in \eqref{eq:psiiden}. We can then absorb
$\mu\nu\|\Delta\psi\|_{L^2}^2$ and conclude that
\begin{equation}\label{eq:ineq1y}
 \begin{split}
 &\frac{\dd}{\dd t}\|\psi\|_{L^2}^2
 +\mu\nu\|\Delta\psi\|_{L^2}^2
 \le2\|u\|_{W^{1,\infty}}
       \bigl(\|\phi_1\|_{L^2}+\|\phi_2\|_{L^2}\bigr)
       \|\psi\|_{L^2}\\
 &\quad+C^*\nu\Bigl(
 \|\Delta c_{\neq}\|_{L^2}^{5/3}
 \|\nabla c_{\neq}\|_{L^2}^{10/3}\|c_{\neq}\|_{L^2}^{1/3}
 +\|\partial_yc_{\sslash}\|_{L^2}^2
  \|\Delta c_{\neq}\|_{L^2}^{3/2}\|c_{\neq}\|_{L^2}^{1/2}
 \Bigr)\|\psi\|_{L^2}^2\\
 &\quad+C^*\nu\Bigl[
 \|\Delta c_{\neq}\|_{L^2}^2
 +\|\partial_yc_{\sslash}\|_{L^2}^{16/3}
   \|\Delta c_{\neq}\|_{L^2}\|c_{\neq}\|_{L^2}
 +\|\partial_yc_{\sslash}\|_{L^2}^4
   \|\Delta c_{\neq}\|_{L^2}^{3/2}\|c_{\neq}\|_{L^2}^{1/2}\\
 &\qquad\qquad
 +\|\nabla c_{\neq}\|_{L^2}^3\|c_{\neq}\|_{L^2}
  \|\partial_yc_{\sslash}\|_{L^2}^{3/2}
  \Bigl(
   \|\partial_y(c_{\sslash}^3-c_{\sslash}
                    -\mu\partial_y^2c_{\sslash})\|_{L^2}^{1/2}\\
 &\hspace{67mm}
   +\|\partial_yc_{\sslash}\|_{L^2}^{3/2}
   +\|\partial_yc_{\sslash}\|_{L^2}^{1/2}
  \Bigr)\Bigr].
 \end{split}
\end{equation}
Above $C^*\ge1$ is a fixed constant depending only on $\mu$. We keep this constant fixed in the bootstrap assumptions for $\psi$.

Estimates \eqref{eq:ineq0}, \eqref{eq:ineq1x}, and
\eqref{eq:ineq1y} identify the quantities needed in the
bootstrap argument. In particular, the transport commutator in
\eqref{eq:ineq1y} carries no factor of $\nu$. Its time integral
will be controlled by enhanced dissipation of the horizontal
derivatives, together with the condition
\begin{equation}\label{eq:con}
 \|\partial_{x_i}(c_0)_{\neq}\|_{L^2}
 \le\min\{\lambda_\nu,1\},\qquad i=1,2,
\end{equation}
imposed on the initial data.
This condition is the analogue of the condition in
\cite[Theorem~1.1]{FFMX26} for the shear-flow case.
We impose \eqref{eq:con} for the remainder of this section.

Since $((c_0)_{\neq})_{\sslash}=0$, the horizontal Poincar\'e
inequality also gives
\[
 \|(c_0)_{\neq}\|_{L^2}^2
 \le\sum_{i=1}^2\|\partial_{x_i}(c_0)_{\neq}\|_{L^2}^2
 \le2\lambda_\nu^2.
\]
Thus the condition on the initial data is both a restriction on the horizontal oscillation as well as on the size of the horizontal projection initially. However, we stress again that it is not a smallness condition on the data as $c_{\sslash}$ can be arbitrarily large.

With $C^*$ fixed as in \eqref{eq:ineq1y}, we let 
$C_1=1+10C^*/\mu$, and define
\begin{equation}\label{eq:ch-bootstrap-constants}
 M_0=2\mathrm{e}^2\Bigl(
 \|\psi(0)\|_{L^2}^2
 +C_1(2+\|c_{\neq}(0)\|_{L^2})^2
 +(160\|u\|_{W^{1,\infty}})^2\Bigr),
\end{equation}
where $\mathrm{e}=\exp(1)$ is Euler's number. The constant $C_1$
depends only on $\mu$ and appears in the estimate for the time integral of
$C^*\nu\|\Delta c_{\neq}\|_{L^2}^2$. 

We are now ready to state our {\em bootstrap assumptions}. By the well-posedness of the ACHE and the conditions on the initial data, specifically \eqref{eq:ch-strong-solution} and the energy estimates
\eqref{eq:ineq0} and \eqref{eq:ineq1x}, there exists a time $t_0\in (0,\infty]$ such that the
following bootstrap estimates hold for all $0\le s\le t<t_0$:
\begin{enumerate}[label={\bf H\arabic*.}, ref=H\arabic*,itemsep=0.1in]
 \item $\|c_{\neq}(t)\|_{L^2}
 \le20e^{-\lambda_\nu(t-s)/4}\|c_{\neq}(s)\|_{L^2}$,
 \label{hyp:H1}
 
 \item $\mu\nu\int_s^t\|\Delta c_{\neq}(\tau)\|_{L^2}^2\dd\tau
 \le10\|c_{\neq}(s)\|_{L^2}^2$, \label{hyp:H2}

 \item $\|\phi_i(t)\|_{L^2}
 \le20e^{-\lambda_\nu(t-s)/4}\|\phi_i(s)\|_{L^2},
 \; i=1,2$, \label{hyp:H3}
 
 \item $\|\psi(t)\|_{L^2}^2\le M_0$.
 \label{hyp:H4}
\end{enumerate}
If $t_0$ is infinite, there is nothing else to prove. We assume therefore that $t_0$ is finite and choose $t_0$ to be the maximal time for which these assumptions hold.

We observe that, if $t_0$ is finite, continuity and the energy identity
imply that the same bounds hold at the endpoint. In particular,
\ref{hyp:H3}--\ref{hyp:H4} and \eqref{eq:con} give that
\begin{align}
 \|\nabla c_{\neq}(t)\|_{L^2}^2
 &=\|\phi_1(t)\|_{L^2}^2+\|\phi_2(t)\|_{L^2}^2
   +\|\psi(t)\|_{L^2}^2 \nonumber  \\
 &\le400\bigl(\|\phi_1(0)\|_{L^2}^2
                 +\|\phi_2(0)\|_{L^2}^2\bigr)+M_0
 \le800+M_0=:Z_0, \label{eq:Z0}
\end{align}
where $Z_0=Z_0(\mu,\allowbreak\|u\|_{W^{1,\infty}},\allowbreak
\|c_{\neq}(0)\|_{L^2},\allowbreak
\|\partial_yc_{\neq}(0)\|_{L^2})$. 
We remark that horizontal derivatives do not enter the estimate above once \eqref{eq:con} is imposed.

All time intervals in the bootstrap argument are finite and, for notational convenience, we may suppress the explicit dependence of integrands on the integration variable. 

\subsection{Uniform bounds for \texorpdfstring{$c_{\sslash}$}{the horizontal average}}
\label{subsec:ch-mean}

We observe that bootstrap assumption \ref{hyp:H2} and 
\eqref{eq:Z0} control the forcing terms in \eqref{eq:nmean}.
We use these bounds in the energy estimate for $c_{\sslash}$,
retaining the dissipation term to control the gradient of
the mean chemical potential in $L^2$ in time and space.

We recall  the definition of the free energy and apply it to the averaged component:
\begin{equation}\label{eq:ch-mean-energy}
 E[h]=\int_{\T^3}\left(\frac14(h^2-1)^2
                  +\frac\mu2|\nabla h|^2\right)\dd x_1\dd x_2\dd y,
 \qquad E_{\sslash}(t)\coloneqq E[c_{\sslash}(t)].
\end{equation}
As in the preceding subsection, functions of $y$ are viewed
as functions on $\T^3$ independent of the horizontal variables.

\begin{lemma}\label{lem:landau}
Let $c$ be the strong solution of \eqref{eq:cheq} with
mean-zero initial data $c_0\in H^2(\T^3)$.
Assume \eqref{eq:con} and \ref{hyp:H1}--\ref{hyp:H4}
on the bootstrap interval with endpoint $t_0$, and let $Z_0$
be given by \eqref{eq:Z0}. There exists a constant
$B_0=B_0(\mu,\allowbreak\|\partial_yc_{\sslash}(0)\|_{L^2},\allowbreak
Z_0,\allowbreak\|c_{\neq}(0)\|_{L^2})>0$ such that
\begin{equation}\label{eq:ch-mean-bound}
 \|\partial_yc_{\sslash}(t)\|_{L^2}^2
 +\frac\nu2\int_0^t
 \|\partial_y(c_{\sslash}^3-c_{\sslash}
                   -\mu\partial_y^2c_{\sslash})\|_{L^2}^2\dd s
 \le B_0
\end{equation}
for every $0\le t\le t_0$.
\end{lemma}

We note that  no further restrictions on
$\nu\in(0,1]$ are needed for \eqref{eq:ch-mean-bound} to hold.

\begin{proof}
We multiply equation~\eqref{eq:nmean} by
$c_{\sslash}^3-c_{\sslash}-\mu\partial_y^2c_{\sslash}$, integrate over $\T^3$, and then integrate by parts in $y$:
\begin{equation}\label{eq:ch-mean-energy-identity}
\frac{\dd}{\dd t}E_{\sslash}
 =-\nu\|\partial_y(c_{\sslash}^3-c_{\sslash}
                    -\mu\partial_y^2c_{\sslash})\|_{L^2}^2
 -\nu\Big\langle
 \bigl[\partial_y(3c_{\sslash}c_{\neq}^2+c_{\neq}^3)\bigr]_{\sslash},
 \partial_y(c_{\sslash}^3-c_{\sslash}
                    -\mu\partial_y^2c_{\sslash})\Big\rangle.
\end{equation}
Since  averaging in $(x_1,x_2)$ is an
$L^2(\T^3)$ contraction and commutes with $\partial_y$,
after some standard manipulations we obtain:
\begin{equation}\label{eq:ch-mean-forcing}
\frac{\dd}{\dd t}E_{\sslash}
 +\frac\nu2\|\partial_y(c_{\sslash}^3-c_{\sslash}
                        -\mu\partial_y^2c_{\sslash})\|_{L^2}^2
 \le C\nu\Bigl(
   \|c_{\sslash}c_{\neq}\partial_yc_{\neq}\|_{L^2}^2
  +\|c_{\neq}^2\partial_yc_{\sslash}\|_{L^2}^2
  +\|c_{\neq}^2\partial_yc_{\neq}\|_{L^2}^2\Bigr).
\end{equation}
From the definition of the free energy, it follows immediately that 
\[
 \|\partial_yc_{\sslash}(t)\|_{L^2}^2
 \le\frac2\mu E_{\sslash}(t)\le\frac2\mu\Phi(t),
\]
where we define
\begin{equation}\label{eq:ch-mean-Phi}
 \Phi(t)=E_{\sslash}(t)+\frac\nu2\int_0^t
 \|\partial_y(c_{\sslash}^3-c_{\sslash}
                   -\mu\partial_y^2c_{\sslash})\|_{L^2}^2\dd s.
\end{equation}
Moreover, 
$\|c_{\sslash}\|_{L^\infty}
\le C\|\partial_yc_{\sslash}\|_{L^2}$, given that  $c_{\sslash}$ has zero mean by
\eqref{eq:ch-mass}--\eqref{eq:ch-decomposition}.
Combining these bounds with the second  $L^\infty$ estimate
 in \eqref{eq:GN2} yields
\begin{align}
 \|c_{\sslash}c_{\neq}\partial_yc_{\neq}\|_{L^2}^2
  +\|c_{\neq}^2\partial_yc_{\sslash}\|_{L^2}^2 
 &\le C\Phi(t)\Bigl(
       \|c_{\neq}\|_{L^\infty}^2\|\nabla c_{\neq}\|_{L^2}^2
       +\|c_{\neq}\|_{L^\infty}^4\Bigr) \nonumber \\
  & \le C\Phi(t)\|\Delta c_{\neq}\|_{L^2}^2
                   \|\nabla c_{\neq}\|_{L^2}^2, \nonumber \\
 \|c_{\neq}^2\partial_yc_{\neq}\|_{L^2}^2
 \le \|c_{\neq}\|_{L^\infty}^4
       \|\partial_yc_{\neq}\|_{L^2}^2
& \le C\|\Delta c_{\neq}\|_{L^2}^2
        \|\nabla c_{\neq}\|_{L^2}^4. \nonumber
\end{align}
In the first inequality above,  we have also used Poincar\'e's estimate
$\|\nabla c_{\neq}\|_{L^2}\le\|\Delta c_{\neq}\|_{L^2}$
from \eqref{eq:ch-psi-interpolation}.
Thus \eqref{eq:ch-mean-forcing} gives
\begin{equation}\label{eq:barE}
 \Phi'(t)\le b(t)\Phi(t)+a(t),
\end{equation}
where, with a sufficiently large fixed constant $C$, we set
\[
 b(t)=C\nu\|\Delta c_{\neq}(t)\|_{L^2}^2
                 \|\nabla c_{\neq}(t)\|_{L^2}^2,
 \qquad
 a(t)=C\nu\|\Delta c_{\neq}(t)\|_{L^2}^2
                 \|\nabla c_{\neq}(t)\|_{L^2}^4.
\]
These coefficients are nonnegative and integrable on the
bootstrap interval. Indeed, \ref{hyp:H2} with $s=0$ gives
\[
 \nu\int_0^t\|\Delta c_{\neq}(s)\|_{L^2}^2\dd s
 \le\frac{10}\mu\|c_{\neq}(0)\|_{L^2}^2,
\]
which, together with $\|\nabla c_{\neq}(s)\|_{L^2}^2\le Z_0$
from \eqref{eq:Z0},  implies
\begin{subequations} \label{eq:esti}
 \begin{equation}
 \int_0^t a(s)\dd s
 \le CZ_0^2\|c_{\neq}(0)\|_{L^2}^2,
 \label{eq:estias}
 \end{equation}
 \begin{equation}
 \int_0^t b(s)\dd s
 \le CZ_0\|c_{\neq}(0)\|_{L^2}^2.
 \label{eq:estibs}
\end{equation}
\end{subequations}
Applying Gr\"onwall's inequality to \eqref{eq:barE} and using
$\Phi(0)=E_{\sslash}(0)$, we conclude that
 \begin{align}
 \Phi(t)
 &\le\left(E_{\sslash}(0)+\int_0^t a(s)\dd s\right)
             \exp\left(\int_0^t b(s)\dd s\right) \nonumber \\
 &\qquad \qquad \le\Bigl(E_{\sslash}(0)
               +CZ_0^2\|c_{\neq}(0)\|_{L^2}^2\Bigr)
             \exp\bigl(CZ_0\|c_{\neq}(0)\|_{L^2}^2\bigr).
   \label{eq:estiE}
   \end{align}
But again by Poincar\'e's inequality:
\[
 E_{\sslash}(0)
 \le C\bigl(1+\|c_{\sslash}(0)\|_{L^4}^4
               +\|\partial_yc_{\sslash}(0)\|_{L^2}^2\bigr)
 \le C\bigl(1+\|\partial_yc_{\sslash}(0)\|_{L^2}^2\bigr)^2.
\]
Finally, since $0<\mu\le1$, the left-hand side of
\eqref{eq:ch-mean-bound} is at most $(2/\mu)\Phi(t)$.
Consequently, for a sufficiently large constant $C\ge1$, we may take
\begin{equation}\label{eq:ch-B0}
 B_0=C\Bigl[
       \bigl(1+\|\partial_yc_{\sslash}(0)\|_{L^2}^2\bigr)^2
       +Z_0^2\|c_{\neq}(0)\|_{L^2}^2\Bigr]
       \exp\bigl(CZ_0\|c_{\neq}(0)\|_{L^2}^2\bigr),
\end{equation}
and conclude the proof.
\end{proof}

We will fix the constant $B_0$ as in \eqref{eq:ch-B0}  for the remainder of this section.

\subsection{Bootstrap estimates}
\label{subsec:ch-bootstrap}
We are now in a position to improve on the constants in the bootstrap assumptions on the same time interval, which we collect in corresponding {\em bootstrap estimates}.
These estimates allow us to extend the bootstrap time and iterate to conclude that the bootstrap assumptions hold for all times.

To establish the bootstrap estimates, we first combine the bound 
\eqref{eq:ch-mean-bound} with the enhanced dissipation estimate
\eqref{eq:ch-linear-block}. This step leads to an improved dissipation bound  and, correspondingly, an improved rate of decay of $c_{\neq}$. Next, we exploit these improved estimates to treat the horizontal derivatives
$\phi_i=\partial_{x_i}c_{\neq}$, $i=1,2$,
which in turn finally give control on the transport term in the equation for
$\psi$.

\begin{theorem}\label{thm:1.3}
Let $0<\mu\le1$ and let  $u$ be the flow profile as in
Subsection~\ref{subsec:setup}. Let
$c_0\in H^2(\T^3)$ have zero spatial mean.
There exists 
\[
 \nu_0=\nu_0\bigl(\mu,\delta_0,\|u\|_{W^{1,\infty}},
 \|\partial_y(c_0)_{\sslash}\|_{L^2},
 \|c_0\|_{L^2},
 \|\partial_y(c_0)_{\neq}\|_{L^2}\bigr)\in(0,1)
\]
such that, if $0<\nu\le\nu_0$ and 
condition \eqref{eq:con} on $c_0$ holds, the strong solution $c$ of
the ACHE \eqref{eq:cheq} with initial data $c_0$ satisfies for every $0\le s\le t<\infty$,
\begin{enumerate}[label={\bf B\arabic*.},ref=B\arabic*,itemsep=0.1in]
 \item $\|c_{\neq}(t)\|_{L^2}
 \le10e^{-\lambda_\nu(t-s)/4}\|c_{\neq}(s)\|_{L^2}$,
 \label{concl:B1}
 
 \item 
 $\mu\nu\int_s^t\|\Delta c_{\neq}(\tau)\|_{L^2}^2\dd\tau
 \le5\|c_{\neq}(s)\|_{L^2}^2$, \label{concl:B2}
 
 \item $\|\phi_i(t)\|_{L^2}
 \le10e^{-\lambda_\nu(t-s)/4}\|\phi_i(s)\|_{L^2},
 \; i=1,2$, \label{concl:B3}
 
 \item $\|\psi(t)\|_{L^2}^2
 \le2\mathrm{e}\Bigl(\|\psi(0)\|_{L^2}^2
       +C_1(1+\|c_{\neq}(0)\|_{L^2})^2
       +(80\|u\|_{W^{1,\infty}})^2\Bigr)
 <\frac{M_0}{\mathrm{e}},$ \label{concl:B4}
\end{enumerate}
where $\lambda_\nu$ is defined in \eqref{eq:ch-decay-scales},
and $C_1$ and $M_0$ are the constants selected in
Subsection~\ref{subsec:ch-apriori}. In addition,
\eqref{eq:ch-mean-bound} holds for every $t\ge0$, with $B_0$
given by \eqref{eq:ch-B0}.
\end{theorem}

\begin{remark}\label{rem:admissible-data}
As already noted in \cite{FFIT19}, it is possible to achieve condition \eqref{eq:con} on the initial data, while $\nu_0$ depends on the initial data itself. Indeed, while \eqref{eq:con} restricts
$(c_0)_{\neq}$ on a scale that depends on $\nu$, no smallness
is imposed on $(c_0)_{\sslash}$.
 We also remark that $\nu_0$ depends on vertical derivatives of the initial data while \eqref{eq:con}  is a condition on the horizontal derivative.
The dependence of the bounds above on $\delta_0$ highlights the effect of the linear enhanced dissipation for the fixed flow profile $u$.
\end{remark}

\begin{remark}\label{rem:general-flows}
The proof of Theorem~\ref{thm:1.3} uses the specific form of the flow only through the bound $\|\partial_y v_{\mu\nu}\|_{L^\infty}\le\|u\|_{W^{1,\infty}}$ and through the linear estimate \eqref{eq:ch-linear-decay}, which in turn depends on the specifics of the flow only through \eqref{eq:ch-linear-block} and  \eqref{eq:ch-scale-separation}, that is, $\nu/\lambda_\nu\to0$. The same argument therefore applies to any planar shear-type velocity $v(t,y)=(v_1(t,y),v_2(t,y),0)$ with $W^{2,\infty}$ norm bounded uniformly in time and in $\nu$, such that the corresponding advection-hyperdiffusion evolution satisfies an estimate of the form \eqref{eq:ch-linear-decay} with $\nu/\lambda_\nu\to0$ as $\nu\to0$. This class includes steady planar helical shear flows whenever such a quantitative estimate is available for them (cf.~\cite{FSW22}). What the time-dependent construction of Section~\ref{sec:linear_estimate} provides is the sharp rate $\lambda_\nu\sim(\mu\nu)^{1/5}$, which gives the fastest decay in \ref{concl:B1} and the largest class of admissible data via \eqref{eq:con}, for an arbitrary smooth profile $u\not\equiv0$ and without any assumption on its critical points.
\end{remark}

We split the proof of Theorem \ref{thm:1.3} into several lemmata. 
Even if not explicitly stated,  condition \eqref{eq:con} and the bootstrap assumptions
\ref{hyp:H1}--\ref{hyp:H4} are imposed throughout. We specify a threshold $\nu_j\in(0,1]$, $1\leq j\leq 5$, for the parameter $\nu$ in each of
the five lemmata below and take their minimum as $\nu_0$. For the reader's aid, we list these thresholds and the corresponding lemma where they are introduced in Table \ref{tab:ch-thresholds} later. These conditions will be explicit and their dependence on the data or other constants is the same as in the statement of Theorem~\ref{thm:1.3} for $\nu_0$. They will also not explicitly depend on time, which will allow for the bootstrap argument to hold.
To specify $\nu_j$, we use a fixed
constant $C_{\mathrm b}\ge1$, depending only on the Cahn number $\mu$, chosen large enough, as it will be clear in the proof of the lemmata.
Unlike $C$, this constant
is kept fixed throughout the subsection.

We will first establish \ref{concl:B1}--\ref{concl:B4}  on the
bootstrap interval given in Subsection~\ref{subsec:ch-apriori}.
We prove \ref{concl:B2} and a short-time bound on the $L^2$ norm of $c_{\neq}$ in Lemma \ref{lem:nu2}. Then in Lemma \ref{lem:nu3} we extend this bound to arbitrary starting times and prove \ref{concl:B1}. We repeat this strategy for horizontal derivatives in Lemma \ref{lem:nu4} and Lemma \ref{lem:nu5}, proving \ref{concl:B3} in addition. Finally, we tackle the vertical derivative in Lemma \ref{lem:ch-vertical-improvement} and prove \ref{concl:B4}, before completing the proof of Theorem \ref{thm:1.3}.

We recall from \eqref{eq:ch-decay-scales} that
$\tau^*=4/\lambda_\nu$. Smallness will be measured in terms of the ratio
 $\nu/\lambda_\nu$, which tends to zero by
\eqref{eq:ch-scale-separation}.

For later use, we note that \ref{hyp:H1} and \ref{hyp:H2} imply
\begin{equation}\label{eq:ch-time-integrals}
 \begin{split}
 \nu\int_s^t\|c_{\neq}(\tau)\|_{L^2}^2\dd\tau
 &\le800\frac{\nu}{\lambda_\nu}\|c_{\neq}(s)\|_{L^2}^2,\\
 \nu\int_s^t\|\Delta c_{\neq}(\tau)\|_{L^2}^2\dd\tau
 &\le\frac{10}{\mu}\|c_{\neq}(s)\|_{L^2}^2,
 \end{split}
\end{equation}
for all $0\le s\le t\le t_0$. 
We also have
$\|c_{\neq}(t)\|_{L^2}\le20\|c_{\neq}(0)\|_{L^2}$,
$\|\nabla c_{\neq}(t)\|_{L^2}^2\le Z_0$, and
$\|\partial_yc_{\sslash}(t)\|_{L^2}^2\le B_0$,
where again $Z_0$ and $B_0$ are given by \eqref{eq:Z0} and
\eqref{eq:ch-B0}, respectively.

For use in the next lemma, we let
\begin{equation}\label{eq:ch-threshold-1}
 \begin{aligned}
 \mathcal A_1&=1+B_0^2+B_0^4\|c_0\|_{L^2}^8,\\
 \nu_1&=\min\left\{1,\,
 \delta_0^{5/4}\mu^{1/4}
 \left(\frac{\log2}{4C_{\mathrm b}\mathcal A_1}\right)^{5/4}\right\}.
 \end{aligned}
\end{equation}

\begin{lemma}\label{lem:nu2}
Let $\nu_1\in(0,1]$ be defined by \eqref{eq:ch-threshold-1}.
Then, for every
$0<\nu\le\nu_1$, \ref{concl:B2} holds on
the bootstrap interval. Moreover,
\begin{equation}\label{eq:ch-short-growth}
 \|c_{\neq}(t)\|_{L^2}^2
 \le2\|c_{\neq}(s)\|_{L^2}^2
 \qquad
 (0\le s\le t\le t_0,\quad t-s\le\tau^*).
\end{equation}
\end{lemma}

\begin{proof}
From  \eqref{eq:ineq0}, using the estimates above, we have 
\begin{equation}\label{eq:ch-bootstrap-basic-energy}
 \begin{split}
 \frac{\dd}{\dd t}\|c_{\neq}\|_{L^2}^2
 +\mu\nu\|\Delta c_{\neq}\|_{L^2}^2
 &\le C\nu\bigl(1+B_0^2
           +B_0^4\|c_{\neq}(0)\|_{L^2}^8\bigr)
           \|c_{\neq}\|_{L^2}^2.
 \end{split}
\end{equation}
Integrating and applying \eqref{eq:ch-time-integrals} gives
\begin{equation} \label{eq:DissipationBound}
 \mu\nu\int_s^t\|\Delta c_{\neq}\|_{L^2}^2\dd\tau
 \le\Bigl[1+C_{\mathrm b}\frac{\nu}{\lambda_\nu}
       \bigl(1+B_0^2+B_0^4\|c_{\neq}(0)\|_{L^2}^8\bigr)\Bigr]
       \|c_{\neq}(s)\|_{L^2}^2.
\end{equation}
Gr\"onwall's inequality applied
directly to \eqref{eq:ch-bootstrap-basic-energy} also yields
\begin{equation} \label{eq:GrowthBound}
 \|c_{\neq}(t)\|_{L^2}^2
 \le \exp\Bigl[
 C_{\mathrm b}\nu(t-s)\bigl(1+B_0^2+B_0^4\|c_{\neq}(0)\|_{L^2}^8\bigr)
 \Bigr]\|c_{\neq}(s)\|_{L^2}^2.
\end{equation}
By \eqref{eq:ch-scale-separation}, $\nu\le\nu_1$ implies
$\nu/\lambda_\nu\le\log2/(4C_{\mathrm b}\mathcal A_1)$.
The multiplicative factor in \eqref{eq:DissipationBound} is therefore less than
$5$, while the exponent in \eqref{eq:GrowthBound} is at most
$\log2$ when $t-s\le\tau^*=4/\lambda_\nu$.
This proves both assertions.
This argument also applies when $c_{\neq}(s)=0$.
\end{proof}

This lemma will be used in what follows on time intervals of less than one complete iteration of length $\tau^*$.
On each interval of length $\tau^*$, in the next lemma we obtain a decay estimate in $L^2$ by comparing
the nonlinear solution to the corresponding solution of the linear equation.
We first define the second threshold $\nu_2$ as
\begin{equation}\label{eq:ch-threshold-2}
 \begin{aligned}
 &\nu_2=\min\left\{1,\,
 \delta_0^{5/4}\mu^{1/4}
 \left(\frac{(e^{-1}-e^{-2})^2}{C_{\mathrm b}\mathcal A_2}\right)^5\right\},\\
 &\text{where } \mathcal A_2=1+B_0^2+B_0\|c_0\|_{L^2}^2+Z_0^2.
 \end{aligned}
\end{equation}

\begin{lemma}\label{lem:nu3}
Let $\nu_2\in(0,1]$ be defined by \eqref{eq:ch-threshold-2}.
Then, for every
$0<\nu\le\nu_2$,
\begin{equation}\label{eq:ch-block-contraction}
 \|c_{\neq}(s+\tau^*)\|_{L^2}
 \le e^{-1}\|c_{\neq}(s)\|_{L^2}
 \qquad (0\le s,\quad s+\tau^*\le t_0).
\end{equation}
If also $\nu\le\nu_1$, then \ref{concl:B1} holds on the
bootstrap interval.
\end{lemma}

\begin{proof}
We fix $0\le s$ with $s+\tau^*\le t_0$ and, for $t\ge s$, set
\[
 c_1(t)=U_{\mu\nu}(t,s)c_{\neq}(s),
 \qquad c_2(t)=c_{\neq}(t)-c_1(t).
\]
Both functions have zero horizontal average. By
\eqref{eq:nrest}, $c_2$  satisfies
\begin{equation}\label{eq:n2}
\partial_tc_2+v_{\mu\nu}\cdot\nabla c_2+\mu\nu\Delta^2c_2
 =\nu\Delta\Bigl[
  (3c_{\sslash}^2c_{\neq}
   +3c_{\sslash}c_{\neq}^2+c_{\neq}^3)_{\neq}-c_{\neq}
 \Bigr],
 \qquad c_2(s)=0.
\end{equation}
Multiplying equation~\eqref{eq:n2} by $2c_2$, integrating
over $\T^3$, and using that the horizontal projection is a contraction  then give
\begin{align}
 \frac{\dd}{\dd t}\|c_2\|_{L^2}^2
 +\mu\nu\|\Delta c_2\|_{L^2}^2
 &\le C\nu\Bigl(
 \|c_{\neq}\|_{L^2}^2
 +\|c_{\sslash}\|_{L^\infty}^4\|c_{\neq}\|_{L^2}^2\nonumber\\
 &\qquad\quad
 +\|c_{\sslash}\|_{L^\infty}^2\|c_{\neq}\|_{L^4}^4
 +\|c_{\neq}\|_{L^6}^6\Bigr)\nonumber\\
 &\le C\nu\Bigl(
 (1+B_0^2)\|c_{\neq}\|_{L^2}^2
 +B_0\|\Delta c_{\neq}\|_{L^2}^{3/2}
       \|c_{\neq}\|_{L^2}^{5/2}\nonumber\\
 &\qquad\quad
 +Z_0^2\|\Delta c_{\neq}\|_{L^2}\|c_{\neq}\|_{L^2}
 \Bigr). \nonumber
\end{align}
Above we have used \eqref{eq:ch-basic-interpolation},
\eqref{eq:GN2}, and the bound
\[
 \|c_{\neq}\|_{L^6}^6
 \le C\|\nabla c_{\neq}\|_{L^2}^6
 \le C Z_0^2\|\Delta c_{\neq}\|_{L^2}\|c_{\neq}\|_{L^2}.
\]
We integrate in time and observe that  H\"older's inequality and
\ref{hyp:H1}--\ref{hyp:H2} imply
\begin{align}
 &\nu\int_s^{s+\tau^*}
       \|\Delta c_{\neq}\|_{L^2}^{3/2}
       \|c_{\neq}\|_{L^2}^{5/2}\dd\tau \nonumber \\
 &\quad\le
 \left(\nu\int_s^{s+\tau^*}\|\Delta c_{\neq}\|_{L^2}^2\dd\tau
 \right)^{3/4}
 \left(\nu\int_s^{s+\tau^*}\|c_{\neq}\|_{L^2}^{10}\dd\tau
 \right)^{1/4} \nonumber\\
 &\quad\le
 C\left(\frac{\nu}{\lambda_\nu}\right)^{1/4}
       \|c_{\neq}(s)\|_{L^2}^4 \le
 C\left(\frac{\nu}{\lambda_\nu}\right)^{1/4}
       \|c_{\neq}(0)\|_{L^2}^2\|c_{\neq}(s)\|_{L^2}^2, \nonumber
\end{align}
while by Cauchy--Schwarz and
\eqref{eq:ch-time-integrals} it follows that
\begin{align}
 \nu\int_s^{s+\tau^*}
       \|\Delta c_{\neq}\|_{L^2}\|c_{\neq}\|_{L^2}\dd\tau
 &\le
 \left(\nu\int_s^{s+\tau^*}\|\Delta c_{\neq}\|_{L^2}^2\dd\tau\right)^{1/2}
 \left(\nu\int_s^{s+\tau^*}\|c_{\neq}\|_{L^2}^2\dd\tau\right)^{1/2} \nonumber\\
 &\le C\left(\frac{\nu}{\lambda_\nu}\right)^{1/2}
          \|c_{\neq}(s)\|_{L^2}^2. \nonumber
\end{align}
Consequently we have
\begin{equation}\label{eq:ch-comparison-error}
 \begin{split}
 \|c_2(s+\tau^*)\|_{L^2}^2
 &\le C_{\mathrm b}\Biggl[
 (1+B_0^2)\frac{\nu}{\lambda_\nu}
 +B_0\left(\frac{\nu}{\lambda_\nu}\right)^{1/4}
       \|c_{\neq}(0)\|_{L^2}^2\\
 &\hspace{23mm}
 +Z_0^2\left(\frac{\nu}{\lambda_\nu}\right)^{1/2}
 \Biggr]\|c_{\neq}(s)\|_{L^2}^2.
 \end{split}
\end{equation}
But   $\nu/\lambda_\nu\le1$ for $\nu\le\nu_2$.
Thus the coefficient in \eqref{eq:ch-comparison-error} is at most
\[
 C_{\mathrm b}\mathcal A_2
 \left(\frac{\nu}{\lambda_\nu}\right)^{1/4}
 \le(e^{-1}-e^{-2})^2.
\]
Combining this bound with \eqref{eq:ch-linear-block} gives
\eqref{eq:ch-block-contraction}.

We now assume in addition that $\nu\le\nu_1$. For arbitrary
$0\le s\le t\le t_0$, we let
$N=\lfloor(t-s)/\tau^*\rfloor\in\mathbb N_0$. An iteration of
\eqref{eq:ch-block-contraction}, followed by an application of 
\eqref{eq:ch-short-growth} on incomplete time intervals, then gives
\[
 \|c_{\neq}(t)\|_{L^2}
 \le\sqrt2e^{-N}\|c_{\neq}(s)\|_{L^2}
 \le\sqrt2e\,e^{-\lambda_\nu(t-s)/4}\|c_{\neq}(s)\|_{L^2}.
\]
Since $\sqrt2e<10$, this proves \ref{concl:B1}, including
the case $N=0$.
\end{proof}

We next treat the horizontal derivatives. Their $L^2$ bound  follows from \eqref{eq:ineq1x}.
We again first define the relevant threshold for $\nu$ as:
\begin{equation}\label{eq:ch-threshold-3}
 \begin{aligned}
 &\nu_3=\min\left\{1,\,
 \delta_0^{5/4}\mu^{1/4}
 \left(\frac{\log2}{C_{\mathrm b}\mathcal A_3}\right)^5\right\}, \\
 &\text{where }  \mathcal A_3=1+B_0^{8/3}
 +B_0\|c_0\|_{L^2}^2
 +Z_0^2\|c_0\|_{L^2}^{4/3}.
 \end{aligned}
\end{equation}

\begin{lemma}\label{lem:nu4}
Let $\nu_3\in(0,1]$ be defined by \eqref{eq:ch-threshold-3}.
Then, for every
$0<\nu\le\nu_3$ and $i=1,2$,
\begin{equation}\label{eq:ch-phi-short-growth}
 \|\phi_i(t)\|_{L^2}^2
 \le2\|\phi_i(s)\|_{L^2}^2
 \qquad
 (0\le s\le t\le t_0,\quad t-s\le\tau^*).
\end{equation}
\end{lemma}

\begin{proof}
We apply  Lemma~\ref{lem:landau} and employ \eqref{eq:Z0} 
in \eqref{eq:ineq1x} to find that
\begin{equation}\label{eq:ch-phi-growth-coefficient}
 \begin{split}
 \frac{\dd}{\dd t}\|\phi_i\|_{L^2}^2
 &\le C\nu\Bigl[
 1+B_0^{8/3}
 +B_0\|\Delta c_{\neq}\|_{L^2}^{3/2}\|c_{\neq}\|_{L^2}^{1/2}
 +Z_0^2\|\Delta c_{\neq}\|_{L^2}^{4/3}
 \Bigr]\|\phi_i\|_{L^2}^2.
 \end{split}
\end{equation}
For any  $0\le s\le t\le t_0$, H\"older's inequality
and \eqref{eq:ch-time-integrals} give
\begin{align*}
 \nu\int_s^t\|\Delta c_{\neq}\|_{L^2}^{3/2}
                 \|c_{\neq}\|_{L^2}^{1/2}\dd\tau
 &\le
 \left(\nu\int_s^t\|\Delta c_{\neq}\|_{L^2}^2\dd\tau\right)^{3/4}
 \left(\nu\int_s^t\|c_{\neq}\|_{L^2}^2\dd\tau\right)^{1/4}\\
 &\le C\left(\frac{\nu}{\lambda_\nu}\right)^{1/4}
             \|c_{\neq}(0)\|_{L^2}^2.
\end{align*}
If $t-s\le\tau^*$, we also have
\begin{align*}
 \nu\int_s^t\|\Delta c_{\neq}\|_{L^2}^{4/3}\dd\tau
 &\le \bigl(\nu(t-s)\bigr)^{1/3}
 \left(\nu\int_s^t\|\Delta c_{\neq}\|_{L^2}^2\dd\tau\right)^{2/3}\\
 &\le C\left(\frac{\nu}{\lambda_\nu}\right)^{1/3}
             \|c_{\neq}(0)\|_{L^2}^{4/3}.
\end{align*}
Consequently, 
\begin{equation}\label{eq:ch-phi-growth-integral}
 C_{\mathrm b}\Biggl[
 (1+B_0^{8/3})\frac{\nu}{\lambda_\nu}
 +B_0\left(\frac{\nu}{\lambda_\nu}\right)^{1/4}
        \|c_{\neq}(0)\|_{L^2}^2
 +Z_0^2\left(\frac{\nu}{\lambda_\nu}\right)^{1/3}
        \|c_{\neq}(0)\|_{L^2}^{4/3}
 \Biggr].
\end{equation}
Now, if $\nu\le\nu_3$, then $\nu/\lambda_\nu\le1$, and
\eqref{eq:ch-phi-growth-integral} is bounded by
$C_{\mathrm b}\mathcal A_3(\nu/\lambda_\nu)^{1/4}\le\log2$.
Gr\"onwall's inequality proves
\eqref{eq:ch-phi-short-growth} without requiring
$\|\phi_i(s)\|_{L^2}$ to be nonzero.
\end{proof}

We are now in the position to establish \ref{concl:B3}. We will need to define a corresponding threshold $\nu_4$ in a manner similar to $\nu_1$ and $\nu_2$:
\begin{equation}\label{eq:ch-threshold-4}
 \begin{aligned}
 \nu_4&=\min\left\{1,\,
 \delta_0^{5/4}\mu^{1/4}
 \left(\frac{(e^{-1}-e^{-2})^2}{eC_{\mathrm b}\mathcal A_4}\right)^5\right\}, \\
 &\text{where } \mathcal A_4=1+B_0^2+B_0\|c_{\neq}(0)\|_{L^2}^2
 +Z_0^{3/2}\|c_0\|_{L^2}
 +Z_0^2\|c_0\|_{L^2}^{4/3}.
 \end{aligned}
\end{equation}

\begin{lemma}\label{lem:nu5}
Let $\nu_4\in(0,1]$ be defined by \eqref{eq:ch-threshold-4}.
Then, for every
$0<\nu\le\min\{\nu_3,\nu_4\}$ and $i=1,2$,
\begin{equation}\label{eq:ch-phi-block-contraction}
 \|\phi_i(s+\tau^*)\|_{L^2}
 \le e^{-1}\|\phi_i(s)\|_{L^2}
 \qquad (0\le s,\quad s+\tau^*\le t_0).
\end{equation}
Consequently, \ref{concl:B3} holds on the bootstrap interval.
\end{lemma}

\begin{proof}
We fix $0\le s$ with $s+\tau^*\le t_0$. For $i=1,2$ and $t\ge s$,
we let
\[
 \phi_{i,1}(t)=U_{\mu\nu}(t,s)\phi_i(s),
 \qquad \phi_{i,2}(t)=\phi_i(t)-\phi_{i,1}(t),
\]
so that $\phi_{i,2}$ is a residual that measures the difference between the linear and nonlinear solutions at the level of $\phi_i$.
The energy identity for the linear equation implies
\begin{equation}\label{eq:phii1esti}
 \|\phi_{i,1}(t)\|_{L^2}^2
 +2\mu\nu\int_s^t\|\Delta\phi_{i,1}(\tau)\|_{L^2}^2\dd\tau
 \le\|\phi_i(s)\|_{L^2}^2,\qquad t\ge s.
\end{equation}
By \eqref{eq:ch-phi-equation}, the residual satisfies
\begin{equation}\label{eq:phii2}
\partial_t\phi_{i,2}
 +v_{\mu\nu}\cdot\nabla\phi_{i,2}+\mu\nu\Delta^2\phi_{i,2}
 =\nu\Delta\bigl[(3c^2-1)\phi_i\bigr],
 \qquad\phi_{i,2}(s)=0,
\end{equation}
where all terms have zero horizontal average.
We integrate the cubic term involving $\phi_{i,2}$ by parts first.
The term containing $c_{\neq}^2\phi_i$ is split as
\[
6\nu\langle c_{\neq}^2\phi_i,\Delta\phi_{i,2}\rangle
 =6\nu\langle c_{\neq}^2\phi_{i,1},\Delta\phi_{i,2}\rangle
 -12\nu\langle
 c_{\neq}\nabla c_{\neq}\phi_{i,2},\nabla\phi_{i,2}\rangle
 -6\nu\|c_{\neq}\nabla\phi_{i,2}\|_{L^2}^2.
\]
For the first term on the right-hand side, Sobolev interpolation gives
\begin{align}
 \|c_{\neq}^2\phi_{i,1}\|_{L^2}^2
 &\le \|c_{\neq}\|_{L^6}^4\|\phi_{i,1}\|_{L^6}^2 \nonumber \\
 &\le C\|\nabla c_{\neq}\|_{L^2}^4
          \|\nabla\phi_{i,1}\|_{L^2}^2 \nonumber \\
 &\le C\|\Delta c_{\neq}\|_{L^2}^{1/2}
         \|\nabla c_{\neq}\|_{L^2}^3\|c_{\neq}\|_{L^2}^{1/2}
         \|\Delta\phi_{i,1}\|_{L^2}\|\phi_{i,1}\|_{L^2}, \nonumber
\end{align}
where in the last step we used \eqref{eq:ch-psi-interpolation}.
For the second term on the right-hand side, the estimates used in deriving
\eqref{eq:ineq1x} give
\begin{align*}
 12|\langle c_{\neq}\nabla c_{\neq}\phi_{i,2},
                          \nabla\phi_{i,2}\rangle|
 &\le C\|\Delta c_{\neq}\|_{L^2}^{1/2}
        \|\nabla c_{\neq}\|_{L^2}^{3/2}
        \|\phi_{i,2}\|_{L^2}^{3/4}
        \|\Delta\phi_{i,2}\|_{L^2}^{5/4}\\
 &\le\frac{\mu}{3}\|\Delta\phi_{i,2}\|_{L^2}^2
    +C\|\Delta c_{\neq}\|_{L^2}^{4/3}
       \|\nabla c_{\neq}\|_{L^2}^4\|\phi_{i,2}\|_{L^2}^2.
\end{align*}
For the remaining terms, we recall that 
$\|c_{\sslash}\|_{L^\infty}^2\le CB_0$ by 
Lemma~\ref{lem:landau} and we apply the one-dimensional
Sobolev--Poincar\'e inequality. The first $L^\infty$ estimate
in \eqref{eq:GN2} and Young's inequality then give
\begin{align}
 &2\nu\left|\left\langle
 (3c_{\sslash}^2-1)\phi_i+6c_{\sslash}c_{\neq}\phi_i,
 \Delta\phi_{i,2}\right\rangle\right| \nonumber\\
 &\quad\le\frac{\mu\nu}{3}\|\Delta\phi_{i,2}\|_{L^2}^2
 +C\nu\Bigl(1+B_0^2
       +B_0\|\Delta c_{\neq}\|_{L^2}^{3/2}
             \|c_{\neq}\|_{L^2}^{1/2}\Bigr)\|\phi_i\|_{L^2}^2, \nonumber\\
 &6\nu|\langle c_{\neq}^2\phi_{i,1},\Delta\phi_{i,2}\rangle| \nonumber\\
 &\quad\le\frac{\mu\nu}{3}\|\Delta\phi_{i,2}\|_{L^2}^2
       +C\nu\|c_{\neq}^2\phi_{i,1}\|_{L^2}^2. \nonumber
\end{align}
By combining these estimates, it follows that
\begin{equation}\label{eq:phii2esti}
 \begin{split}
 &\frac{\dd}{\dd t}\|\phi_{i,2}\|_{L^2}^2
       +\mu\nu\|\Delta\phi_{i,2}\|_{L^2}^2\\
 &\quad\le C\nu\Bigl(
 1+B_0^2+B_0\|\Delta c_{\neq}\|_{L^2}^{3/2}
                      \|c_{\neq}\|_{L^2}^{1/2}
 \Bigr)\|\phi_i\|_{L^2}^2\\
 &\qquad+C\nu\|\Delta c_{\neq}\|_{L^2}^{1/2}
           \|\nabla c_{\neq}\|_{L^2}^3\|c_{\neq}\|_{L^2}^{1/2}
           \|\Delta\phi_{i,1}\|_{L^2}\|\phi_{i,1}\|_{L^2}\\
 &\qquad+C\nu\|\Delta c_{\neq}\|_{L^2}^{4/3}
           \|\nabla c_{\neq}\|_{L^2}^4\|\phi_{i,2}\|_{L^2}^2.
 \end{split}
\end{equation}
Then Lemma~\ref{lem:nu4} implies that, integrating  the first term on the right-hand side of
\eqref{eq:phii2esti} over the time interval $[s,s+\tau^*]$, we gain at most
\[
 C\Biggl[
 (1+B_0^2)\frac{\nu}{\lambda_\nu}
 +B_0\left(\frac{\nu}{\lambda_\nu}\right)^{1/4}
       \|c_{\neq}(0)\|_{L^2}^2
 \Biggr]\|\phi_i(s)\|_{L^2}^2.
\]
For the second term, applying Cauchy--Schwarz twice and then
\eqref{eq:ch-time-integrals} and \eqref{eq:phii1esti} gives
\begin{align*}
 &\nu\int_s^{s+\tau^*}
 \|\Delta c_{\neq}\|_{L^2}^{1/2}
 \|\nabla c_{\neq}\|_{L^2}^3\|c_{\neq}\|_{L^2}^{1/2}
 \|\Delta\phi_{i,1}\|_{L^2}\|\phi_{i,1}\|_{L^2}\dd\tau\\
 &\quad\le Z_0^{3/2}\|\phi_i(s)\|_{L^2}
 \left(\nu\int_s^{s+\tau^*}
       \|\Delta c_{\neq}\|_{L^2}\|c_{\neq}\|_{L^2}\dd\tau
 \right)^{1/2}
 \left(\nu\int_s^{s+\tau^*}\|\Delta\phi_{i,1}\|_{L^2}^2\dd\tau
 \right)^{1/2}\\
 &\quad\le
 C Z_0^{3/2}\left(\frac{\nu}{\lambda_\nu}\right)^{1/4}
       \|c_{\neq}(0)\|_{L^2}\|\phi_i(s)\|_{L^2}^2.
\end{align*}
Finally, by Gr\"onwall's lemma applied to \eqref{eq:phii2esti} we obtain:
\begin{equation}\label{eq:phi2gron}
 \begin{split}
 \|\phi_{i,2}(s+\tau^*)\|_{L^2}^2
 &\le C_{\mathrm b}\|\phi_i(s)\|_{L^2}^2
 \exp\Biggl[
 C_{\mathrm b} Z_0^2\left(\frac{\nu}{\lambda_\nu}\right)^{1/3}
              \|c_{\neq}(0)\|_{L^2}^{4/3}
 \Biggr]\\
 &\quad\times\Biggl[
 (1+B_0^2)\frac{\nu}{\lambda_\nu}
 +\left(\frac{\nu}{\lambda_\nu}\right)^{1/4}
 \Bigl(B_0\|c_{\neq}(0)\|_{L^2}^2
       +Z_0^{3/2}\|c_{\neq}(0)\|_{L^2}\Bigr)
 \Biggr],
 \end{split}
\end{equation}
since integrating the coefficient of
$\|\phi_{i,2}\|_{L^2}^2$ gives an upper bound
\[
 C\nu\int_s^{s+\tau^*}
       \|\Delta c_{\neq}\|_{L^2}^{4/3}
       \|\nabla c_{\neq}\|_{L^2}^4\dd\tau
 \le C Z_0^2\left(\frac{\nu}{\lambda_\nu}\right)^{1/3}
               \|c_{\neq}(0)\|_{L^2}^{4/3}.
\]
These bounds also hold when the upper endpoint is replaced
by any $t\in[s,s+\tau^*]$.

Next,  $\nu/\lambda_\nu\le1$ if $\nu\le\nu_4$ and
\[
 C_{\mathrm b}\mathcal A_4
 \left(\frac{\nu}{\lambda_\nu}\right)^{1/4}
 \le\frac{(e^{-1}-e^{-2})^2}{e}<1.
\]
We can hence estimate the multiplicative factors in \eqref{eq:phi2gron}
and establish \eqref{eq:ch-phi-block-contraction} via the triangle inequality, given that 
\eqref{eq:ch-linear-block} applies to $\phi_i(s)$. 
Iterating over intervals
of length $\tau^*$ and applying
\eqref{eq:ch-phi-short-growth} on the final interval of length less than $\tau^\ast$ proves \ref{concl:B3}, as in the proof of Lemma~\ref{lem:nu3}.
\end{proof}

It remains to improve the bound for $\psi$. Unlike the other
terms in \eqref{eq:ineq1y}, its transport term is not
multiplied by $\nu$. The decay in \ref{concl:B3}, together
with the condition on the initial data, give a uniform bound on its integral in time.
Once again, we define first the last threshold $\nu_5$ as before:
\begin{equation}\label{eq:ch-threshold-5}
 \begin{aligned}
 &\nu_5=\min\left\{1,\,
 \delta_0^{5/4}\mu^{1/4}
 (C_{\mathrm b}\mathcal A_5)^{-15/2}\right\},\\
 &\text{where } \mathcal A_5=1+
 (B_0^{8/3}+B_0^2+Z_0^{5/3}+B_0)\|c_0\|_{L^2}^2
 +(B_0^{3/2}+2B_0)Z_0^{3/2}\|c_0\|_{L^2}.
 \end{aligned}
\end{equation}

\begin{lemma}\label{lem:ch-vertical-improvement}
Let $\nu_5\in(0,1]$ be defined by \eqref{eq:ch-threshold-5}.
Then
\ref{concl:B4} holds for every
$0<\nu\le\min\{\nu_3,\nu_4,\nu_5\}$  and for every  $t\in[0,t_0]$.
\end{lemma}

\begin{proof}
The assumption $\nu\le\nu_5$ implies $\nu/\lambda_\nu\le1$ and
\begin{equation}\label{eq:ch-vertical-smallness}
 C_{\mathrm b}\mathcal A_5
 \left(\frac{\nu}{\lambda_\nu}\right)^{1/6}\le1.
\end{equation}
We integrate \eqref{eq:ineq1y} from $0$ to $t$. The last term  on the right-hand side can be bounded as
\begin{equation}\label{eq:ch-vertical-source}
 \begin{split}
 &\frac{10C^*}{\mu}\|c_{\neq}(0)\|_{L^2}^2
 +C_{\mathrm b}\Biggl[
 B_0^{8/3}\left(\frac{\nu}{\lambda_\nu}\right)^{1/2}
              \|c_{\neq}(0)\|_{L^2}^2
 +B_0^2\left(\frac{\nu}{\lambda_\nu}\right)^{1/4}
              \|c_{\neq}(0)\|_{L^2}^2\\
 &\hspace{15mm}
 +B_0Z_0^{3/2}\left(\frac{\nu}{\lambda_\nu}\right)^{3/4}
              \|c_{\neq}(0)\|_{L^2}
 +(B_0^{3/2}+B_0)Z_0^{3/2}\frac{\nu}{\lambda_\nu}
              \|c_{\neq}(0)\|_{L^2}
 \Biggr].
 \end{split}
\end{equation}
Indeed, \eqref{eq:ch-time-integrals} and H\"older's inequality
allow us to estimate some of the factors in the last term on the right
in \eqref{eq:ineq1y}. For the term
involving the mean chemical potential, Lemma~\ref{lem:landau}
gives
\begin{align}
 &\nu\int_0^t
 \|\nabla c_{\neq}\|_{L^2}^3\|c_{\neq}\|_{L^2}
 \|\partial_yc_{\sslash}\|_{L^2}^{3/2}
 \|\partial_y(c_{\sslash}^3-c_{\sslash}
                  -\mu\partial_y^2c_{\sslash})\|_{L^2}^{1/2}\dd s \nonumber\\
 &\quad\le B_0^{3/4}Z_0^{3/2}
 \left(\nu\int_0^t\|c_{\neq}\|_{L^2}^{4/3}\dd s\right)^{3/4}
 \left(\nu\int_0^t
 \|\partial_y(c_{\sslash}^3-c_{\sslash}
                  -\mu\partial_y^2c_{\sslash})\|_{L^2}^2\dd s
 \right)^{1/4} \nonumber\\
 &\quad\le C B_0 Z_0^{3/2}
       \left(\frac{\nu}{\lambda_\nu}\right)^{3/4}
       \|c_{\neq}(0)\|_{L^2}. \nonumber
\end{align}
For the two remaining terms, we  use that
$\nu\int_0^t\|c_{\neq}(s)\|_{L^2}\dd s
\le80(\nu/\lambda_\nu)\|c_{\neq}(0)\|_{L^2}$ from 
assumption \ref{hyp:H1}. 
The  second term in  \eqref{eq:ch-vertical-source} 
can be bounded above by  $C_{\mathrm b}\mathcal A_5(\nu/\lambda_\nu)^{1/6}\le1$
in view of \eqref{eq:ch-vertical-smallness}.
Given that $C_1=1+10C^*/\mu$, we obtain an upper bound of the form
$C_1(1+\|c_{\neq}(0)\|_{L^2})^2$.

To treat the terms containing $\psi$, we let
\begin{equation}\label{eq:ch-vertical-coefficients}
 \begin{split}
 p(t)&=C^*\nu\Bigl(
 \|\Delta c_{\neq}\|_{L^2}^{5/3}
 \|\nabla c_{\neq}\|_{L^2}^{10/3}\|c_{\neq}\|_{L^2}^{1/3}
 +\|\partial_yc_{\sslash}\|_{L^2}^2
   \|\Delta c_{\neq}\|_{L^2}^{3/2}\|c_{\neq}\|_{L^2}^{1/2}
 \Bigr),\\
 q(t)&=2\|u\|_{W^{1,\infty}}
          \bigl(\|\phi_1(t)\|_{L^2}+\|\phi_2(t)\|_{L^2}\bigr).
 \end{split}
\end{equation}
Both $p$ and $q$ are nonnegative and locally integrable on
the bootstrap interval.
We have
\begin{equation}\label{eq:ch-vertical-integral-inequality}
\|\psi(t)\|_{L^2}^2
 \le\|\psi(0)\|_{L^2}^2+C_1(1+\|c_{\neq}(0)\|_{L^2})^2
 +\int_0^t
 \bigl(p(s)\|\psi(s)\|_{L^2}^2+q(s)\|\psi(s)\|_{L^2}\bigr)\dd s.
\end{equation}
To estimate $p$, we use H\"older's inequality and
\eqref{eq:ch-time-integrals} with starting time zero:
\begin{align*}
 &\nu\int_0^t\|\Delta c_{\neq}\|_{L^2}^{5/3}
                    \|c_{\neq}\|_{L^2}^{1/3}\dd s\\
 &\quad\le
 \left(\nu\int_0^t\|\Delta c_{\neq}\|_{L^2}^2\dd s\right)^{5/6}
 \left(\nu\int_0^t\|c_{\neq}\|_{L^2}^2\dd s\right)^{1/6}
 \le C\left(\frac\nu{\lambda_\nu}\right)^{1/6}
          \|c_{\neq}(0)\|_{L^2}^2,
\end{align*}
and some of the bounds in the proof of Lemma~\ref{lem:nu4}, also with starting time zero.
Combining these estimates with 
\eqref{eq:Z0} and \eqref{eq:ch-mean-bound} gives
\begin{equation}\label{eq:ch-vertical-p-integral}
 \int_0^t p(s)\dd s
 \le C_{\mathrm b}\Biggl[
 Z_0^{5/3}\left(\frac{\nu}{\lambda_\nu}\right)^{1/6}
 +B_0\left(\frac{\nu}{\lambda_\nu}\right)^{1/4}
 \Biggr]\|c_{\neq}(0)\|_{L^2}^2.
\end{equation}
By \eqref{eq:ch-vertical-smallness}, the right-hand side is
at most $C_{\mathrm b}\mathcal A_5(\nu/\lambda_\nu)^{1/6}\le1$.
On the other hand, 
\ref{concl:B3} and condition
\eqref{eq:con} imply
\begin{equation}\label{eq:ch-vertical-q-integral}
 \int_0^t q(s)\dd s
 \le\frac{80\|u\|_{W^{1,\infty}}}{\lambda_\nu}
       \bigl(\|\phi_1(0)\|_{L^2}+\|\phi_2(0)\|_{L^2}\bigr)
 \le160\|u\|_{W^{1,\infty}}.
\end{equation}
To apply Gr\"onwall's lemma, we define
\[
Y(t)=\|\psi(0)\|_{L^2}^2+C_1(1+\|c_{\neq}(0)\|_{L^2})^2
 +\int_0^t
 \bigl(p(s)\|\psi(s)\|_{L^2}^2+q(s)\|\psi(s)\|_{L^2}\bigr)\dd s.
\]
By \eqref{eq:ch-vertical-integral-inequality},
$\|\psi(t)\|_{L^2}^2\le Y(t)$, and hence, almost everywhere,
\begin{align}
 Y'(t)&\le p(t)Y(t)+q(t)\sqrt{Y(t)}, \nonumber\\
 \frac{\dd}{\dd t}\sqrt{Y(t)}
 &\le\frac{p(t)}2\sqrt{Y(t)}+\frac{q(t)}2.\nonumber
 \end{align}
Finally, it follows from 
\eqref{eq:ch-vertical-p-integral} and
\eqref{eq:ch-vertical-q-integral} that
\begin{align}
 \|\psi(t)\|_{L^2}^2
 &\le
 \Biggl[
 \Bigl(\|\psi(0)\|_{L^2}^2
          +C_1(1+\|c_{\neq}(0)\|_{L^2})^2\Bigr)^{1/2}
 +\frac12\int_0^t q(s)\dd s
 \Biggr]^2
 \exp\left(\int_0^t p(s)\dd s\right) \nonumber\\
 &\le2\mathrm{e}\Bigl(
 \|\psi(0)\|_{L^2}^2+C_1(1+\|c_{\neq}(0)\|_{L^2})^2
 +(80\|u\|_{W^{1,\infty}})^2\Bigr). \nonumber
\end{align}
Since $Y(0)>0$, this argument also covers $\psi(0)=0$.
Comparison with \eqref{eq:ch-bootstrap-constants} gives the
strict bound $M_0/\mathrm{e}$ in \ref{concl:B4}.
\end{proof}

Table~\ref{tab:ch-thresholds} lists the $5$ parameters $\nu_j$ used to determine $\nu_0$ and the corresponding lemma where they are used.

\begin{table}[htbp]
\centering
\caption{The parameters $\nu_j$ and their corresponding lemmata.}
\label{tab:ch-thresholds}
\renewcommand{\arraystretch}{1.2}
\begin{tabular}{@{}cl@{}}
\hline
Threshold & Lemma\\
\hline
$\nu_1$ & Lemma~\ref{lem:nu2}\\
$\nu_2$ & Lemma~\ref{lem:nu3}\\
$\nu_3$ & Lemma~\ref{lem:nu4}\\
$\nu_4$ & Lemma~\ref{lem:nu5}\\
$\nu_5$ & Lemma~\ref{lem:ch-vertical-improvement}\\
\hline
\end{tabular}
\end{table}

\begin{proof}[Proof of Theorem~\ref{thm:1.3}]
We choose
\begin{equation}\label{eq:ch-final-threshold}
 \nu_0=\min\{1/2,\nu_1,\nu_2,\nu_3,\nu_4,\nu_5\}.
\end{equation}
The dependence of $\nu_0$ on the data then follows from the
definitions of $\nu_j$, $j=1,\ldots,5$, and the parameters $B_0$ and $Z_0$.

For $0<\nu\le\nu_0$, lemmata~\ref{lem:nu2}--\ref{lem:ch-vertical-improvement}
give \ref{concl:B1}--\ref{concl:B4} on the bootstrap
interval, strictly improving \ref{hyp:H1}--\ref{hyp:H4}.
If $t_0<\infty$, continuity and the local energy estimates
\eqref{eq:ineq0} and \eqref{eq:ineq1x} extend the bootstrap
bounds beyond $t_0$ by a standard continuation argument,
which contradicts the maximality of $t_0$.
Therefore $t_0=\infty$, and \ref{concl:B1}--\ref{concl:B4}
hold globally. Lastly, \eqref{eq:ch-mean-bound} follows from Lemma~\ref{lem:landau}.
\end{proof}

A consequence of Theorem \ref{thm:1.3} is that $c_{\neq}$ decays exponentially
in $L^2$ at rate $\lambda_\nu/4$, while
\ref{concl:B3}--\ref{concl:B4} together with
\eqref{eq:ch-mean-bound} provide a uniform bound for the full
 gradient. The mean itself satisfies the forced
one-dimensional equation \eqref{eq:nmean}, so that the theorem also gives an upper bound on the deviation from the mean.
In terms of the flow amplitude $A=\nu^{-1}$, the decay rate is
$A\lambda_{A^{-1}}/4=\delta_0\mu^{1/5}A^{4/5}/4$, subject to
the condition \eqref{eq:con}.

\appendix

\section{Auxiliary estimates for the linear equation}
\label{app:linear-estimates}

In this appendix, we present the time-selection argument for Lemma~\ref{lem:dFtau_0}, discuss
the adjustments for second-order diffusion and the sharpness of our result.  As in
Section~\ref{sec:linear_estimate}, the constants $C$ depend only
on the fixed profile $u$, unless stated otherwise.

\subsection{Choice of the comparison time}
\label{app:comparison-time}

We work under the assumptions of Lemma~\ref{lem:dFtau_0}.
We recall that  $F$ solves \eqref{e:F} with $w_{\boldsymbol{k}}$
defined in \eqref{denote w_k}.
We also recall that $H\ge5$, $0<\kappa_*<1/2$, and
$T_*=|\boldsymbol{k}|^{-4/5}\epsilon^{-1/5}$.
We use the small-dissipation assumption
\eqref{eq:small-dissipation} to choose a positive comparison time.

\begin{proof}[Proof of Lemma~\ref{lem:dFtau_0}]
By \eqref{eq:small-dissipation} and Chebyshev's inequality,
\begin{equation}\label{e:CiFyy}
\begin{aligned}
\operatorname{meas}\Bigl(
\{t \in [0, T_*]
\ \Big|\
\|\partial_y^2 F(t)\|_{L_y^2}^2 \ge 	H\sqrt{\kappa_*}|\boldsymbol{k}|^{4/5}\epsilon^{-4/5}\}
\Bigr)
&\le
\frac{\epsilon^{-1}\kappa_*}{2H\sqrt{\kappa_*}|\boldsymbol{k}|^{4/5}\epsilon^{-4/5}}
\\&\le
\frac{1}{H}T_*.
\end{aligned}
\end{equation}
The exceptional set has measure at most $T_*/H$. Hence we
may choose $\tau_0'\in(0,2T_*/H)$ such that
\[
 \|\partial_y^2F(\tau_0')\|_{L_y^2}^2
 <H\sqrt{\kappa_*}|\boldsymbol{k}|^{4/5}\epsilon^{-4/5}.
\]
For $t\in[\tau_0',T_*]$, applying \eqref{e:Fi3} over
$[\tau_0',t]$ gives
\begin{equation}\label{e:tau_0' t}
\begin{aligned}
\left\| \partial_y^2 F(t)\right\| _{L_{y}^{2}}^{2}-\left\| \partial_y^2 F(\tau_0')\right\| _{L_{y}^{2}}^{2}&+2 \epsilon \int_{\tau_0'}^{t}\left\| \partial_y^4 F(s)\right\| _{L_{y}^{2}}^{2} d s
\leq C|\boldsymbol{k}| \int_{\tau_0'}^{t}\left\| \partial_y^2 F(s)\right\| _{L_{y}^{2}} ds\\&+C|\boldsymbol{k}| \int_{\tau_0'}^{t}\left\| \partial_y F(s)\right\| _{L_{y}^{2}}\left\| \partial_y^2 F(s)\right\| _{L_{y}^{2}} ds.
\end{aligned}
\end{equation}
We estimate the first term on the right-hand side of~\eqref{e:tau_0' t} by H\"older's inequality and~\eqref{eq:small-dissipation}:
\begin{equation}\label{e:01}
|\boldsymbol{k}| \int_{\tau_0'}^{t} \|\partial_y^2F(s)\|_{L_{y}^{2}} ds \leq |\boldsymbol{k}| t^{1/2} \left( \int_{0}^{t} \|\partial_y^2F(s)\|_{L_{y}^{2}}^2 ds \right)^{1/2} \leq \sqrt{\kappa_*} \epsilon^{-3/5} |\boldsymbol{k}|^{3/5}.
\end{equation}
For the second term on the right-hand side of~\eqref{e:tau_0' t}, the Gagliardo--Nirenberg inequality gives
\[
\|\partial_yF\|_{L_{y}^{2}} \leq C \|F\|_{L_{y}^{2}}^{1/2} \|\partial_y^2F\|_{L_{y}^{2}}^{1/2} \leq C \|\partial_y^2F\|_{L_{y}^{2}}^{1/2}. 
\]
Therefore,
\begin{align}
|\boldsymbol{k}| \int_{\tau_0'}^{t} \|\partial_y F(s)\|_{L_y^2} \|\partial_y^2 F(s)\|_{L_y^2} ds
&\leq C |\boldsymbol{k}| \int_{\tau_0'}^{t} \|\partial_y^2 F(s)\|_{L_y^2}^{3/2} ds \nonumber \\
&\leq C |\boldsymbol{k}| t^{1/4} \left( \int_{0}^{T_*} \|\partial_y^2 F(s)\|_{L_y^2}^2 ds \right)^{3/4}. \nonumber
\end{align}
Using~\eqref{eq:small-dissipation}, we obtain
\begin{equation}\label{e:03}
|\boldsymbol{k}| \int_{\tau_0'}^{t} \|\partial_y F(s)\|_{L_y^2} \|\partial_y^2 F(s)\|_{L_y^2} ds
\leq C \kappa_*^{3/4} \epsilon^{-4/5} |\boldsymbol{k}|^{4/5}.
\end{equation}
Substituting~\eqref{e:01} and~\eqref{e:03} into~\eqref{e:tau_0' t}, and using the definition of $\tau_0'$, we find that for all $t \in [\tau_0', T_*]$,
\begin{align}
\|\partial_y^2 F(t)\|_{L_y^2}^2 + 2\epsilon \int_{\tau_0'}^{t} \|\partial_y^4 F(s)\|_{L_y^2}^2 ds
&\leq H\sqrt{\kappa_*}\,|\boldsymbol{k}|^{4/5}\epsilon^{-4/5}+C \sqrt{\kappa_*} \epsilon^{-3/5} |\boldsymbol{k}|^{3/5}+ C \kappa_*^{3/4} \epsilon^{-4/5} |\boldsymbol{k}|^{4/5} \nonumber \\
&\leq C H \sqrt{\kappa_*} \epsilon^{-4/5} |\boldsymbol{k}|^{4/5}, \nonumber
\end{align}
where we used $0<\kappa_*<1$, $0<\epsilon\le1$, and $|\boldsymbol{k}|\ge1$.
Hence there is a fixed constant $C_{\mathrm{sel}}>0$, depending
only on $u$, such that
\[
\int_{\tau_0'}^{T_*} \|\partial_y^4 F(s)\|_{L_y^2}^2 ds
\leq C_{\mathrm{sel}} H \sqrt{\kappa_*} \epsilon^{-9/5} |\boldsymbol{k}|^{4/5}.
\]
Applying Chebyshev's inequality once more gives
\begin{align}
        \operatorname{meas}\Bigl(
\bigl\{
t\in[\tau_0',\,T_*]
\ \big|\
\|\partial_y^4F(t)\|_{L_y^2}^2
\ge
C_{\mathrm{sel}} H^2 \sqrt{\kappa_*} \epsilon^{-8/5} |\boldsymbol{k}|^{8/5}
\bigr\}
\Bigr)
&
\le
\frac{
C_{\mathrm{sel}} H \sqrt{\kappa_*} \epsilon^{-9/5} |\boldsymbol{k}|^{4/5}
}{
C_{\mathrm{sel}} H^2 \sqrt{\kappa_*} \epsilon^{-8/5} |\boldsymbol{k}|^{8/5}}
 \nonumber \\
&=
\frac{1}{H}T_*. \nonumber
\end{align}
But
$
\tau_0' \le \frac{2}{H}T_*
$
so that there exists
\[
\tau_0\in
\left[
\tau_0',\,
\tau_0'+\frac{3}{H}T_*
\right]
\subset
\left[
0,\, \frac{5}{H}T_*
\right],
\]
satisfying
\[
\|\partial_y^2F(\tau_0)\|_{L_y^2}^2
<
CH\sqrt{\kappa_*}\,|\boldsymbol{k}|^{4/5}\epsilon^{-4/5},
\qquad
\|\partial_y^4F(\tau_0)\|_{L_y^2}^2
<
C_{\mathrm{sel}}H^2\sqrt{\kappa_*}\,|\boldsymbol{k}|^{8/5}\epsilon^{-8/5}.
\]
The Gagliardo--Nirenberg inequality then yields
\[
\|\partial_yF(\tau_0)\|_{L_y^2}^2
\leq
C\|F(\tau_0)\|_{L_y^2}\|\partial_y^2F(\tau_0)\|_{L_y^2}
\leq
CH^{1/2}\kappa_*^{1/4}\,|\boldsymbol{k}|^{2/5}\epsilon^{-2/5},
\]
and also
\[
\|\partial_y^3F(\tau_0)\|_{L_y^2}^2
\leq
C\|\partial_y^2F(\tau_0)\|_{L_y^2}\|\partial_y^4F(\tau_0)\|_{L_y^2}
\leq
CH^{3/2}\kappa_*^{1/2}\,|\boldsymbol{k}|^{6/5}\epsilon^{-6/5}.
\]
Combining these estimates proves~\eqref{e:dFtau_0}.
\end{proof}

\subsection{Second-order diffusion}
\label{app:second-order}

We explain the adjustments needed to adapt our result to second-order diffusion as mentioned in
Remark~\ref{rem:second-order-diffusion}. The argument uses the
same logarithmic translation and periodic restart. The changes
concern the time chosen for the contraction and the number of derivatives
needed to compare linear and nonlinear solutions. 

Throughout this subsection,
$0<\epsilon\le1$ and
$\boldsymbol{k}\in\mathbb Z^2\setminus\{\boldsymbol0\}$.
For the logarithmic flow, let $\hat f_{\boldsymbol{k}}^{(2)}$
denote the solution of the second-order mode equation
\[
 \partial_t\hat f_{\boldsymbol{k}}^{(2)}
 +i|\boldsymbol{k}|w_{\boldsymbol{k}}
                 \hat f_{\boldsymbol{k}}^{(2)}
 =\epsilon\partial_y^2\hat f_{\boldsymbol{k}}^{(2)}
  -\epsilon|\boldsymbol{k}|^2\hat f_{\boldsymbol{k}}^{(2)},
 \qquad \hat f_{\boldsymbol{k}}^{(2)}(0,\cdot)\in L_y^2,
\]
where $w_{\boldsymbol{k}}$ is defined in \eqref{denote w_k}.
As for the fourth-order equation, approximation and the energy
identity give a unique solution in
$C([0,\infty);L_y^2)\cap L^2_{\mathrm{loc}}([0,\infty);H_y^1)$,
which is smooth for positive times. 

We now let
\[
 T_{*,2}=\epsilon^{-1/3}|\boldsymbol{k}|^{-2/3},
 \qquad \epsilon|\boldsymbol{k}|^2T_{*,2}^3=1,
 \qquad
 F^{(2)}(t,\cdot)=e^{\epsilon|\boldsymbol{k}|^2t}
                    \hat f_{\boldsymbol{k}}^{(2)}(t,\cdot),
\]
so that $F^{(2)}$ solves
$\partial_tF^{(2)}+i|\boldsymbol{k}|w_{\boldsymbol{k}}F^{(2)}
=\epsilon\partial_y^2F^{(2)}$.

We fix $H$ and $K$ as in the proof of
Lemma~\ref{lem:eta_yy lb 1}. If
$|\boldsymbol{k}|\ge\epsilon^{-1/2}K^{-6/5}$, horizontal
diffusion alone gives
\[
 \|\hat f_{\boldsymbol{k}}^{(2)}(T_{*,2},\cdot)\|_{L_y^2}^2
 \le e^{-2\epsilon|\boldsymbol{k}|^2T_{*,2}}
          \|\hat f_{\boldsymbol{k}}^{(2)}(0,\cdot)\|_{L_y^2}^2
 \le e^{-2/K^{8/5}}
          \|\hat f_{\boldsymbol{k}}^{(2)}(0,\cdot)\|_{L_y^2}^2.
\]
Otherwise, $T_{*,2}\ge K^{4/5}$.
With $T_*$ replaced by $T_{*,2}$, \eqref{eq:auto:153} and
\eqref{eq:auto:UL} provide, for each $y$, a time interval of
length at least $T_{*,2}/C$ on which the phase derivative
has magnitude at least $T_{*,2}/C$. Therefore 
\begin{equation}\label{eq:heat-phase}
 \int_{\tau_2}^{T_{*,2}}
 \left|\int_{\tau_2}^t\partial_yw_{\boldsymbol{k}}(s,y)\,ds\right|^2dt
 \ge\frac{T_{*,2}^3}{C},
 \qquad y\in\mathbb T,\quad 0\le\tau_2\le5T_{*,2}/H.
\end{equation}
The constant is uniform in $y$ and $\alpha_{\boldsymbol{k}}$,
just as for fourth-order diffusion.

We normalize $\|F^{(2)}(0)\|_{L_y^2}=1$ and suppose, for a
constant $\kappa_2\in(0,1/2)$ to be chosen, that
$\|F^{(2)}(T_{*,2})\|_{L_y^2}^2>1-\kappa_2$. The relevant
energy inequalities are now
\begin{align}
 2\epsilon\int_0^{T_{*,2}}
       \|\partial_yF^{(2)}\|_{L_y^2}^2\,dt&<\kappa_2, \nonumber\\
 \frac{d}{dt}\|\partial_yF^{(2)}\|_{L_y^2}^2
 +2\epsilon\|\partial_y^2F^{(2)}\|_{L_y^2}^2
 &\le C|\boldsymbol{k}|\|\partial_yF^{(2)}\|_{L_y^2}. \nonumber
\end{align}
The averaging argument of Appendix~\ref{app:comparison-time} up to derivatives of order $2$ yields a time
$\tau_2\in(0,3T_{*,2}/H]$ such that
\begin{align}
 \|\partial_yF^{(2)}(\tau_2)\|_{L_y^2}^2
 &\le CH\sqrt{\kappa_2}(|\boldsymbol{k}|T_{*,2})^2, \nonumber\\
 \|\partial_y^2F^{(2)}(\tau_2)\|_{L_y^2}^2
 &\le CH^2\sqrt{\kappa_2}(|\boldsymbol{k}|T_{*,2})^4. \nonumber
 \end{align}

We let $\eta^{(2)}\in C^1([\tau_2,T_{*,2}];H_y^2)$ solve the
inviscid equation with
$\eta^{(2)}(\tau_2)=F^{(2)}(\tau_2)$. The arguments
in the proofs of Lemma~\ref{lem:2.5} and
Corollary~\ref{cor:2.1}, applied only for $j=1,2$, give
\[
 \sup_{\tau_2\le t\le T_{*,2}}
 \bigl(\|\partial_y^jF^{(2)}(t)\|_{L_y^2}
       +\|\partial_y^j\eta^{(2)}(t)\|_{L_y^2}\bigr)
 \le CH^{j/2}(|\boldsymbol{k}|T_{*,2})^j,
 \qquad j=1,2.
\]
The $L_y^2$ energy estimate for $F^{(2)}-\eta^{(2)}$, followed by the interpolation inequality $\|\partial_y g\|_{L_y^2}^2\le\|g\|_{L_y^2}\|\partial_y^2g\|_{L_y^2}$, then yields 
\begin{align}
 \sup_{\tau_2\le t\le T_{*,2}}
 \|F^{(2)}(t)-\eta^{(2)}(t)\|_{L_y^2}^2
 &\le C\sqrt{H\kappa_2}, \nonumber\\
 \int_{\tau_2}^{T_{*,2}}
 \|\partial_y(F^{(2)}-\eta^{(2)})\|_{L_y^2}^2\,dt
 &\le\frac{CH^{5/4}\kappa_2^{1/4}}{\epsilon}. \nonumber
 \end{align}
On the other hand, from the explicit formula for the inviscid solution, applying \eqref{eq:heat-phase} gives
\[
 \int_{\tau_2}^{T_{*,2}}
          \|\partial_y\eta^{(2)}\|_{L_y^2}^2\,dt
 \ge\frac{1}{\epsilon}
       \left(\frac{1-\kappa_2}{C}-CH\sqrt{\kappa_2}\right).
\]
Consequently, by the triangle inequality
\[
 \frac{\kappa_2}{2}
 \ge\frac{1-\kappa_2}{C}
       -CH\sqrt{\kappa_2}-CH^{5/4}\kappa_2^{1/4},
\]
which is impossible when $\kappa_2$ is sufficiently small,
after $H$ and $K$ have been fixed. This contradiction proves a uniform
one-step contraction on the scale $T_{*,2}$ in the
low-frequency range. Combining this estimate with that for high frequencies and
using $T_{*,2}\le\epsilon^{-1/3}$, we can repeat the proof of Theorem~\ref{t:main1}, with restart period
$2\epsilon^{-1/3}$, yielding a rate $\epsilon^{1/3}$, as stated
in Remark~\ref{rem:second-order-diffusion}.

\subsection{Sharpness of the fourth-order decay rate}
\label{app:sharpness}

We adapt the comparison criterion of
Coti Zelati--Drivas~\cite[Section~2.2, Lemma~2 and Remark~2]{CD21}
to the fourth-order equation.
Let $g(x_1,x_2,y)=(2\pi)^{-3/2}e^{ix_1}$, so that
$g=g_{\neq}$ and $\|g\|_{L^2}=1$, and set
$f(t)=U_\epsilon(t,0)g$. Writing $v_{\epsilon,1}$ for the first
component of $v_\epsilon$, the inviscid solution with the same
velocity and initial datum is
\[
 f^0(t,x_1,x_2,y)=g(x_1,x_2,y)
 \exp\left(-i\int_0^t v_{\epsilon,1}(s,y)\,ds\right).
\]
Since $|f^0|=|g|$, \eqref{eq:spatial-bounds} implies
$\|\Delta f^0(t)\|_{L^2}\le C(1+t^2)$, uniformly in $\epsilon$.
By an energy estimate then,
\[
 \|f(t)-f^0(t)\|_{L^2}^2
 \le\epsilon\int_0^t\|\Delta f^0(s)\|_{L^2}^2\,ds
 \le C\epsilon(t+t^5).
\]
For a sufficiently large constant $C$ depending only on $u$,
it follows that
\[
 \|U_\epsilon(\epsilon^{-1/5}/C,0)g\|_{L^2}\ge\frac12,
 \qquad 0<\epsilon\le1.
\]
Consequently, if 
$\epsilon^{1/5}$ is replaced by a generic rate $r(\epsilon)>0$ in \eqref{eq:enhanced-dissipation} with
constants independent of $\epsilon$, such rate must satisfy
$r(\epsilon)\le C\epsilon^{1/5}$, showing our rate is sharp.

The argument above uses only that the velocity has the form $v(t,y)=(v_1(t,y),v_2(t,y),0)$ with $\sup_{t\ge0}\|v(t)\|_{W^{2,\infty}}$ bounded independently of $\epsilon$. Hence no such planar shear-type flow, whether time-dependent or not, can produce an enhanced dissipation rate faster than $\epsilon^{1/5}$, with constants independent of $\epsilon$, for the bi-harmonic operator. The same argument, with $\|\nabla f^0(t)\|_{L^2}\le C(1+t)$ and the energy estimate for second-order diffusion, gives the upper bound $C\epsilon^{1/3}$ in the setting of Remark~\ref{rem:second-order-diffusion}.

\subsection*{AI Declaration} Generative AI (ChatGPT 5.6/Claude 5.5) was used in reorganizing the flow of the manuscript, in providing a short argument for the sharpness of the decay rate, in aiding with literature search, and as a final check before submission. AI was not used in the main mathematical arguments. The authors certify that they are solely responsible for the content of the paper.

\subsection*{Data Availability Statemet:} No data was used in the preparation of this manuscript.

\bigskip

\begingroup
\raggedright
\bibliographystyle{amsplain-fullauthors}
\bibliography{references}

@unpublished{BCN26,
  author        = {Benthaus, J. and Coclite, G. M. and Nobili, C.},
  title         = {{Mixing and enhanced dissipation in a time-translating shear flow}},
  year          = {2026},
  note          = {Preprint, \href{https://arxiv.org/abs/2603.14624}{arXiv:2603.14624}},
  eprint        = {2603.14624},
  archivePrefix = {arXiv},
  primaryClass  = {math.AP},
  doi           = {10.48550/arXiv.2603.14624},
}

@article{CH24,
  author        = {Coble, D. and He, S.},
  title         = {{A note on enhanced dissipation of time-dependent shear flows}},
  journal       = {Commun. Math. Sci.},
  volume        = {22},
  number        = {6},
  year          = {2024},
  pages         = {1685--1700},
  doi           = {10.4310/CMS.2024.v22.n6.a10},
}

@article{FM25,
  author        = {Feng, Y. and Mazzucato, A. L.},
  title         = {{Dissipation enhancement by shear flows for generalized diffusion operators in high dimension}},
  journal       = {Commun. Math. Sci.},
  volume        = {23},
  number        = {8},
  year          = {2025},
  pages         = {2203--2215},
  doi           = {10.4310/CMS.250930031923},
}

@article{He2025b,
  author        = {He, S.},
  title         = {{Time-dependent shear flows and their applications in parabolic--parabolic Patlak--Keller--Segel systems}},
  journal       = {Nonlinearity},
  volume        = {38},
  number        = {3},
  year          = {2025},
  pages         = {035029},
  eid           = {035029},
  doi           = {10.1088/1361-6544/adba35},
}

@book{LunardiBook1995,
  author        = {Lunardi, A.},
  title         = {{Analytic Semigroups and Optimal Regularity in Parabolic Problems}},
  series        = {Progress in Nonlinear Differential Equations and Their Applications},
  volume        = {16},
  publisher     = {Birkh{\"a}user},
  address       = {Basel},
  year          = {1995},
  isbn          = {978-3-7643-5172-1},
  doi           = {10.1007/978-3-0348-9234-6},
}

@article{ACM19,
  author        = {Alberti, G. and Crippa, G. and Mazzucato, A. L.},
  title         = {{Exponential self-similar mixing by incompressible flows}},
  journal       = {J. Amer. Math. Soc.},
  volume        = {32},
  year          = {2019},
  pages         = {445--490},
  doi           = {10.1090/jams/913},
}

@article{BCZ17,
  author        = {Bedrossian, J. and Coti Zelati, M.},
  title         = {{Enhanced dissipation, hypoellipticity, and anomalous small noise inviscid limits in shear flows}},
  journal       = {Arch. Rational Mech. Anal.},
  volume        = {224},
  year          = {2017},
  pages         = {1161--1204},
  doi           = {10.1007/s00205-017-1099-y},
}

@article{BH17,
  author        = {Bedrossian, J. and He, S.},
  title         = {{Suppression of blow-up in Patlak--Keller--Segel via shear flows}},
  journal       = {SIAM J. Math. Anal.},
  volume        = {49},
  year          = {2017},
  pages         = {4722--4766},
  doi           = {10.1137/16M1093380},
}

@article{Ber01,
  author        = {Berthier, L.},
  title         = {{Phase separation in a homogeneous shear flow: Morphology, growth laws, and dynamic scaling}},
  journal       = {Phys. Rev. E},
  volume        = {63},
  year          = {2001},
  pages         = {051503},
  eid           = {051503},
  doi           = {10.1103/PhysRevE.63.051503},
}

@article{BBK01,
  author        = {Berthier, L. and Barrat, J.-L. and Kurchan, J.},
  title         = {{Phase separation in a chaotic flow}},
  journal       = {Phys. Rev. Lett.},
  volume        = {86},
  year          = {2001},
  pages         = {2014--2017},
  doi           = {10.1103/PhysRevLett.86.2014},
}

@article{BCZM24,
  author        = {Bru{\`e}, E. and Coti Zelati, M. and Marconi, E.},
  title         = {{Enhanced dissipation for two-dimensional Hamiltonian flows}},
  journal       = {Arch. Rational Mech. Anal.},
  volume        = {248},
  year          = {2024},
  pages         = {84},
  eid           = {84},
  doi           = {10.1007/s00205-024-02034-3},
}

@article{Cahn61,
  author        = {Cahn, J. W.},
  title         = {{On spinodal decomposition}},
  journal       = {Acta Metall.},
  volume        = {9},
  year          = {1961},
  pages         = {795--801},
  doi           = {10.1016/0001-6160(61)90182-1},
}

@article{CH58,
  author        = {Cahn, J. W. and Hilliard, J. E.},
  title         = {{Free energy of a nonuniform system. I. Interfacial free energy}},
  journal       = {J. Chem. Phys.},
  volume        = {28},
  year          = {1958},
  pages         = {258--267},
  doi           = {10.1063/1.1744102},
}

@article{CPB88,
  author        = {Chan, C. K. and Perrot, F. and Beysens, D.},
  title         = {{Effects of hydrodynamics on growth: Spinodal decomposition under uniform shear flow}},
  journal       = {Phys. Rev. Lett.},
  volume        = {61},
  year          = {1988},
  pages         = {412--415},
  doi           = {10.1103/PhysRevLett.61.412},
}

@article{CKRZ08,
  author        = {Constantin, P. and Kiselev, A. and Ryzhik, L. and Zlato\v{s}, A.},
  title         = {{Diffusion and mixing in fluid flow}},
  journal       = {Ann. of Math. (2)},
  volume        = {168},
  year          = {2008},
  pages         = {643--674},
  doi           = {10.4007/annals.2008.168.643},
}

@article{CZDE20,
  author        = {Coti Zelati, M. and Delgadino, M. G. and Elgindi, T. M.},
  title         = {{On the relation between enhanced dissipation timescales and mixing rates}},
  journal       = {Comm. Pure Appl. Math.},
  volume        = {73},
  year          = {2020},
  pages         = {1205--1244},
  doi           = {10.1002/cpa.21831},
}

@article{CDFM21,
  author        = {Coti Zelati, M. and Dolce, M. and Feng, Y. and Mazzucato, A. L.},
  title         = {{Global existence for the two-dimensional Kuramoto--Sivashinsky equation with a shear flow}},
  journal       = {J. Evol. Equ.},
  volume        = {21},
  year          = {2021},
  pages         = {5079--5099},
  doi           = {10.1007/s00028-021-00752-9},
}

@article{CD21,
  author        = {Coti Zelati, M. and Drivas, T. D.},
  title         = {{A stochastic approach to enhanced diffusion}},
  journal       = {Ann. Sc. Norm. Super. Pisa Cl. Sci. (5)},
  volume        = {22},
  number        = {2},
  year          = {2021},
  pages         = {811--834},
  doi           = {10.2422/2036-2145.201911_013},
}

@article{EZ86,
  author        = {Elliott, C. M. and Zheng, S.},
  title         = {{On the Cahn--Hilliard equation}},
  journal       = {Arch. Rational Mech. Anal.},
  volume        = {96},
  year          = {1986},
  pages         = {339--357},
  doi           = {10.1007/BF00251803},
}

@article{FFIT19,
  author        = {Feng, Y. and Feng, Y. and Iyer, G. and Thiffeault, J.-L.},
  title         = {{Phase separation in the advective Cahn--Hilliard equation}},
  journal       = {J. Nonlinear Sci.},
  volume        = {30},
  year          = {2020},
  pages         = {2821--2845},
  doi           = {10.1007/s00332-020-09637-6},
}

@article{FFMX26,
  author        = {Feng, Y. and Feng, Y. and Mazzucato, A. L. and Xu, X.},
  title         = {{Phase separation for the 2D Cahn--Hilliard equation with a background shear flow}},
  journal       = {SIAM J. Math. Anal.},
  volume        = {58},
  number        = {5},
  year          = {2026},
  pages         = {5127--5153},
  doi           = {10.1137/25M1800779},
}

@article{FI19,
  author        = {Feng, Y. and Iyer, G.},
  title         = {{Dissipation enhancement by mixing}},
  journal       = {Nonlinearity},
  volume        = {32},
  year          = {2019},
  pages         = {1810--1851},
  doi           = {10.1088/1361-6544/ab0e56},
}

@article{FM22,
  author        = {Feng, Y. and Mazzucato, A. L.},
  title         = {{Global existence for the two-dimensional Kuramoto--Sivashinsky equation with advection}},
  journal       = {Comm. Partial Differential Equations},
  volume        = {47},
  year          = {2022},
  pages         = {279--306},
  doi           = {10.1080/03605302.2021.1975131},
}

@article{FSW22,
  author        = {Feng, Y. and Shi, B. and Wang, W.},
  title         = {{Dissipation enhancement of planar helical flows and applications to three-dimensional Kuramoto--Sivashinsky and Keller--Segel equations}},
  journal       = {J. Differential Equations},
  volume        = {313},
  year          = {2022},
  pages         = {420--449},
  doi           = {10.1016/j.jde.2021.12.029},
}

@article{He2025,
  author        = {He, S.},
  title         = {{Time-dependent flows and their applications in parabolic-parabolic Patlak--Keller--Segel systems. Part I: Alternating flows}},
  journal       = {J. Funct. Anal.},
  volume        = {288},
  year          = {2025},
  pages         = {110786},
  eid           = {110786},
  doi           = {10.1016/j.jfa.2024.110786},
}

@article{HXZ26,
  author        = {Hu, B. and Xu, D. and Zhang, Y.},
  title         = {{Global existence for the unstable Cahn--Hilliard equation in 2D with a shear flow}},
  journal       = {J. Differential Equations},
  volume        = {483},
  year          = {2026},
  pages         = {114726},
  eid           = {114726},
  doi           = {10.1016/j.jde.2026.114726},
}

@article{KSZ08,
  author        = {Kiselev, A. and Shterenberg, R. and Zlato\v{s}, A.},
  title         = {{Relaxation enhancement by time-periodic flows}},
  journal       = {Indiana Univ. Math. J.},
  volume        = {57},
  year          = {2008},
  pages         = {2137--2152},
  doi           = {10.1512/iumj.2008.57.3349},
}

@article{KX16,
  author        = {Kiselev, A. and Xu, X.},
  title         = {{Suppression of chemotactic explosion by mixing}},
  journal       = {Arch. Rational Mech. Anal.},
  volume        = {222},
  year          = {2016},
  pages         = {1077--1112},
  doi           = {10.1007/s00205-016-1017-8},
}

@article{KO02,
  author        = {Kohn, R. V. and Otto, F.},
  title         = {{Upper bounds on coarsening rates}},
  journal       = {Comm. Math. Phys.},
  volume        = {229},
  year          = {2002},
  pages         = {375--395},
  doi           = {10.1007/s00220-002-0693-4},
}

@article{LDEBH13,
  author        = {Liu, J. and Ded\`e, L. and Evans, J. A. and Borden, M. J. and Hughes, T. J. R.},
  title         = {{Isogeometric analysis of the advective Cahn--Hilliard equation: Spinodal decomposition under shear flow}},
  journal       = {J. Comput. Phys.},
  volume        = {242},
  year          = {2013},
  pages         = {321--350},
  doi           = {10.1016/j.jcp.2013.02.008},
}

@article{MFN26,
  author        = {Mazzucato, A. L. and Feng, Y. and Nobili, C.},
  title         = {{Enhanced dissipation by advection and applications to PDEs}},
  journal       = {Appl. Math. Model.},
  volume        = {150},
  year          = {2026},
  pages         = {116310},
  eid           = {116310},
  doi           = {10.1016/j.apm.2025.116310},
}

@article{ONT07,
  author        = {\'{O} N\'{a}raigh, L. and Thiffeault, J.-L.},
  title         = {{Bubbles and filaments: Stirring a Cahn--Hilliard fluid}},
  journal       = {Phys. Rev. E},
  volume        = {75},
  year          = {2007},
  pages         = {016216},
  eid           = {016216},
  doi           = {10.1103/PhysRevE.75.016216},
}

@article{ONT08,
  author        = {\'{O} N\'{a}raigh, L. and Thiffeault, J.-L.},
  title         = {{Bounds on the mixing enhancement for a stirred binary fluid}},
  journal       = {Physica D},
  volume        = {237},
  year          = {2008},
  pages         = {2673--2684},
  doi           = {10.1016/j.physd.2008.04.012},
}

@article{ONS15,
  author        = {\'{O} N\'{a}raigh, L. and Shun, S. and Naso, A.},
  title         = {{Flow-parametric regulation of shear-driven phase separation in two and three dimensions}},
  journal       = {Phys. Rev. E},
  volume        = {91},
  year          = {2015},
  pages         = {062127},
  eid           = {062127},
  doi           = {10.1103/PhysRevE.91.062127},
}

@article{Thi12,
  author        = {Thiffeault, J.-L.},
  title         = {{Using multiscale norms to quantify mixing and transport}},
  journal       = {Nonlinearity},
  volume        = {25},
  year          = {2012},
  pages         = {R1--R44},
  doi           = {10.1088/0951-7715/25/2/R1},
}

@article{Wei21,
  author        = {Wei, D.},
  title         = {{Diffusion and mixing in fluid flow via the resolvent estimate}},
  journal       = {Sci. China Math.},
  volume        = {64},
  year          = {2021},
  pages         = {507--518},
  doi           = {10.1007/s11425-018-9461-8},
}

@article{Wu22,
  author        = {Wu, H.},
  title         = {{A review on the Cahn--Hilliard equation: classical results and recent advances in dynamic boundary conditions}},
  journal       = {Electron. Res. Arch.},
  volume        = {30},
  year          = {2022},
  pages         = {2788--2832},
  doi           = {10.3934/era.2022143},
}

@unpublished{FX22,
  author        = {Feng, Y. and Xu, X.},
  title         = {{Dissipation enhancement of cellular flows in general advection diffusion equations}},
  year          = {2022},
  note          = {Preprint, \href{https://arxiv.org/abs/2210.16801}{arXiv:2210.16801}},
  eprint        = {2210.16801},
  archivePrefix = {arXiv},
  primaryClass  = {math.AP},
  doi           = {10.48550/arXiv.2210.16801},
}

@article{IXZ21,
  author        = {Iyer, G. and Xu, X. and Zlato\v{s}, A.},
  title         = {{Convection-induced singularity suppression in the Keller--Segel and other non-linear PDEs}},
  journal       = {Trans. Amer. Math. Soc.},
  volume        = {374},
  number        = {9},
  year          = {2021},
  pages         = {6039--6058},
  doi           = {10.1090/tran/8195},
}

@article{IZ23,
  author        = {Iyer, G. and Zhou, H.},
  title         = {{Quantifying the dissipation enhancement of cellular flows}},
  journal       = {SIAM J. Math. Anal.},
  volume        = {55},
  number        = {6},
  year          = {2023},
  pages         = {6496--6516},
  doi           = {10.1137/22M1524576},
}

@article{NS26,
  author        = {Navarro-Fern{\'a}ndez, V. and Seis, C.},
  title         = {{Exponential mixing by random cellular flows}},
  journal       = {J. Funct. Anal.},
  volume        = {290},
  number        = {2},
  year          = {2026},
  pages         = {111227},
  eid           = {111227},
  doi           = {10.1016/j.jfa.2025.111227},
}

@article{YZ17,
  author        = {Yao, Y. and Zlato\v{s}, A.},
  title         = {{Mixing and un-mixing by incompressible flows}},
  journal       = {J. Eur. Math. Soc.},
  volume        = {19},
  year          = {2017},
  pages         = {1911--1948},
  doi           = {10.4171/JEMS/709},
}
\endgroup
\end{document}